\documentclass[a4paper,
11pt,  reqno]{amsart}
\usepackage[margin=1.2in,marginparwidth=1.5cm, marginparsep=0.5cm]{geometry}
\usepackage[utf8]{inputenc}

\usepackage{amsmath,amssymb,amscd,amsthm,amsxtra, esint}
\usepackage{mathrsfs}
\usepackage[most]{tcolorbox}
\usepackage{color}
\usepackage{hyperref}
\usepackage{subcaption}
\usepackage{float}

\usepackage{bbm}
\usepackage{forest}

\newcommand{\jap}[1]{\langle #1 \rangle}
\newcommand{\I}{\hspace{0.2mm}\textup{I}\hspace{0.2mm}}
\newcommand{\II}{\textup{I \hspace{-2.9mm} I} }
\newcommand{\III}{\textup{I \hspace{-2.9mm} I \hspace{-2.9mm} I}}
\newcommand{\CC}{\mathbb{C}}
\newcommand{\noi}{\noindent}

\newcommand{\ind}{\mathbbm 1}
\newcommand{\les}{\lesssim}

\newcommand{\F}{\mathcal{F}}
\newcommand{\eps}{\varepsilon}

\newcommand{\dt}{\partial_t}

\newcommand{\ubar}{\overline{u}}
\newcommand{\vbar}{\overline{v}}
\newcommand{\real}{\text{Re}}

\allowdisplaybreaks[2]

\newtheorem{theorem}{Theorem} [section]

\newtheorem{lemma}[theorem]{Lemma}
\newtheorem{proposition}[theorem]{Proposition}

\newtheorem{definition}[theorem]{Definition}

\theoremstyle{remark}
\newtheorem{remark}[theorem]{Remark}

\usepackage{mathtools}
\mathtoolsset{showonlyrefs=true}

\usepackage{mathtools}
\mathtoolsset{showonlyrefs=true}

\newcommand{\R}{\mathbb{R}}

\newcommand{\bul}{\bullet}

\newcommand{\tu}{\tilde{u}}
\newcommand{\tv}{\tilde{v}}
\newcommand{\tw}{\tilde{w}}
\newcommand{\tz}{\tilde{z}}

\newcommand{\TT}{\mathcal{T}}
\newcommand{\Tr}{\mathrm{T}}

\newcommand{\Nl}{\mathcal{N}}

\newcommand{\al}{\alpha}

\newcommand{\G}{\Gamma}

\newcommand{\pb}{\mathbf{p}}
\newcommand{\gb}{\mathbf{g}}
\newcommand{\sbf}{\mathbf{s}}

\newcommand{\Ta}{\TT^\infty_\ast}

\newcommand{\dd}{\partial}

\renewcommand{\l}{\ell}

\newcommand{\ff}{\mathfrak{f}}

\newcommand{\M}{\mathcal{M}}

\newcommand{\N}{\mathbb{N}}

\newcommand{\indicatrix}{\ind}

\DeclareMathOperator{\mul}{mul}

\tikzset{
	dotA/.style={
		transform shape, fill,circle,inner sep=1.5pt, label distance=-1pt,
		font={\normalsize }
	},
	>=stealth,
}

\tikzset{
	dotAB/.style={
		transform shape, fill,circle,inner sep=1.5pt, label distance=-10pt,
		font={\small }
	},
	>=stealth,
}

\makeatletter
\def\DeclareSymbolNew#1#2#3#4#5{\expandafter\gdef\csname MH@symb@#1\endcsname{\tikz[baseline=#2,scale=0.5, every node/.style={dotA},
		level distance=15pt,
		level 1/.style={sibling distance=#3pt},
		level 2/.style={sibling distance=#4pt},
		level 3/.style={sibling distance=15pt}
		]{#5}}}
\def\<#1>{\csname MH@symb@#1\endcsname}
\makeatother

\def\distC{15}

\DeclareSymbolNew{1}{-7}{\distC}{\distC}
{
	\node   (root) {}
	child
	child
	;
	\node  at (root-1) {};
	\node at (root-2) {};
}

\DeclareSymbolNew{11}{-7}{\distC}{\distC}
{
	\node   (root) {}
	child
	child
	;
	\node  at (root-1) {};
	\node at (root-2) {};
}

\newcommand{\cherry}[3]{
	\begin{tikzpicture}[
		baseline=-8, scale=0.6, every node/.style={dotA},
		level distance=15pt,
		level 1/.style={sibling distance=\distC pt}
		]
		\node  [label=above:{$#1$}]  (root) {}
		child
		child
		;
		\node [label= left:{$#2$}]  at (root-1) {};
		\node [label= right:{$#3$}] at (root-2) {};
	\end{tikzpicture}
}

\DeclareSymbolNew{01}{-7}{\distC}{\distC}
{
	\node  [circle,draw=black, fill=white, inner sep=0pt,minimum size=7pt]  (root) {}
	child  child;
	\node  at (root-1) {};
	\node at (root-2) {};
}

\DeclareSymbolNew{21}{-12}{\distC}{\distC}
{
	\node   (root) {}
	child {child child} child;
	\node  at (root-1) {};
	\node at (root-2) {};
	\node  at (root-1-1) {};
	\node at (root-1-2) {};
}

\DeclareSymbolNew{22}{-12}{\distC}{\distC}
{
	\node   (root) {}
	child child {child child};
	\node  at (root-1) {};
	\node at (root-2) {};
	\node  at (root-2-1) {};
	\node at (root-2-2) {};
}

\DeclareSymbolNew{31}{-12}{\distC}{\distC}
{
	\node   (root) {}
	child {child {child child} child} child;
	\node  at (root-1) {}; \node at (root-2) {};
	\node at (root-1-1) {}; \node at (root-1-2) {};
	\node  at (root-1-1-1) {}; \node at (root-1-1-2) {};
}

\DeclareSymbolNew{32}{-12}{\distC}{\distC}
{
	\node   (root) {}
	child {child child {child child} } child;
	\node  at (root-1) {}; \node at (root-2) {};
	\node at (root-1-1) {}; \node at (root-1-2) {};
	\node  at (root-1-2-1) {}; \node at (root-1-2-2) {};
}

\DeclareSymbolNew{33}{-12}{21}{\distC}
{
	\node   (root) {}
	child {child child} child {child child};
	\node  at (root-1) {}; \node at (root-2) {};
	\node at (root-1-1) {}; \node at (root-1-2) {};
	\node  at (root-2-1) {}; \node at (root-2-2) {};
}

\DeclareSymbolNew{34}{-12}{\distC}{\distC}
{
	\node   (root) {}
	child child {child {child child} child  } ;
	\node  at (root-1) {}; \node at (root-2) {};
	\node at (root-2-1) {}; \node at (root-2-2) {};
	\node  at (root-2-1-1) {}; \node at (root-2-1-2) {};
}

\DeclareSymbolNew{35}{-12}{\distC}{\distC}
{
	\node   (root) {}
	child child {child child {child child} } ;
	\node  at (root-1) {}; \node at (root-2) {};
	\node at (root-2-1) {}; \node at (root-2-2) {};
	\node  at (root-2-2-1) {}; \node at (root-2-2-2) {};
}

\newcommand{\B}{\mathcal{B}}
\newcommand{\Ical}{\mathcal{I}}

\newcommand{\A}{\mathcal{A}}

\newcommand{\Gc}{\mathcal{G}}

\newcommand{\C}{\mathbb{C}}
\numberwithin{equation}{section}
\numberwithin{theorem}{section}

\newcommand{\PP}{\mathbb{P}}

\newcommand{\Ncal}{\mathcal{N}}

\newcommand{\D}{\mathrm{D}}

\newcommand{\dia}{\diamond}

\newcommand{\Rnls}{\mathcal{A}_a}

\newcommand{\Rper}{\A_a^1}

\newcommand{\Reg}{\A_a}

\title[Quadratic NLS system]{Sharp local well-posedness for the quadratic nonlinear Schrödinger system on the line}
\author[S. Correia \and R. Deiga]
{Simão Correia \and Rafael Deiga}

\date{\today}

\address{
	Center for Mathematical Analysis, Geometry and Dynamical Systems,
	Department of Mathematics,\\
	Instituto Superior T\'ecnico, Universidade de Lisboa\\
	Av. Rovisco Pais, 1049-001 Lisboa, Portugal
}

\email{simao.f.correia@tecnico.ulisboa.pt,  rafael.deiga.ferreira@tecnico.ulisboa.pt}

\subjclass[2020]{35Q55, 35Q60, 35A01}

\keywords{Quadratic NLS system, well-posedness, normal form, gauge transform}

\begin{document}
\maketitle

\begin{abstract}
We consider the quadratic nonlinear Schrödinger system on the real line with dispersion ratio $a\in\R\setminus\{0\}$. For initial data in $H^k(\R)\times H^s(\R)$, we find, up to endpoints, the precise regularity range, depending on the dispersion ratio, for which the initial-value problem is locally well-posed (with analytic dependence). The local well-posedness proof is done in three separate regularity regions: the near-diagonal case, where a standard fixed-point iteration suffices; the far-off diagonal region, where we implement a normal form reduction together with nonlinear smoothing estimates; and the low-regularity regime, where we implement the gauge transform method introduced by Chapouto, the first author and Ramos in \cite{CCR, CCR2}. The systematic analysis allows us to produce the appropriate counterexamples that yield the complementary ill-posedness results. Finally, as a byproduct, we extend the known global well-posedness results to the non-diagonal case.
\end{abstract}

\section{Introduction}

\subsection{Setting of the problem}

In this work, we consider the system of coupled quadratic nonlinear Schrödinger equations over $\R$,
\begin{equation}\label{2nls}\tag{NLS$^2$}
	\begin{cases}
		 iu_t+u_{xx} = \theta \bar{u} v ,\\
                iv_t +av_{xx}-\lambda v = \gamma u^2,
	\end{cases}\quad (t,x)\in\R\times \R,
\end{equation}
        with initial data $(u_0,v_0) \in H^k(\R) \times H^s(\R)$, where $a \in \R \setminus \{0\}$, $\lambda \in \R$ and $\gamma, \theta \in \C \setminus \{0\}$. Physically, \eqref{2nls} is connected with the Raman amplification phenomena in a plasma \cite{ColinColinOhta}, the propagation of pulses in quadratic media \cite{ColinDiMenzaSaut} and the non-relativistic limit of coupled Klein-Gordon equations \cite{HayashiOzawaTanaka}. In these works, the parameter $a$ is the mass quocient, with the case $a=\frac12$ being referred to as the mass-resonant case.

        \medskip

         From a mathematical perspective, \eqref{2nls} is a system of two coupled quadratic Schrödinger equations. In the scalar case
         $$
        iu_t+\Delta u = \mathcal{N}(u),\quad \mathcal{N}(u)\in\{u^2, \overline{u}^2, u\overline{u}\},
         $$
         it is well-known that the structure of the quadratic nonlinearity has a strong impact on the sharp regularity thresholds for the well-posedness theory - we refer to \cite{BejenaruDeSilva,BejenaruTao, IwabuchiOgawa, IwabuchiUriya, KishimotoCPAA08,KishimotoJDE,OS12, Staffilani} for well-posedness results in the non-periodic setting $\R^d$ and \cite{ FujiwaraGeorgiev, Liu_quad_eq, LiuOh} in the periodic geometry $\mathbb{T}^d$. These results, which often require dispersive tools beyond standard Strichartz or bilinear Fourier restriction norm \cite{bourg1, bourg2} estimates, indicate that, if one aims for sharp well-posedness results for \eqref{2nls}, one must take into account the precise structure of the nonlinear terms.
         
         Another ingredient, intrinsic to the system case, which greatly influences the theory for \eqref{2nls} is the dispersion ratio $a$. The different dispersion rates change the nature of the interaction between waves (in terms of coherence and resonance) and subsequently impact the well-posedness \cite{barbosa, IwabuchiOgawaUriya, Zhang}, analyticity \cite{Hoshino18,Hoshino_IHP, Hoshino,   Sato}, global existence \cite{ HayashiOzawaTanaka, NogueraPastorDPDE20, NogueraPastorCCM21,Pastor_3_wave}, blow-up \cite{CCOS, DinhForcella, NguyenDinh, InuiKishimotoNishimura2, NogueraPastorCVPDE22, OzawaSunagawa}, scattering \cite{ArdilaDCDS26, ArdilaDinhForcella, GMXZ,  HamanoInuiNishimura, HamanoMasaki,  InuiKishimotoNishimura,  NogueraPastorDCDS21} and soliton theory \cite{ColinDiMenzaSaut,ColinWatanabe_cubic, COS22,DinhNA20, Dinh_instability,  GanWang,   FHI, HirayamaIkeda}. As such, it becomes clear that, in order to achieve a complete understanding of the well-posedness for \eqref{2nls}, one needs analytical tools to keep track of these specific interactions.

Let us now focus of the known well-posedness results for \eqref{2nls} in the $H^k(\R)\times H^s(\R)$ framework. The first result is due to Hayashi, Ozawa, and Tanaka~\cite{HayashiOzawaTanaka}, who established the local theory in $L^2(\R) \times L^2(\R)$ and $H^1(\R) \times H^1(\R)$ via a standard contraction argument based on Strichartz estimates. For lower regularities and off the diagonal case $k=s$, the only available result is due to Barbosa~\cite{barbosa}. Applying the Fourier restriction norm method, the author derived bilinear estimates to construct the local theory in $H^k(\R) \times H^s(\R)$ under the following conditions (illustrated by the yellow regions in Figures~\ref{figure LWP a>=1/2} and~\ref{figure LWP a=1,a<1/2} below):

 \begin{equation}\label{equation intro nls definition A Barbosa}
            \begin{cases}
                |k| - 1/2 \leq s < \min\{k+1/2, 2k +1/2\}  & \hspace{-19 mm}\hfill\text{if }    a > 1/2,\\
                
                k=s\ge 0,  & \hfill\text{if } a = 1/2, \\

                   |k| - 1 \leq s < \min\{k+1, 2k +1\},  \hspace{-2 mm}  &  \hfill \text{if }  0 <a < 1/2. 
            \end{cases}
        \end{equation} 
        However, as we will see below, the regularity region defined in \eqref{equation intro nls definition A Barbosa} is far from being optimal, even if one considers standard Fourier restriction norm methods.

\bigskip
        
In this work, we will greatly surpass the existing literature and identify the sharp local well-posedness regularity range for \eqref{2nls}. In particular, for $a\neq 0$, we define the admissible regularity set $(k,s)\in \A_a\subset \R^2$ via the conditions
        \begin{equation}\label{equation intro nls definition A_a}\tag{$\A_a$}
            \begin{cases}
                 -\frac{1}{2}\leq s \leq 2k+\frac{1}{2}, \text{ }  k-2< s< k+2   ,   & \hspace{-19 mm}\hfill\text{if }    a > 1/2 \text{ and } a \neq 1,\\
                
                |k|-\frac{1}{2} \leq s\leq k+ \frac{1}{2},  & \hfill\text{if } a = 1, \\

                 0\leq s \leq 2k, \text{ }  k-2< s< k+2 ,  & \hfill\text{if } a=1/2, \\
                
                   k>-1, \text{ } \max \left\{-1, k-2\right\}< s< \min \left\{2k+\frac{3}{2}, k+2\right\},  \hspace{-2 mm}  &  \hfill \text{if }  a < 1/2. 
            \end{cases}
        \end{equation} 
For a visual depiction of these constraints, we refer again to Figures \ref{figure LWP a>=1/2} and  \ref{figure LWP a=1,a<1/2} below.

\medskip

Our two main results can be roughly stated as follows. For a precise statement of Theorem \ref{theorem intro nls general LWP}, see Proposition \ref{proposition nls direct LWP} and Theorems \ref{theorem nls improved LWP} and \ref{thm:lwpA2}.
        
        \begin{theorem}[Local well-posedness]\label{theorem intro nls general LWP}
            Let $(k,s) \in $ \ref{equation intro nls definition A_a}. Then the system \eqref{2nls} is (analytically) locally well-posed in $H^k(\R) \times H^s(\R)$. 
        \end{theorem}

       \begin{theorem}[Ill-posedness]\label{theorem intro nls ill-posedness}
            Let $(k,s) \in \R^2 \setminus \overline{\Rnls}$. Then the system \eqref{2nls} is $C^2$-ill-posed in $H^k(\R) \times H^s(\R)$ for $a \in [1/2, \infty)$ and $C^3$-ill-posed in $H^k(\R) \times H^s(\R)$ for $a \in (-\infty, 1/2)\setminus\{0\}$.
        \end{theorem}

The proof of Theorem \ref{theorem intro nls general LWP} will be done using three separate techniques: a direct fixed-point iteration using Fourier restriction norm spaces near the diagonal case $k=s$; a (one-step) normal form approach in the far-off diagonal regime (see also \cite{CLS, Rafael}); an infinite normal form reduction coupled with a gauge transform in the spirit of the work of the first author, Chapouto and Ramos \cite{CCR, CCR2} in the low regularity region.

\bigskip

Apart from the sharpness of the well-posedness theory, the main takeaway of this work is that, while the arguments involved in the proof of Theorems \ref{theorem intro nls general LWP} and \ref{theorem intro nls ill-posedness} may appear technical at first,  the method is actually \textit{systematic}: first, we identify the regularity regions where each technique is applicable, depending on the properties of the phase functions (see \eqref{equation nls phi^u}-\eqref{equation nls phi^v}), and then we reduce the well-posedness analysis to the derivation of specific frequency-restricted estimates\footnote{A frequency-restricted estimate is a multiplier estimate over sublevel sets of the resonance function associated with the nonlinear term.} \cite{COS}. In particular, the method can certainly be replicated in other coupled systems of dispersive equations and/or other spatial geometries (either $\R^d$ or $\mathbb{T}^d$).

\bigskip

As a byproduct of our analysis, we can also obtain new global well-posedness results for \eqref{2nls}. In this direction, Hayashi, Ozawa, and Tanaka~\cite{HayashiOzawaTanaka} derived the following conservation laws, assuming $\lambda =0$ and the existence of $d>0$ such that $\theta =d \bar{\gamma}$:
        
        \begin{equation}\label{equation charge}
            \| u(t)\|^2_{L^2} + d\| v(t)\|^2_{L^2} = \| u_0\|^2_{L^2} + d\| v_0\|^2_{L^2},
        \end{equation}

        \begin{equation}\label{equation nls energy}
        \begin{split}
            \| \partial_xu(t)\|^2_{L^2} + \dfrac{ad}{2} \| \partial_xv\|^2_{L^2} + \real \bigg(\theta \int_\R v(t) \overline{u^2(t)} \,dx \bigg) \\
            = \|\dd_xu_0\|^2_{L^2} + \dfrac{ad}{2} \| \dd_xv_0\|^2_{L^2} + \real \bigg(\theta \int_\R v_0 \overline{u_0^2} \,dx \bigg).
        \end{split}
    \end{equation}
        These invariants were then used to extend local solutions globally in $L^2(\R)\times L^2(\R)$ and  $H^1(\R)\times H^1(\R)$. At low regularity, Barbosa~\cite{barbosa} applied the I-method (see, for example, \cite{CKSTT_sharp_kdv}) to prove global well-posedness in $H^s(\R) \times H^s(\R)$ for
        \begin{equation}
\begin{cases}
s\ge -\frac14, & \text{ if }a>\frac12\\
s\ge 0, & \text{ if }a=\frac12\\
s\ge -\frac12, & \text{ if }0<a<\frac12
\end{cases}.
        \end{equation}

Observe that these results are restricted to the diagonal case $k=s$. In order to extend them into the off-diagonal regime, one needs a persistence of regularity argument, which is usually only available under equal increments in both regularities. To be able to surpass this restriction, we must prove nonlinear smoothing estimates that allow us to increase the regularity of the nonlinear terms of one component without demanding for extra regularity in the other component. Fortunately, these estimates are precisely the analytical tool used in the proof of Theorem \ref{theorem intro nls general LWP}. Therefore, we can immediately extend the global result of Barbosa to the off-diagonal regime:
 \begin{theorem}[Global well-posedness]\label{theorem intro nls GWP}
            Let $(k,s) \in \Rnls$, $\lambda=0$, and suppose there exists $d>0$ such that $\theta =d \bar{\gamma}$. Then system \eqref{2nls} is globally well-posed in $H^k(\R) \times H^s(\R)$ for
\begin{equation}
\begin{cases}
k,s\ge -\frac14, & \text{ if }a>\frac12\\
k,s\ge 0, & \text{ if }a=\frac12\\
k,s\ge -\frac12, & \text{ if }0<a<\frac12
\end{cases}.
\end{equation}
\end{theorem}

\subsection{Outline of the proofs}

We now briefly describe the main ideas in this work. For the sake of exposition, we henceforth fix $\gamma=\theta=1$. First, we denote the linear solutions by\footnote{In this work, $\F_\ast$ denotes the Fourier transform with respect to the variable $\ast$.}
    $$e^{it\partial_x^2}u = \F_\xi^{-1}(e^{-it\xi^2}\F_xu) \hspace{2mm}\text{ and } \hspace{2mm} e^{it(a\partial_x^2-\lambda)}v = \F_\xi^{-1}(e^{-it(a\xi^2+\lambda)}\F_xv). $$
The Duhamel reformulation of \eqref{2nls} is then given by
    \begin{equation}\label{equation nls classical u}
        u(t) =e^{it\partial_x^2}u_0 -i  \int_0^t e^{i(t-t')\partial_x^2} (\bar{u}(t')v(t')) \,dt',
    \end{equation}
    \begin{equation}\label{equation nls classical v}
        v(t) =e^{it(a\partial_x^2-\lambda)}v_0-i  \int_0^t  e^{i(t-t')(a\partial_x^2-\lambda)} (u^2(t')) \,dt',
    \end{equation}
    where $t \in [0,T]$. The first step is to prove local well-posedness for \eqref{equation nls classical u}-\eqref{equation nls classical v} in Fourier restriction norm spaces $X^{k,b}\times Y^{s,b}$ (see the precise definition in Section \ref{sec:prelim} and also \cite{beals, bourg1, bourg2, KlainermanMachedon,  tao_book}), which are, by now, a standard and powerful tool to prove well-posedness for dispersive equations.
    The associated bilinear estimates (Lemmas \ref{lemma estimate bar uv} and \ref{lemma estimate uu}) require us to analyze the phase functions
    \begin{equation}\label{equation nls phi^u}
        \Phi^u (\xi,\xi_1,\xi_2)\coloneqq \xi^2+ \xi_1^2 -a \xi_2^2-\lambda,
    \end{equation}
    \begin{equation}\label{equation nls phi^v}
         \Phi^v(\xi,\xi_1,\xi_2) \coloneqq a\xi^2 - \xi_1^2 - \xi_2^2+\lambda,
    \end{equation} 
   corresponding to the coupling terms $\bar{u}v$ and $u^2$ in \eqref{2nls}, respectively. At this point, we can already highlight the main reason for the different well-posedness scenarios depending on the dispersion ratio $a$. To simplify the discussion, take $\lambda=0$ and let us focus on $\Phi^u$, since
\begin{equation}\label{equation nls relation phi^v and phi^u}
        \Phi^v (\xi,\xi_1,\xi_2) = -\Phi^u (-\xi_2,\xi_1,-\xi).
    \end{equation}
    Under the condition $\xi = \xi_1+\xi_2$, we have the following scenarios:

\smallskip
\noi $\bullet$ $a<\frac12$: in this case,
\begin{equation}\label{eq:phasebelow}
|\Phi^u|\gtrsim \max_{j=\emptyset, 1, 2} |\xi_j|^2
\end{equation}
over the whole convolution plane. This is the best-case scenario and well-posedness holds in the largest regularity domain.

\smallskip
\noi$\bullet$ $a\ge \frac12$: the phase function factorizes as
\begin{equation}\label{equation factorization phi^u a >=1/2}
        \Phi^u = 2(\xi_1 + \mu_a\xi_2)(\xi_1 + (1-\mu_a)\xi_2),
    \end{equation}
    where $\mu_a = \frac{1}{2} + \frac{\sqrt{2a-1}}{2}$.
    \begin{itemize}
\item For $a\notin \{ \frac12, 1\}$, there are two simple roots, which lie in the region $|\xi|\sim |\xi_1|\sim |\xi_2|$. Outside of this region, \eqref{eq:phasebelow} holds. This is the second best-case scenario.

\item For $a=\frac12$, the root is double. This degeneracy shrinks the well-posedness regularity region when compared with the previous case.

\item For $a=1$, one of the roots lies in the region $|\xi|\sim |\xi_2|\gg |\xi_1|$. This means that there exists a problematic low$\times$high$\to$high frequency interaction, responsible for the smallest of all the well-posedness regularity regions.
    \end{itemize}

\begin{figure}[h]
\centering
\begin{minipage}{.2\textwidth}
  \centering
  \includegraphics[width=\linewidth]{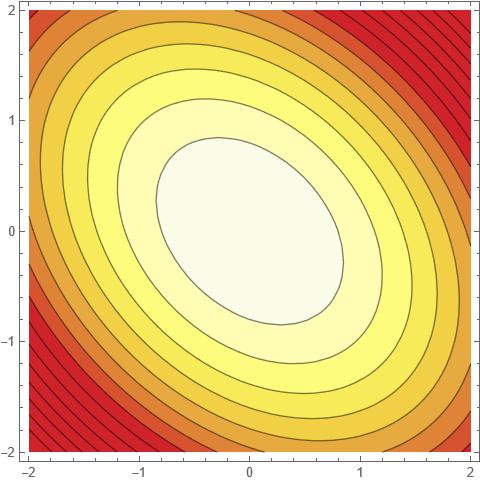}
  \label{fig:test1}
\end{minipage}%
\begin{minipage}{.2\textwidth}
  \centering
  \includegraphics[width=\linewidth]{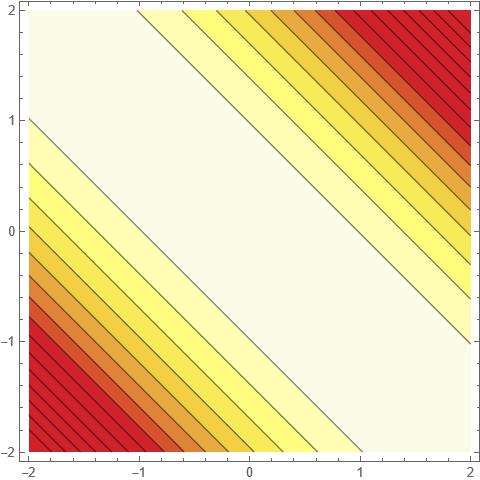}
  \label{fig:test2}
\end{minipage}
\begin{minipage}{.2\textwidth}
  \centering
  \includegraphics[width=\linewidth]{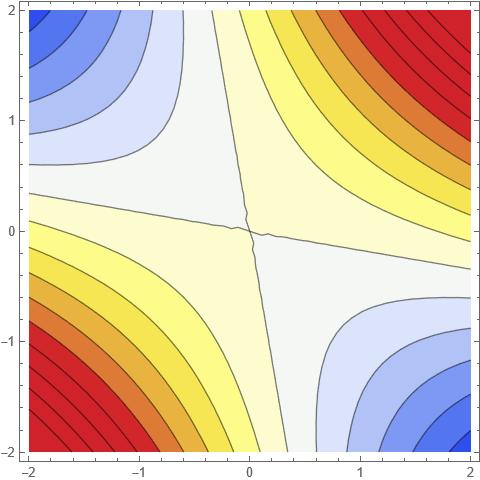}
  \label{fig:test2}
\end{minipage}
\begin{minipage}{.23\textwidth}
  \centering
  \includegraphics[width=\linewidth]{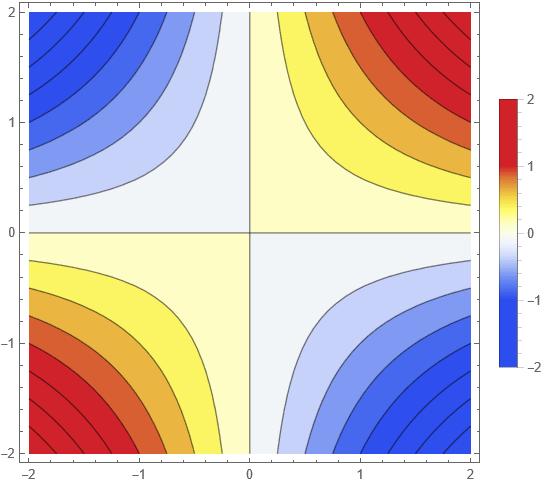}
  \label{fig:test2}
\end{minipage}
\caption{The contour plot of phase function $\Phi^u$ in the $(\xi,\xi_1)$ plane for $a=\frac14, \frac12, \frac34, 1$. In the first case, the only zero is the origin. For $a=\frac12$, the function is positive with a line of degenerate zeros. When $a=\frac{3}{4}$, we have two lines of nondegenerate zeros which are not parallel to the axii. In the case $a=1$, these lines become parallel.}
\end{figure}
These geometric features of the phase functions will be thoroughly used throughout this work and are deeply tied with both the multilinear estimates of Sections \ref{sec:neardiagonal}-\ref{sec:lowreg} and the ill-posedness counterexamples of Section \ref{section nls ill-posedness}.

    \bigskip

    Using these insights on the phase function, we can prove sharp bilinear estimates for \eqref{2nls}. As it turns out, the bilinear estimates only hold (simultaneously) over a subset $\A_a^0\subset \A_a$, defined by the conditions
    \begin{equation}\label{equation intro nls definition A^0}\tag{$\A_a^0$}
             \hspace{-1mm} 
            \begin{cases}
                  \text{ } -\frac{1}{2}\leq s \leq 2k+\frac{1}{2}, \text{ }   k-\frac{3}{2}< s< k+\frac{3}{2}     ,   &\hspace{-17 mm}\hfill\text{if } a > 1/2 \text{ and } a \neq 1,\\
                 
                \text{ }  |k|-\frac{1}{2} \leq s\leq k+ \frac{1}{2}  ,  &\hfill \text{if } a = 1, \\
  \text{ } 0\leq s \leq 2k, \text{ }  k-\frac{3}{2}< s< k+\frac{3}{2},  & \hfill\text{if } a=1/2, \\
                
                   k>-\frac{3}{4}, \text{ } \max \left\{-k-\frac{3}{2},-1, k-\frac{3}{2}\right\}< s< \min \left\{2k+1, k+\frac{3}{2}\right\}  , \hspace{-3mm} & \hfill \text{if } a < 1/2, \\
            \end{cases}
        \end{equation}

In Subsection \ref{sec:failure} (see also Section \ref{section nls ill-posedness}), we prove the optimality of these restrictions. We stress that this only implies that the direct Fourier restriction norm method falls short of covering the full admissible regularity region \ref{equation intro nls definition A_a}.

        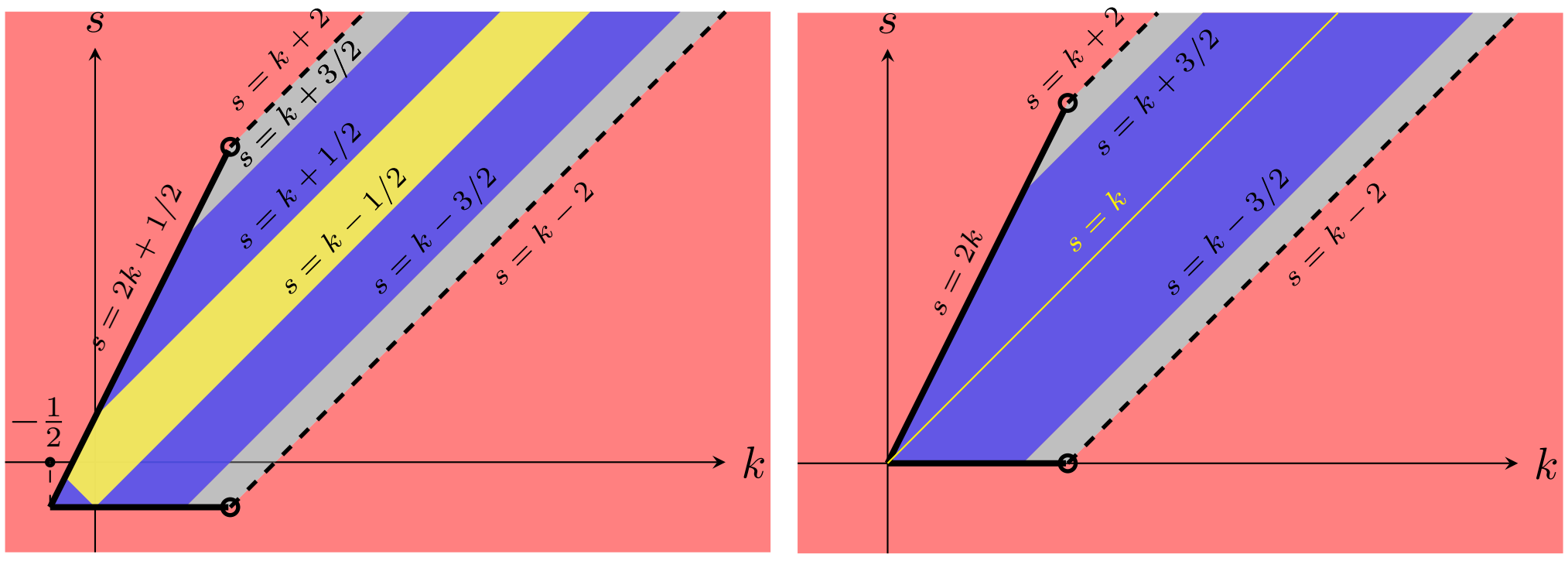
\begin{figure}[h]
        \centering
        \begin{minipage}{0.45\textwidth}
            \centering
            \begin{tikzpicture}[scale= 0.77]       

                \fill[red!50, even odd rule] 
                    (-1,-1) rectangle (7.5,5) 
                    (-1/2,-1/2) -- (3/2,-1/2) -- (7,5) -- (3,5) -- (3/2,3.5) -- cycle
                    (-1/2,-1/2) -- (1,-1/2) -- (6.5,5) -- (3.5,5) -- (1,2.5) -- cycle
                    (0,-1/2) -- (5.5,5) -- (4.5,5) -- (0,0.5) -- (-0.33, -0.16) -- cycle;
            
                \draw[->] (-1,0) -- (7,0) node[right] {$k$};
                \draw[->] (0,-1) -- (0,4.6) node[above] {$s$};

                \begin{scope}
                    \fill[gray, opacity=0.5] (-1/2,-1/2) -- (3/2,-1/2) --(7,5) --(3, 5) -- (3/2,3/2+2)  --cycle;
                \end{scope}

                \begin{scope}
                    \fill[blue!70, opacity=0.8] (-1/2,-1/2) -- (1,-1/2) --(13/2,5) --(7/2, 5) -- (1,1+3/2)  --cycle;
                \end{scope}

                \begin{scope}
                    \fill[yellow!80, opacity=0.9] (0,-1/2) -- (11/2,5) --(9/2,5) --(0,1/2) -- (-1/3,-2/3+1/2)  --cycle;
                \end{scope}
                \draw[dashed,domain=3/2:3, black,line width=1pt] plot (\x, {\x + 2});
            
                \path let \p1 = (3/2,3/2+2), \p2 = (3, 3+2) in node[above=0pt, rotate={atan2((\y2-\y1),\x2-\x1)}] at ($(\p1)!0.5!(\p2)$) {\tiny{$s = k + 2$}};
            
                \path let \p1 = (1,1+3/2), \p2 = (4, 4+3/2) in node[above=-6pt, rotate={atan2((\y2-\y1),\x2-\x1)}] at ($(\p1)!0.5!(\p2)$) {\tiny{$s = k + 3/2$}};

                \path let \p1 = (1,1+3/2), \p2 = (4, 4+3/2) in node[above=-6pt, rotate={atan2((\y2-\y1),\x2-\x1)}] at ($(\p1)!0.5!(\p2)$) {\tiny{$s = k + 3/2$}};

                \path let \p1 = (0,1/2), \p2 = (5, 5+1/2) in node[above=-4 pt, rotate={atan2((\y2-\y1),\x2-\x1)}] at ($(\p1)!0.5!(\p2)$) {\tiny{$s = k + 1/2$}};

                \path let \p1 = (0,-1/2), \p2 = (6, 6-1/2) in node[above=-4 pt, rotate={atan2((\y2-\y1),\x2-\x1)}] at ($(\p1)!0.5!(\p2)$) {\tiny{$s = k - 1/2$}};

                \path let \p1 = (1,-1/2), \p2 = (7, 7-3/2) in node[above=-4 pt, rotate={atan2((\y2-\y1),\x2-\x1)}] at ($(\p1)!0.5!(\p2)$) {\tiny{$s = k - 3/2$}};

                \path let \p1 = (3/2,-1/2), \p2 = (8, 8-2) in node[below=0 pt, rotate={atan2((\y2-\y1),\x2-\x1)}] at ($(\p1)!0.5!(\p2)$) {\tiny{$s = k - 2$}};

                \path let \p1 = (-1/2,-1/2), \p2 = (2, 4+1/2) in node[above=0 pt, rotate={atan2((\y2-\y1),\x2-\x1)}] at ($(\p1)!0.5!(\p2)$) {\tiny{$s = 2k + 1/2$}};

                \draw[dashed,black] (-1/2,-1/2)-- (-1/2,0)  node[above, xshift= -3pt] {\small{$-\frac{1}{2}$}};

                \draw[line width=1pt] (-1/2,0) circle (1pt);
                
                \draw[dashed, domain=3/2:7, black,line width=1pt] plot (\x, {\x - 2});
    
                \draw[line width=1.5 pt] (-1/2,-1/2) -- (1.48,-0.5);
    
                \draw[line width=1pt] (1.5,-1/2) circle (2.5pt);
    
                \draw[line width=1.5 pt] (-1/2,-1/2) -- (1.48,2*1.48+1/2);
    
                \draw[line width=1pt] (1.5,7/2) circle (2.5pt);
                
            \end{tikzpicture}
        \end{minipage}
        \begin{minipage}{0.45\textwidth}
            \centering
            \begin{tikzpicture}[scale= 0.77]

                \fill[red!50, even odd rule] 
                    (-1,-1) rectangle (7.5,5) 
                    (0,0) -- (2,0) -- (7,5) -- (3,5) -- (2,4) -- cycle
                    (0,0) -- (1.5,0) -- (6.5,5) -- (3.5,5) -- (1.5,3) -- cycle;

                \draw[->] (-1,0) -- (7,0) node[right] {$k$};
                \draw[->] (0,-1) -- (0,4.6) node[above] {$s$};

                \begin{scope}
                    \fill[gray, opacity=0.5] (0,0) -- (2,0) --(7,5) --(3, 5) -- (2,4)  --cycle;
                \end{scope}   
               
                \begin{scope}
                    \fill[blue!70, opacity=0.8] (0,0) -- (3/2,0) --(13/2,5) --(7/2, 5) -- (3/2,3)  --cycle;
                \end{scope}                    \draw[dashed,domain=2:3, black,line width=1pt] plot (\x, {\x + 2});
            
                \path let \p1 = (1.55,1.55+2), \p2 = (3, 3+2) in node[above=0pt, rotate={atan2((\y2-\y1),\x2-\x1)}] at ($(\p1)!0.5!(\p2)$) {\tiny{$s = k + 2$}};
            
                \path let \p1 = (1.5,1.5+3/2), \p2 = (4, 4+3/2) in node[below= - 2pt, rotate={atan2((\y2-\y1),\x2-\x1)}] at ($(\p1)!0.5!(\p2)$) {\tiny{$s = k + 3/2$}};

                \path let \p1 = (1,-1/2), \p2 = (7, 7-3/2) in node[above=-4 pt, rotate={atan2((\y2-\y1),\x2-\x1)}] at ($(\p1)!0.5!(\p2)$) {\tiny{$s = k - 3/2$}};

                \path let \p1 = (3/2,-1/2), \p2 = (8, 8-2) in node[below=0 pt, rotate={atan2((\y2-\y1),\x2-\x1)}] at ($(\p1)!0.5!(\p2)$) {\tiny{$s = k - 2$}};

                \path let \p1 = (0,0), \p2 = (2, 4) in node[above=0 pt, rotate={atan2((\y2-\y1),\x2-\x1)}] at ($(\p1)!0.5!(\p2)$) {\tiny{$s = 2k$}};
                
                \draw[dashed, domain=2:7, black,line width=1pt] plot (\x, {\x - 2});
    
                \draw[line width=1.5 pt] (0,0) -- (1.98,0);
    
                \draw[line width=1pt] (2,0) circle (2.5pt);
    
                \draw[line width=1.5 pt] (0,0) -- (1.97,2*1.97);
    
                \draw[line width=1pt] (2,4) circle (2.5pt);

                \path let \p1 = (0,0), \p2 = (5,5) in
                node[above, rotate={atan2((\y2-\y1),\x2-\x1)}] at ((\x1/2+\x2/2,\y1/2+\y2/2) {\tiny{\color{yellow}{$s = k$}}};

                \draw[domain=0:5, yellow] plot (\x, {\x});
                
            \end{tikzpicture}
            
        \end{minipage}
    
            \caption{Regularity regions of LWP with $a \in (1/2,\infty)\setminus\{1\}$ (left) and $a=1/2$ (right) for initial data $(u_0,v_0) \in H^k(\R)\times H^s(\R)$. The yellow region denotes the LWP results established by Barbosa \cite{barbosa}. The set \eqref{equation intro nls definition A^0} comprises the blue and yellow areas, including a segment of the solid black line, whereas \eqref{equation intro nls definition A_a} is the union of \eqref{equation intro nls definition A^0} with the gray zone and the full solid black line. In the red region, the problem is analytically ill-posed (Theorem \ref{theorem intro nls ill-posedness}).} 
            \label{figure LWP a>=1/2}
        \end{figure}

         \begin{figure}[h]
        \centering
        \begin{minipage}{0.45\textwidth}
            \centering
            \begin{tikzpicture}[scale= 0.77]

                \fill[red!50, even odd rule] 
                (-1,-1.5) rectangle (7.5,5) 
                (0,-1/2) -- (-1/2,0) -- (9/2,5) -- (0,1/2) -- (-1/3, -1/6) -- cycle
                (0,-1/2) -- (11/2,5) -- (9/2,5) -- (0,1/2) -- (-1/3, -1/6) -- cycle;
            
                \draw[->] (-1,0) -- (7,0) node[right] {$k$};
                \draw[->] (0,-1.5) -- (0,4.6) node[above] {$s$};

                \fill[gray, opacity=0.5] (0,-1/2) -- (-1/2,0) --(9/2,5) --(0,1/2) -- (-1/3,-2/3+1/2)  --cycle;

                \fill[blue!70, opacity=0.8] (0,-1/2) -- (-1/2,0) --(9/2,5) --(0,1/2) -- (-1/3,-2/3+1/2)  --cycle;
                
                \fill[yellow!80, opacity=0.9] (0,-1/2) -- (11/2,5) --(9/2,5) --(0,1/2) -- (-1/3,-2/3+1/2)  --cycle;
                
                \path let \p1 = (0,1/2), \p2 = (5, 5+1/2) in node[above=-4 pt, rotate={atan2((\y2-\y1),\x2-\x1)}] at ($(\p1)!0.5!(\p2)$) {\tiny{$s = k + 1/2$}};

                \path let \p1 = (0,-1/2), \p2 = (6, 6-1/2) in node[above=-4 pt, rotate={atan2((\y2-\y1),\x2-\x1)}] at ($(\p1)!0.5!(\p2)$) {\tiny{$s = k - 1/2$}};

                \draw[black, domain=-1/2:0, black,line width=1pt] plot (\x, {-\x - 1/2});

                \draw[black, domain=-1/2:-1/2+5, black,line width=1pt] plot (\x, {\x + 1/2});
                
                \draw[black, domain=0:1/2+5, black,line width=1pt] plot (\x, {\x - 1/2});
                
            \end{tikzpicture}
        \end{minipage}
        \begin{minipage}{0.45\textwidth}
            \centering
            \begin{tikzpicture}[scale=0.77]       
                \draw[->] (-1,0) -- (7,0) node[right] {$k$};
                \draw[->] (0,-1.5) -- (0,4.6) node[above] {$s$};

                \fill[gray, opacity=0.5] (-3/4,0) --(-3/4,-3/4) --(-1/2,-1) -- (1,-1) --   (7,5) --(3, 5)-- (1/2,1/2+2)  --cycle;
               
                \fill[blue!70, opacity=0.8] (-3/4,-1/2) --(-3/4,-3/4) --(-1/2,-1) -- (1/2,-1) --   (13/2,5) --(7/2, 5) -- (1/2,2)  --cycle;
                
                \fill[yellow!80, opacity=0.9] (0,-1) -- (6,5) --(4,5) --(0,1) -- (-2/3,-4/3+1)  --cycle;

                \fill[green, opacity = 0.5] (-3/4,0) -- (-1,-1/2) --(-1,-1) --(-1/2,-1) -- (-3/4,-3/4)  --cycle;
                
                \fill[red, opacity=0.5] (-3/4,0) -- (1/2,1/2+2)  --(3, 5) --(-1.4, 5) --(-1.4, -1) -- (-1,-1)-- (-1,-1/2)  -- cycle;

                \fill[red, opacity=0.5] (1,-1) --   (7,5) -- (7.5,5) -- (7.5,-1) -- cycle;

                \fill[red, opacity=0.5] (-1.4,-1) -- (7.5,-1) -- (7.5,-1.5) -- (-1.4,-1.5)-- cycle;

                \draw[dashed, domain=-1:1/2, black, line width=1pt] plot (\x, {2*\x +3/2});

                \draw[dashed, domain=1/2:3, black, line width=1pt] plot (\x, {\x +2});
    
                \draw[dashed,black, line width=1pt] (-1,-1/2) -- (-1,-1);

                \draw[dashed,black, line width=1pt] (-1,-1) -- (1,-1); 
                
                \draw[dashed, domain=1:7, black, line width=1pt] plot (\x, {\x - 2});
    
                \fill (-3/4,0) circle (1.7 pt);
                
                \node[above= 1 pt, xshift = -4pt] at (-3/4,0) {\small{$-\frac{3}{4}$}};

                \path let \p1 = (0.5,0.5+2), \p2 = (3, 3+2) in node[above=-1pt, rotate={atan2((\y2-\y1),\x2-\x1)}] at ($(\p1)!0.5!(\p2)$) {\tiny{$s = k + 2$}};
            
                \path let \p1 = (0.3,0.3+3/2), \p2 = (4, 4+3/2) in node[above=-6pt, rotate={atan2((\y2-\y1),\x2-\x1)}] at ($(\p1)!0.5!(\p2)$) {\tiny{$s = k + 3/2$}};

                \path let \p1 = (0,1), \p2 = (4, 4+1) in node[below=-2 pt, rotate={atan2((\y2-\y1),\x2-\x1)}] at ($(\p1)!0.5!(\p2)$) {\tiny{$s = k + 1$}};

                \path let \p1 = (0,-1), \p2 = (6, 5) in node[above=-2 pt, rotate={atan2((\y2-\y1),\x2-\x1)}] at ($(\p1)!0.5!(\p2)$) {\tiny{$s = k - 1$}};

                \path let \p1 = (1/2,-1), \p2 = (13/2, 5) in node[above=-4 pt, rotate={atan2((\y2-\y1),\x2-\x1)}] at ($(\p1)!0.5!(\p2)$) {\tiny{$s = k - 3/2$}};

                \path let \p1 = (1,-1), \p2 = (7, 5) in node[below=0 pt, rotate={atan2((\y2-\y1),\x2-\x1)}] at ($(\p1)!0.5!(\p2)$) {\tiny{$s = k - 2$}};

                \path let \p1 = (-3/4,-1/2), \p2 = (1/2, 2) in node[below=-6 pt, rotate={atan2((\y2-\y1),\x2-\x1)}] at ($(\p1)!0.5!(\p2)$) {\tiny{$s = 2k + 1$}};

                \path let \p1 = (-3/4+0.4,0.8), \p2 = (1/2, 5/2) in node[above, rotate={atan2((\y2-\y1),\x2-\x1)}] at ($(\p1)!0.5!(\p2)$) {\tiny{$s = 2k + 3/2$}};

            \end{tikzpicture}
            
        \end{minipage}
    
            \caption{Regularity regions of LWP with $a =1$ (left) and $a \in (-\infty,1/2)\setminus\{0\}$ (right) for initial data $(u_0,v_0) \in H^k(\R)\times H^s(\R)$.  The yellow region denotes the LWP results established in \cite{barbosa} (for $a>0$). The set \eqref{equation intro nls definition A^0} comprises the blue and yellow areas. For $a<1/2$, we extend the LWP theory to the grey (Section \ref{sec:faroff}) and green regions (Section \ref{sec:lowreg}). In the red region, the problem is analytically ill-posed (Theorem \ref{theorem intro nls ill-posedness}).} 
            \label{figure LWP a=1,a<1/2}
        \end{figure}
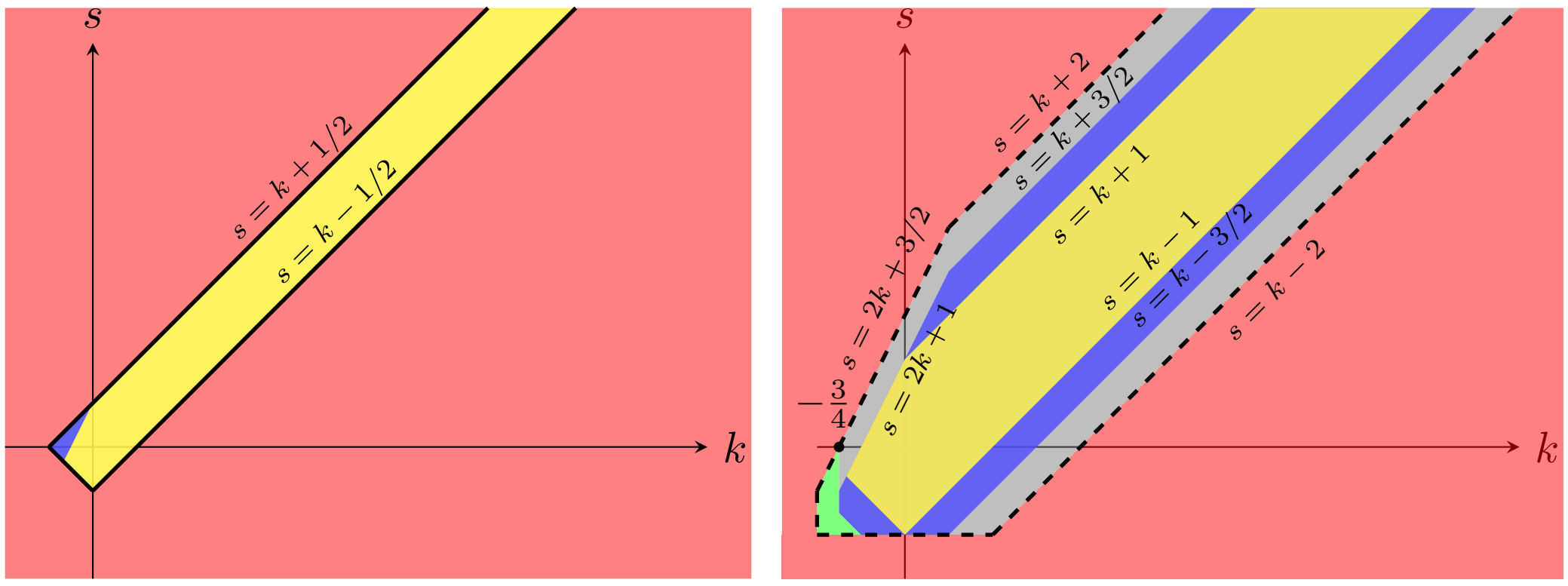

\medskip

We split the remaining region $\A_a\setminus \A_a^0$ as \eqref{S+}, \eqref{eq:S-} and \eqref{S_low}, where the first set defined by the relations
\begin{equation}\label{S+}\tag{$S_a^+$}
       \begin{cases}
             \displaystyle    k>-\frac{3}{4}, \text{ } \min \left\{2k+1, k+\frac{3}{2}\right\}\leq s < \min \left\{2k+\frac{3}{2}, k+2\right\} ,  &\text{if } a < 1/2, \\
            \displaystyle   \text{ }  s \leq 2k, \text{ }  k+\frac{3}{2}\leq  s< k+2 ,  &\text{if } a= 1/2, \\
            \displaystyle  \text{ } s \leq 2k+\frac{1}{2}, \text{ }  k+\frac{3}{2}\leq s< k+2    &\text{if } a > 1/2,\ a\neq 1,\\
        \end{cases}
  \end{equation}
  the second by
\begin{equation}\label{eq:S-}\tag{$S_a^-$}
        \begin{cases}
            \displaystyle   \text{ } \max \left\{-1, k-2\right\}< s\leq k-\frac{3}{2},  &\text{if } a < 1/2, \\
            \displaystyle  \text{ }  s \geq 0, \text{ }  k-2< s\leq  k-\frac{3}{2}  ,  &\text{if } a=1/2, \\
            \displaystyle  \text{ } s\geq -\frac{1}{2}, \text{ }  k-2< s\leq k-\frac{3}{2}    ,   &\text{if } a > 1/2,\\
        \end{cases}
\end{equation}
and finally
\begin{equation}\label{S_low}\tag{$S_{\text{low}}$}
\begin{cases}
-1<s<2k+\frac32,\ -1<k\le \max\{-\frac34, -\frac32-s\} & \text{ if }a<\frac12,\\
\emptyset & \text{ if }a\ge \frac12.
\end{cases}
\end{equation}
        The \emph{far-off diagonal} strips \eqref{S+}-\eqref{eq:S-} correspond
         to the  gray regions in Figures \ref{figure LWP a>=1/2} and \ref{figure LWP a=1,a<1/2}, while the \emph{low-regularity} region \eqref{S_low} is the green region in Figure \ref{figure LWP a=1,a<1/2}.

\medskip

In the far-off diagonal regime \eqref{S+}-\eqref{eq:S-}, we perform an integration-by-parts in the unfavorable frequency regions (where the resonance function is large) in the spirit of \cite{CLS, Rafael} for the KdV-NLS and Hirota-Satsuma systems, which can be traced back to \cite{bit, GMS, kishimoto, OS12}. This procedure allows us to first construct the solution in a lower regularity level (which lies in the near-diagonal regime) and then recover the high regularity by leveraging the nonlinear smoothing effect in $H^k(\R)\times H^s(\R)$. We stress that this regularity gain is not achievable directly in Fourier restriction norm spaces, only in the flow space $C_tH^k(\R)\times C_tH^s(\R)$. As a direct consequence of this well-posedness proof, we  derive a persistence of regularity result, which gives Theorem \ref{theorem intro nls GWP} when coupled with the results of Barbosa \cite{barbosa}.

\medskip

In the low-regularity regime \eqref{S_low}, the above persistence argument does not work: indeed, there is no lower regularity (not even near the diagonal case) where we can run a fixed-point argument. Recently, the first author, together with Chapouto and Ramos, formalized an argument that allows us to exploit large-resonance unfavorable regions via an infinite normal form reduction coupled with a gauge transform \cite{CCR, CCR2}. The methodology is actually quite general (relying on some combinatorial arguments and on multilinear estimates of arbitrary order) and can be readily applied in \eqref{2nls}. This is the first adaptation of the method to a system of dispersive equations and one of the main highlights is the robustness of the gauge argument, which is almost impervious to the passage to coupled systems.

\medskip

As a consequence of the analysis performed in the derivation of the associated multilinear estimates, we can identify precisely the frequency interactions leading to the regularity obstructions in Theorem \ref{theorem intro nls general LWP}. This allows us to construct suitable counterexamples for local well-posedness and prove Theorem \ref{theorem intro nls ill-posedness}.

\bigskip

The rest of this work is organized as follows. In Section \ref{sec:prelim}, we introduce the Fourier restriction norm spaces and reduce the derivation of multilinear estimates to some frequency-restricted estimates. In Section \ref{sec:neardiagonal}, we prove local well-posedness in the near-diagonal regime \ref{equation intro nls definition A^0} and show the optimality of the bilinear estimates. In Section \ref{sec:faroff}, we perform a normal form reduction (Subsection \ref{section nls normal form}), prove the required multilinear estimates (Subsection \ref{sec:multilin1}) and prove well-posedness in the far-off diagonal regime (Subsection \ref{sec:lwp_A1}). In Section \ref{sec:lowreg}, we apply the gauge transform method to \eqref{2nls} and conclude the proof of Theorem \ref{theorem intro nls general LWP}. Finally, Section \ref{section nls ill-posedness} is devoted to the proof of Theorem \ref{theorem intro nls ill-posedness}.

\medskip

\noi\textbf{Notation.} Given real numbers $A,B$, we write $A \les B$ if there exists $C>0$ such that $A \le CB$, and $A \ll B$ if $0<C< 10^{-10}$. If $A\les B$ and $B\les A$, we say that $A\sim B$. Additionally, $|A| \simeq |B|$ if $\max(|A|,|B|) \gg \big| |A| - |B| \big|$.
The notations $\al +$ and $\al-$ stand for $\al+\eps$ and $\al-\eps$ for any $\eps>0$, respectively.

\medskip

\noi\textbf{Acknowledgements.} S.C. was partially supported by Funda\c{c}\~ao para a Ci\^encia e Tecnologia (FCT), through CAMGSD (project UID/04459/2025) and project SHADE (project 2023.17881.ICDT, 
DOI 10.54499/ 2023.17881.ICDT). R.D. was supported by FCT/Portugal via projects CAMGSD and IST-ID, the FCT PhD grant
UI/BD/153714/2022, and the FAPERN public funding call No. 13/2022 for international doctoral studies. R.D. is also grateful to Jorge Silva for his guidance as PhD co-supervisor and for many fruitful discussions in the last two years.

\medskip

\noi\textbf{AI statement.} The authors declare that generative AI was not used in the research or
preparation of this manuscript.

\section{Preliminaries}\label{sec:prelim}

In order to construct the solutions to \eqref{2nls}, we will need appropriate function spaces and the associated (multilinear) estimates. We consider the classical Fourier restriction norm spaces (see \cite{bourg1, bourg2, KlainermanMachedon, tao_book}) associated to each component of \eqref{2nls},
\begin{equation}
X^{k,b}=\left\{u\in \mathcal{S}'(\R^2): \jap{\tau+\xi^2}^b\jap{\xi}^k\F_{t,x}u(\tau,\xi)\in L^2(\R^2)\right\},\quad k, b\in\R,
\end{equation}
\begin{equation}
Y^{s,b}=\left\{v\in \mathcal{S}'(\R^2): \jap{\tau+a\xi^2+\lambda}^b\jap{\xi}^s\F_{t,x}v(\tau,\xi)\in L^2(\R^2)\right\},\quad s, b\in\R,
\end{equation}
equipped with the natural norms
$$
\|u\|_{X^{k,b}}=\| \jap{\tau+\xi^2}^b\jap{\xi}^k\F_{t,x}u \|_{L^2}, \quad \|v\|_{Y^{s,b}}=\| \jap{\tau+a\xi^2+\lambda}^b\jap{\xi}^s\F_{t,x}v \|_{L^2}.
$$
Given a time $T>0$, we consider the local-in-time Fourier restriction norm spaces, which are defined as
$$
X_T^{k,b}=\left\{u\in \mathcal{D}'((0,T)\times \R): u\equiv w\big|_{(0,T)}\text{ for some }w\in X^{k,b}\right\},
$$
and analogously for $Y^{s,b}_T$. These are Banach spaces under the induced quocient norm.

Now we move onto the control of the nonlinear terms in these spaces.
Given a multiplier $m: \R^{n} \rightarrow \C$, suppose that we have a $n$-linear form $\Nl$ satisfying
    \begin{align*}\label{equation nonlinearity form}
        \F_x &\Nl[g_1, \cdots, g_{n}](\xi) \\&= \int_{\Gamma_\xi} m( \xi_1, \cdots, \xi_{n}) \F_x g_1(\xi_1) \cdots \F_x g_p(\xi_p) \F_x \overline{g_{p+1}}(\xi_{p+1}) \cdots \F_x \overline{g_n}(\xi_{n}) \, d\xi_1 \cdots d\xi_{n-1},
    \end{align*}
    for some $0\le p\le n$, where $\Gamma_\xi$ is the convolution hyperplane\footnote{If no confusion may arise, we will  assume implicitly the convolution relation throughout this work.}
    \[\Gamma_\xi \coloneqq \left\{(\xi_1, \cdots, \xi_n) \in \R^n : \xi = \sum_{j=1}^n\xi_j \right\}.\]

   Let $J_u \subset\{ \emptyset,1, \cdots, n \}$ be the set of indices associated with the $u$-factors and $J_v =\{ \emptyset,1, \cdots, n\} \setminus J_u$ the set of indices associated with the $v$-factors.  Accordingly, we define the phase $\phi_j$ corresponding to each equation in \eqref{2nls} as 
    $$\phi_j \coloneqq 
    \begin{cases}
        -\xi^2, & \text{if } j \in J_u, \\
        -a\xi^2-\lambda, & \text{if } j \in J_v.
    \end{cases}$$
    and the associated Fourier restriction norm space as
$$Z_j^{s,b}\coloneqq 
    \begin{cases}
        X^{s,b}, & \text{if } j \in J_u, \\
        Y^{s,b}, & \text{if } j \in J_v.
    \end{cases}$$

    Our goal for the rest of this section is to present several sufficent conditions for the validity of  the multilinear estimate
    \begin{equation}\label{equation multilinear estimate}
        \|\Nl[g_1, \cdots, g_{n}]\|_{Z^{s,b'}} \lesssim \prod_{j=1}^{n} \|g_j\|_{Z_j^{s_j,b}}, 
    \end{equation}
    for some $s, s_j \in \R$ and\footnote{From now on, $b$ and $b'$ will be fixed.}  $b=\frac12 +$, $b'=-\frac12+$. Define the total phase
    \begin{equation}\label{equation total phase}
        \Phi = -\phi(\xi) + \sum_{j=1}^{p} \phi_j(\xi_j) - \sum_{j=p+1}^{p+l} \phi_j(-\xi_j).
    \end{equation}
\noi The following lemmas provide sufficient conditions for \eqref{equation multilinear estimate} to hold.

    \begin{lemma}[{\cite[Lemma 3.1]{CLS}}]\label{lemma CHS}
        Let $n=2$. Suppose that for every $M > 1$ and $\alpha \in \R$,
        \begin{equation}
             \sup_{\xi} \int_{\xi = \xi_1+ \xi_2} \frac{|m|^2 \langle \xi \rangle^{2s}}{ \langle \xi_1 \rangle^{2s_1}\langle \xi_2 \rangle^{2s_2}} \mathbbm{1}_{|\Phi - \alpha| < M} \, d \xi_1 \lesssim \langle \alpha \rangle^{1-} M.
        \end{equation}
        Then the estimate \eqref{equation multilinear estimate} holds.
    \end{lemma}

    \begin{remark}
        This lemma remains valid if the supremum is taken over any $\xi_j$ and the integration is performed with respect to another frequency.
    \end{remark}
    
    Following an argument similar to the proof of \cite[Lemma 3.1]{CLS}, we obtain the following result:\footnote{ Note that, in \cite{CLS}, the estimate corresponding to \eqref{inequality CHS alpha xi_j} features $ \langle \alpha \rangle^{1-} $ instead of $ \langle \alpha \rangle $. However, a closer inspection of the proof reveals that \eqref{inequality CHS alpha xi_j} may be adopted as assumption, provided that $b>1/2$.} 
    
    \begin{lemma}\label{lemma CHS phase comparable to alpha}
        Suppose that, for all $\alpha, M \in \R$ with $|\alpha| \gtrsim M > 1$, we have
        \begin{equation}\label{inequality CHS alpha xi}
            \sup_{\xi} \int \frac{|m|^2 \langle \xi \rangle^{2s}}{ \prod_{j=1}^n \langle \xi_j \rangle^{2s_j}} \mathbbm{1}_{|\Phi - \alpha| < M} \, d \xi_1 \dots d \xi_{n-1} \lesssim \langle \alpha \rangle^{1-} M,
        \end{equation}          
        and
        \begin{equation}\label{inequality CHS alpha xi_j}
            \sup_{l=1, \dots, n} \left( \sup_{\xi_l} \int \frac{|m|^2 \langle \xi \rangle^{2s}}{ \prod_{j=1}^n \langle \xi_j \rangle^{2s_j}} \mathbbm{1}_{|\Phi - \alpha| < M} \, d \eta_1 \dots d \eta_{n-1} \right) \lesssim \langle \alpha \rangle M,
        \end{equation}
        where $\{\eta_1, \dots, \eta_{n-1}\} = \{\xi_1, \dots, \xi_n\} \setminus \{\xi_l\}$. Then the estimate \eqref{equation multilinear estimate} holds.
    \end{lemma}
    
    In the subsequent lemmas, we denote $\Xi \coloneqq \max_{1 \leq j \leq n} \langle \xi_j \rangle$.
    
    \begin{lemma}[{\cite{COS} \& \cite[Lemma 3.5]{CLS}}]\label{lemma Schur's test with weight}
        Let $A$ be a non-empty proper subset of $\{\emptyset, 1, \dots, n\}$ and let $\M_1, \M_2: \R^{n+1} \rightarrow \R^+$. Suppose that
        $$ \M_1 \M_2 = \frac{|m|^2 \langle \xi \rangle^{2s}}{\prod_{j=1}^n \langle \xi_j \rangle^{2s_j}} \quad \text{and} \quad |m| \lesssim \Xi^N,$$
        for some $N \in \mathbb{N}$. Then, if
        \begin{equation}\label{equation fre schur}
            \sup_{\xi_{j \in A}, \alpha} \int \M_1 \Xi^{0+} \mathbbm{1}_{|\Phi - \alpha| < M} \, d\xi_{j \notin A} + \sup_{\xi_{j \notin A}, \alpha} \int \M_2 \Xi^{0+} \mathbbm{1}_{|\Phi - \alpha| < M} \, d\xi_{j \in A} \lesssim M,
        \end{equation}
        the estimate \eqref{equation multilinear estimate} holds.
    \end{lemma}
\begin{remark}
The proof of Lemma \ref{lemma Schur's test with weight} follows from an interpolation argument between $L^1$ and $L^\infty$ spaces. As such, we often refer to each estimate in \eqref{equation fre schur} as ``the two sides of the interpolation''.
\end{remark}
       
        \begin{lemma}\label{leminha nls}
            Let $n=3$ in \eqref{equation multilinear estimate}. Take $J=\{j_1,j_2\}\subset\{\emptyset, 1, 2, 3\}$. Suppose that, over the support of $m$,
            $$
            \M \coloneqq \frac{|m| \langle \xi \rangle^{s}}{\prod_{j=1}^3 \langle \xi_j \rangle^{s_j}}\lesssim \Xi^{1-}
            $$
            and that there exist indices $\{j_1, j_2, j_3, j_4\} = \{\emptyset, 1, 2, 3\}$ such that
            $$\left| \frac{\partial \Phi}{\partial \xi_{j_1}} \right| \gtrsim  \Xi  \quad \text{for } \xi_{j_3} \text{ and } \xi_{j_4} \text{ fixed},$$
            $$\left| \frac{\partial \Phi}{\partial \xi_{j_3}} \right| \gtrsim \Xi  \quad \text{for } \xi_{j_1} \text{ and } \xi_{j_2} \text{ fixed}.$$
Then estimate \eqref{equation multilinear estimate} holds.
        \end{lemma}

\begin{proof}
This is a direct application of Lemma \ref{lemma Schur's test with weight}. Take $\M_1=\M_2=\M$ and $A=J$. Performing a change of variables to the variable $\Phi$,
$$
\sup_{\xi_{j\in J}, \alpha} \int \M_1\Xi^{0+} \mathbbm{1}_{|\Phi - \alpha| < M} d\xi_{j_3} \lesssim \sup_{\xi_{j\in J}, \alpha} \int \frac{\M}{{\Xi}^{1-}} \mathbbm{1}_{|\Phi - \alpha| < M} d\Phi \lesssim \sup_{\xi_{j\in J}, \alpha} \int  \mathbbm{1}_{|\Phi - \alpha| < M} d\Phi \lesssim M.
$$
The estimate for $\M_2$ follows from similar computations.
\end{proof}

\section{Well-posedness in the near diagonal regime}\label{sec:neardiagonal}

The main goal of this section is to prove the local-wellposedness of \eqref{2nls} in the near-diagonal regima $\A_a^0$.

        \begin{proposition}[Local well-posedness in $\A_a^0$]\label{proposition nls direct LWP}
            Let  $(k,s) \in \Rnls^0$, and $(u_0,v_0) \in H^k(\R) \times H^s(\R)$. Thus, there exists a time $T = T(\|u_0\|_{H^k} + \|v_0\|_{H^s}) > 0$ and a unique (strong integral) solution
            \[
            (u,v) \in X_T^{k,b} \times Y_T^{s,b}
            \]
            to the system \eqref{2nls} on the interval $[0,T]$. Moreover, the flow depends analytically on the initial data.
        \end{proposition}

  The proof of Proposition \ref{proposition nls direct LWP} follows from a standard fixed-point argument (see, for example, \cite[Section 7.4]{linaresponce}) once we show the adequate bilinear estimates (Lemmas \ref{lemma estimate bar uv} and \ref{lemma estimate uu}). Then, in Subsection \ref{sec:failure}, we prove the failure of these estimates for admissible regularities outside of $\A_a^0$.

\subsection{Bilinear estimates}\label{section nls bilinear estimates}
        \begin{lemma}\label{lemma estimate bar uv} 
            Let $(k,s) \in \A_a^0$. Then,
            \begin{equation}\label{estimate bar uv}
                \|\bar{u}v \|_{X^{k,b'}} \lesssim \|u\|_{X^{k,b}}\|v\|_{Y^{s,b}}.
            \end{equation}
        \end{lemma}

        \begin{proof}
            According to \eqref{equation total phase}, the total phase for $\bar{u}v$ is $\Phi^u=  \xi^2+ \xi_1^2 -a \xi_2^2-\lambda$. Let 
            \[\mathcal{M} = \frac{\langle \xi \rangle^k}{\langle \xi_1 \rangle^k \langle \xi_2 \rangle^s}.\]  
           
            If all frequencies are bounded, the estimate \eqref{estimate bar uv} follows directly from Lemma \ref{lemma CHS}. Hence, for the remainder of the proof, we assume $|\xi_j| \gg 1$ for at least one $j \in \{\emptyset, 1, 2\}$. During the proofs, the following derivatives will be useful:
            \begin{equation}
                \begin{aligned}
                    |\partial_\xi\Phi^u| &\sim |\xi-a \xi_2| \quad&&\text{for } \xi_1 \text{ fixed,} \\
                    |\partial_{\xi_1}\Phi^u| &\sim |\xi_1+a \xi_2 | \quad&&\text{for } \xi \text{ fixed,} \\
                    |\partial_{\xi}\Phi^u| &\sim | \xi+ \xi_1| \quad&&\text{for } \xi_2 \text{ fixed.}
                \end{aligned}
            \end{equation}
            
We will split the analysis into several regions and use as workhorse lemma either Lemma \ref{lemma CHS phase comparable to alpha} (in which case we suppose that $1<M\lesssim |\alpha|$) or Lemma \ref{lemma CHS}.
            
            \vspace{2mm}
            \noindent \underline{\textbf{Case A:} $|\xi_2| \ll |\xi_1|$. Workhorse Lemma \ref{lemma CHS phase comparable to alpha}.}
            \smallskip
            
            In this regime, $\xi \simeq \xi_1$ and $\mathcal{M} \sim \langle \xi_2 \rangle^{-s}$. Since $|\alpha|\gtrsim |\Phi^u| \sim |\xi|^2$, 
\begin{align*}
\sup_{\xi} \int \M^2\ind_{|\Phi^u-\alpha| < M} \, d\xi_1 &\lesssim \sup_{\xi} \int \jap{\xi_2}^{-2s}\ind_{|\Phi^u-\alpha| < M} \, d\xi_1 \\&\lesssim
            \sup_{\xi} \int \jap{\xi_2}^{-2s}|\xi|^{-1}\ind_{|\Phi^u-\alpha| < M} \, d\Phi^u\\&\lesssim  \sup_{\xi} \int |\Phi^u|^{1-}\ind_{|\Phi^u-\alpha| < M} \, d\Phi^u\lesssim \jap{\alpha}^{1-}M,
\end{align*}
for $s>-1$.
             The same argument applies when $\xi_1$ or $\xi_2$ are fixed.
    
            \vspace{2mm}
            \noindent \underline{\textbf{Case B:} $|\xi_2| \gg |\xi_1|$. }
            \smallskip
            
            In this situation, $\xi \simeq \xi_2$ and $\mathcal{M} \sim |\xi|^{k-s} \langle \xi_1 \rangle^{-k}$. Observe that the phase $\Phi^u$ exhibits distinct behaviors for $a=1$ and $a \neq 1$ (cf. \eqref{equation nls phi^u}). We thus distinguish two scenarios:
            
            \vspace{2mm}
            \noindent $\bullet$ $a \neq 1$, (Workhorse Lemma \ref{lemma CHS phase comparable to alpha}): once again, $|\alpha|\sim |\Phi^u| \sim |\xi|^2$,  Performing a change of variables,
            \[ \sup_{\xi} \int |\xi|^{2k-2s} \langle \xi_1 \rangle^{-2k}\ind_{|\Phi^u-\alpha| < M} \, d\xi_1 \lesssim
            \sup_{\xi} \int |\xi|^{2k-2s-1} \langle \xi_1 \rangle^{-2k}\ind_{|\Phi^u-\alpha| < M} \, d\Phi^u \lesssim \langle \alpha \rangle^{1-}M,
            \]
            for $s>|k|-3/2$. The same bound holds when holding either $\xi_1$ or $\xi_2$ constant.
    
            \vspace{2mm}
            \noindent $\bullet$ $a = 1$, $|\xi_1| \lesssim 1$ (Workhorse Lemma \ref{lemma CHS}): since $\M \sim |\xi|^{k-s}$,
            \[ \sup_{\xi} \int_{|\Phi^u-\alpha| < M} |\xi|^{2k-2s} \, d\xi_1 \lesssim
            \sup_{\xi} \int_{|\Phi^u-\alpha| < M} |\xi|^{2k-2s-1} \, d\Phi^u \lesssim M,
            \]
            as $2k-2s-1\leq0$. 

            \smallskip
            
            \noindent $\bullet$ $a = 1$, $|\xi_1| \gg 1$ (Workhorse Lemma \ref{lemma CHS phase comparable to alpha}): using the relation $|\xi \xi_1| \sim |\Phi^u| \lesssim |\alpha|$,
\begin{align*}
\sup_{\xi_1} \int_{|\Phi^u-\alpha| < M} |\xi|^{2k-2s} | \xi_1 |^{-2k}  d\xi &\lesssim
            \sup_{\xi_1} \int_{|\Phi^u-\alpha| < M} |\xi|^{2k-2s} | \xi_1 |^{-2k-1}  d\Phi^u\\&\lesssim \sup_{\xi_1} \int_{|\Phi^u-\alpha| < M} |\xi\xi_1|^{1-}  d\Phi^u\lesssim \jap{\alpha}^{1-}M,
\end{align*}
            for $s>-3/2$. The same bound remains valid for $\xi$ (or $\xi_2$) fixed, since in this case $|\partial_{\xi_1 }\Phi^u| \sim |\xi_1 + \xi_2| = |\xi| \gtrsim |\xi_1|$.
    
            \vspace{2mm}
            \noindent \underline{\textbf{Case C:} $|\xi| \ll |\xi_1|$.}
            
            In this regime, $\M \sim \langle \xi\rangle^{k} |\xi_1|^{-k-s}$.
     The behavior of the total phase again depends on the value of $a$:
            
            \vspace{2mm}
            \noindent $\bullet$ $a \neq 1$ (Workhorse Lemma \ref{lemma CHS phase comparable to alpha}): since $|\xi_1|^2 \sim |\Phi^u| \lesssim |\alpha|$,
            \begin{align*}
\sup_{\xi_1} \int_{|\Phi^u-\alpha| < M} \langle \xi\rangle ^{2k} \langle \xi_1 \rangle^{-2k-2s} d\xi &\lesssim
            \sup_{\xi_1} \int_{|\Phi^u-\alpha| < M} \langle \xi\rangle ^{2k} \langle \xi_1 \rangle^{-2k-2s-1} d\Phi^u\\&\lesssim \sup_{\xi_1} \int_{|\Phi^u-\alpha| < M} |\xi_1|^{2-}  d\Phi^u\lesssim \jap{\alpha}^{1-}M,
            \end{align*}
            as $s> |k|-3/2$. The same estimate holds if $\xi$ or $\xi_2$ is held constant.

            \vspace{2mm}
            \noindent $\bullet$ $a = 1$, $|\xi| \lesssim 1$ (Workhorse Lemma \ref{lemma CHS}):  performing the cange of variables $\xi\mapsto \Phi^u$,
            \[ \sup_{\xi_1} \int_{|\Phi^u-\alpha| < M}  |\xi_1|^{-2k-2s}   \, d\xi \lesssim
            \sup_{\xi_1} \int_{|\Phi^u-\alpha| < M}  |\xi_1|^{-2k-2s-1}  \, d\Phi^u \lesssim M.
            \]

 \vspace{2mm}
            \noindent $\bullet$ $a = 1$, $|\xi| \gg1$ (Workhorse Lemma \ref{lemma CHS phase comparable to alpha}):
            Using $|\xi \xi_1| \sim |\Phi^u| \lesssim |\alpha|$,
             \[ \sup_{\xi} \int_{|\Phi^u-\alpha| < M}  |\xi|^{2k}|\xi_1|^{-2k-2s}   \, d\xi_1 \lesssim
            \sup_{\xi} \int_{|\Phi^u-\alpha| < M}  |\xi|^{2k-1}|\xi_1|^{-2k-2s}  \, d\Phi^u  \lesssim \langle \alpha \rangle^{1-} M.
            \]
            The same bound holds for $\xi_1$ (or $\xi_2$) fixed, since $|\partial_{\xi }\Phi^u| \sim |\xi - \xi_2| = |\xi_1| \gtrsim |\xi|$ in this regime.
            
            \vspace{2mm}
            \noindent \underline{\textbf{Case D:} $|\xi| \sim |\xi_1| \sim |\xi_2|$.}
            
            Here,  $\M \sim |\xi|^{-s}$ and the behavior of $\Phi^u$ depends on the dispersion ratio $a$.
            
            \vspace{2mm}
            \noindent $\bullet$ $a > 1/2$ (Workhorse Lemma \ref{lemma CHS}): since $a \neq 1/2$, either $|\xi+ \xi_1| \gtrsim |\xi|$ or $|\xi- a\xi_2| \gtrsim |\xi|$. In the first case,
            \[ \sup_{\xi_2} \int_{|\Phi^u-\alpha| < M}  |\xi|^{-2s}   \, d\xi_1 \lesssim
            \sup_{\xi_2} \int_{|\Phi^u-\alpha| < M}  |\xi|^{-2s-1}  \, d\Phi^u \lesssim M.
            \]
            In the second case, it suffices to switch the roles of $\xi_1$ and $\xi_2$ in the above inequality.
            \vspace{2mm}
            \noindent $\bullet$ $a < 1/2$ (Workhorse Lemma \ref{lemma CHS phase comparable to alpha}): consider 
            \[ I_2 \coloneqq \sup_{\xi_2} \int_{|\Phi^u-\alpha| <M} |\xi_2|^{-2s} d\xi_1. \]
            Note that $\Phi^u= 2(\xi_1+\xi_2/2)^2 + c(\xi_2)$ for some function $c(\xi_2)$. Setting $q \coloneqq \sqrt{2}(\xi_1 +\xi_2/2)$, a change of variables implies
 \begin{equation}\label{eq:provabilin1}
            I_2 \lesssim \sup_{\xi_2} |\xi_2|^{-2s} \int_{|q^2+c(\xi_2)| <M} dq \lesssim \sup_{\xi_2} |\xi_2|^{-2s} M^{1/2}.
 \end{equation}
Since $a<1/2$, $|\xi|^{-2s} \lesssim |\xi|^{2-} \sim |\Phi^u|^{1-} \lesssim |\alpha|^{1-}$ and we conclude that $I_2\lesssim \jap{\alpha}^{1-}M$. Analogous computations hold for $\xi_1$ or $\xi$ fixed.

 \vspace{2mm}
            \noindent $\bullet$ $a = 1/2$ (Workhorse Lemma \ref{lemma CHS}): since $s\ge 0$, the desired bound follows directly from \eqref{eq:provabilin1}.

        \end{proof}

        \begin{lemma} \label{lemma estimate uu}
            Let  $(k,s) \in \A_a^0$. Then,
            \begin{equation}\label{inequality bilinear estimate uu}
                \|u_1 u_2 \|_{Y^{s,b'}} \lesssim \|u_1\|_{X^{k,b}}\|u_2\|_{X^{k,b}}.
            \end{equation}
        \end{lemma}
            
        \begin{proof}
            The total phase is $\Phi^v =a\xi^2 - \xi_1^2 - \xi_2^2+\lambda$. Let 
            \[
            \mathcal{M} = \frac{\langle \xi \rangle^{s}}{\langle \xi_1 \rangle^{k} \langle \xi_2 \rangle^{k}}.
            \]  
            
            By symmetry, assume $|\xi_2| \leq |\xi_1|$ without loss of generality, which implies $|\xi| \lesssim|\xi_1|$. If $|\xi_1| \lesssim 1$, all frequencies are bounded and \eqref{inequality bilinear estimate uu} follows from Lemma \ref{lemma CHS}. Thus, we assume $|\xi_1| \gg 1$. As in the proof of Lemma \ref{lemma estimate bar uv}, the following derivatives will be useful:
            \begin{equation}
                \begin{aligned}
                    |\partial_\xi\Phi^v| &\sim |a\xi-\xi_2| \quad&&\text{for } \xi_1 \text{ fixed,} \\
                    |\partial_{\xi_1}\Phi^v| &\sim |\xi_1- \xi_2 | \quad&&\text{for } \xi \text{ fixed,} \\
                    |\partial_{\xi}\Phi^v| &\sim | a\xi- \xi_1| \quad&&\text{for } \xi_2 \text{ fixed.}
                \end{aligned}
            \end{equation}
            
            \vspace{2mm}
            \noindent \underline{\textbf{Case A:} $|\xi_2| \ll |\xi_1|$.} 
            
            In this regime, $\xi \simeq\xi_1$ and $ \mathcal{M} \sim |\xi|^{s-k} \langle \xi_2 \rangle^{-k}$.
        
            \vspace{2mm}
            \noindent $\bullet$ $a \neq 1$ (Workhorse Lemma \ref{lemma CHS phase comparable to alpha}): since $\xi \simeq \xi_1$, we have $|\Phi^v| \sim |\xi|^2$ and
            \[ \sup_{\xi} \int_{|\Phi^v-\alpha| <M} \frac{|\xi|^{2s-2k}}{\langle \xi_2 \rangle^{2k}} d\xi_1 \lesssim \sup_{\xi} \int_{|\Phi^v-\alpha| <M} \frac{|\xi|^{2s-2k -1}}{\langle \xi_2 \rangle^{2k}} d\Phi^v \lesssim \langle\alpha \rangle ^{1-} M.\]
            The cases where $\xi_1$ or $\xi_2$ is fixed follow similarly.
        
            \vspace{2mm}
            \noindent $\bullet$ $a = 1$, $|\xi_2|\lesssim 1$ (Workhorse Lemma \ref{lemma CHS}): a direct change of variables yields
            \[  \sup_{\xi} \int_{|\Phi^v-\alpha| <M} |\xi|^{2s-2k} d\xi_1 \lesssim \sup_{\xi} \int_{|\Phi^v-\alpha| <M} |\xi|^{2s-2k -1} d\Phi^v \lesssim  M.\]

            \vspace{2mm}
            \noindent $\bullet$ $a = 1$, $|\xi_2|\gg 1$ (Workhorse Lemma \ref{lemma CHS phase comparable to alpha}): using the relation $|\alpha|\gtrsim |\Phi^v| \sim |\xi \xi_2|$,
            \[  
            \sup_{\xi_2} \int_{|\Phi^v-\alpha| <M} |\xi|^{2s-2k}|\xi_2|^{-2k} \, d\xi_1 \lesssim \sup_{\xi_2} \int_{|\Phi^v-\alpha| <M} |\xi|^{2s-2k} |\xi_2|^{-2k-1} \, d\Phi^v \lesssim \langle\alpha \rangle ^{1-} M.
            \]
            An analogous bound holds for $\xi$ (or $\xi_1$) fixed, since $|\partial_{\xi_1} \Phi| \sim |-\xi_1+\xi_2|\sim |\xi|\gg |\xi_2|$ in this regime.
            
            \vspace{2mm} 
            \noindent \underline{\textbf{Case B:} $|\xi| \ll |\xi_1|$ (Workhorse Lemma \ref{lemma CHS phase comparable to alpha}).}
            
            In this case, $\xi_2 \simeq -\xi_1$, $\mathcal{M} \sim \langle \xi \rangle ^{s}|\xi_1|^{-2k}$ and $|\Phi^v| \sim |\xi_1|^2$. Hence
            \[  \sup_{\xi} \int_{|\Phi^v-\alpha| <M} \langle\xi\rangle^{2s}|\xi_2|^{-4k} d\xi_1 \lesssim \sup_{\xi} \int_{|\Phi^v-\alpha| <M} \langle\xi\rangle^{2s}|\xi_2|^{-4k-1} d\Phi^v \lesssim \langle\alpha \rangle ^{1-} M.\]
            The cases where $\xi_1$ or $\xi_2$ is fixed are analogous.
            
              \vspace{2mm} 
            \noindent \underline{\textbf{Case C:} $|\xi| \sim |\xi_1| \sim |\xi_2|$.} 
            
            Here, $\mathcal{M} \sim |\xi|^{s-2k}.$  We distinguish three scenarios:
            
            \vspace{2mm}
            \noindent $\bullet$ $a \in (-\infty, 1/2) \cup\{1\}$ (Workhorse Lemma \ref{lemma CHS phase comparable to alpha}): consider 
            \[  I \coloneqq\sup_{\xi} \int_{|\Phi^v-\alpha| <M} |\xi|^{2s-4k} d\xi_1. \]
            Note that
            \begin{equation}\label{equation phi^v quadratic}
                \Phi^v= -2\left(\xi_1-\frac{\xi}{2}\right)^2 + c(\xi),
            \end{equation}
            where $c(\xi)$ depends only on $\xi$. Setting $q \coloneqq \sqrt{2}(\xi_1 -\xi/2)$, 
            \begin{equation}\label{eq:provabilin2}
I \lesssim \sup_{\xi} |\xi|^{2s-4k} \int_{|q^2-c(\xi)| <M} dq \lesssim \sup_{\xi} |\xi|^{2s-4k} M^{1/2}. 
            \end{equation}
            Using the relation $|\xi|^{2s-4k} \lesssim |\xi|^{2-} \sim |\Phi^v|^{1-} \lesssim |\alpha|^{1-}$, which holds for $s<2k+1$, we conclude that $I \lesssim \langle\alpha \rangle ^{1-} M$. An analogous argument holds for fixed $\xi_1$ or $\xi_2$.

\vspace{2mm}
            \noindent $\bullet$ $a =1/2$ (Workhorse Lemma \ref{lemma CHS}): since $s<2k$, the estimate follows directly from \eqref{eq:provabilin2}.
        
            \vspace{2mm}
            \noindent $\bullet$ $a \in ( 1/2,\infty)\setminus \{1\}$ (Workhorse Lemma \ref{lemma CHS}): since $a \neq 1/2$, either $|a\xi-\xi_2| \gtrsim|\xi|$ or $|-\xi_1+\xi_2| \gtrsim|\xi|$. W.l.o.g., assuming $|a\xi-\xi_2| \gtrsim|\xi|$, we find
            \[  \sup_{\xi_1}\int_{|\Phi^v-\alpha| <M} |\xi|^{2s-4k} d\xi \lesssim \sup_{\xi_1} \int_{|\Phi^v-\alpha| <M} |\xi|^{2s-4k-1} d\Phi^v \lesssim M. \qedhere\]
        \end{proof}

\subsection{Failure of the bilinear estimates}\label{sec:failure}

In this subsection, we show that the restrictions in bilinear estimates (Lemmas \ref{lemma estimate bar uv}-\ref{lemma estimate uu}) are sharp for admissible regularities $(k,s)\in\A_a$.
We show this sharpness by constructing counterexamples that exploit the limitations identified during the proofs of the aforementioned lemmas.

        \begin{proposition}\label{proposition estimate bar uv is sharp}
            Let $a \in \R \setminus  \{1\}$ and $(k,s)\in \Rnls$. The estimate
            \begin{equation}\label{estimate bar uv sharpness}
                \|\bar{u}v \|_{X^{k,b'}} \lesssim \|u\|_{X^{k,b}}\|v\|_{Y^{s,b}}
            \end{equation}
            fails if $s \leq |k|-3/2$.
        \end{proposition}

        \begin{proof}
            By duality, the estimate \eqref{estimate bar uv sharpness} is equivalent to
            \begin{equation}\label{inequality duality bar uv}
                \left| \int_{\R^4} \frac{ \langle\xi\rangle^k \langle \tau+\xi^2 \rangle^{b'}h(\xi,\tau)h_1(\xi_1,\tau_1)h_2(\xi_2,\tau_2) }{\langle\xi_1\rangle^k \langle\xi_2\rangle^s \langle \tau_1-\xi_1^2 \rangle^{b} \langle \tau_2+a\xi_2^2 + \lambda \rangle^{b}} \, d\tau_1 d\xi_1 d\tau_2 d\xi_2 \right| \lesssim \|h\|_{L^2} \|h_1\|_{L^2}\|h_2\|_{L^2},
            \end{equation}
            where $\xi= \xi_1+ \xi_2 $ and $\tau= \tau_1+ \tau_2 $. We construct functions $h$, $h_1$, and $h_2$ to show that \eqref{inequality duality bar uv} fails. 
        
            \vspace{3 mm}

            \noindent\textbf{1)} $s \leq k-3/2$: 
            Let $N \gg 1$ and define
            \begin{equation}\label{equation h}
                h(\xi,\tau) = \indicatrix_{[N,N+2]}(\xi) \indicatrix_{[-N^2,-N^2+2]}(\tau),
            \end{equation} 
            \begin{equation}\label{equation h_1 and h_2}
                h_1(\xi_1,\tau_1) = \indicatrix_{[0,1]} (\xi_1)\indicatrix_{[0,1]}(\tau_1), \quad h_2(\xi_2,\tau_2) = \indicatrix_{[N,N+1]} (\xi_2)\indicatrix_{[-N^2,-N^2+1]}(\tau_2). 
            \end{equation}
            Then $\|h\|_{L^2} \sim \|h_1\|_{L^2} \sim \|h_2\|_{L^2} \sim 1$ and, over the respective supports, we have $|\tau_1 - \xi_1^2| \sim 1$, $|\tau_2 + a\xi_2^2+\lambda| \sim N^2$, and $|\tau + \xi^2| \lesssim N$. Therefore, the inequality \eqref{inequality duality bar uv} implies
            
            \[N^{k-s+b'-2b} \lesssim 1\implies s \geq k+b'-2b > k -\frac32.\]

            \vspace{3mm}
            \noindent\textbf{2)} $s \leq -k-3/2$:
            Given that $(k,s) \in \Rnls$, we only need to address the case $a<1/2$. For $N \gg 1$, let
            \[ A_1 =  \{ (\xi_1,\tau_1) \in \R^2; \hspace{1.5 mm} N \leq \xi_1 \leq N + 1, \, |\tau_1 - \xi_1^2| \leq 1 \} ,\]
            \[A_2 = \{ (\xi_2,\tau_2) \in \R^2; \hspace{1.5 mm}-N \leq \xi_2 \leq -N + 1, \, |\tau_2 +a \xi_2^2+\lambda| \leq 1 \}. \]
            Then, we define
            \[h_j = \indicatrix_{A_j}(\xi_j,\tau_j) \text{ for } j \in \{1,2\} \quad \text{and} \quad h = \indicatrix_{A_1+ A_2}(\xi,\tau).\]
            Consequently, $|\xi|\lesssim1$ and
            \[ \tau = \tau_1 + \tau_2 = \xi_1^2 -a \xi_2^2-\lambda + O(1). \]
            This yields $|\tau-(1-a)N^2| \lesssim  N$. In particular,
            \[\|h_1\|_{L^2}\sim \|h_2\|_{L^2}\sim 1,\quad \|h\|_{L^2} \lesssim N^{1/2}.\] 
            Finally, by \eqref{inequality duality bar uv},
            $$N^{-k-s+2b'} \lesssim N^{1/2} \implies s \geq -k+2b' - \frac{1}{2} > -k - \frac{3}{2}. \qedhere$$
        \end{proof}
        \begin{remark}
Observe that, in the case $s\le -k-\frac32$, the above argument shows the failure of the bilinear estimate for any $b>1/2$ and $b'>b-1$.
        \end{remark}
        \begin{proposition}\label{proposition estimate uu}
            Let $a \in \R \setminus  \{1\}$ and $(k,s)\in \Rnls$. The estimate
            \begin{equation}\label{estimate uu sharpness}
                \|u_1u_2 \|_{Y^{s,b'}} \lesssim \|u_1\|_{X^{k,b}}\|u_2\|_{X^{k,b}}
            \end{equation}
            fails if any of the following conditions hold: 
            \begin{enumerate}
                \item $s \geq k+3/2$,  
                \item $s\geq2k+1$,
                \item $k\leq -3/4$.
            \end{enumerate}
        \end{proposition}
        \begin{remark}
The failure of the bilinear estimate \eqref{estimate uu sharpness} actually holds for any $b>1/2$ and $b'>b-1$.
        \end{remark}
        \begin{proof} By duality, it suffices to prove the failure of the estimate
            \begin{equation}\label{inequality duality uu}
                \left| \int \frac{ \langle \xi \rangle^s \langle \tau+a\xi^2 + \lambda \rangle^{b'}h(\xi,\tau)h_1(\xi_1,\tau_1)h_2(\xi_2,\tau_2) }{\langle\xi_1\rangle^k \langle\xi_2\rangle^k  \langle \tau_1+\xi_1^2 \rangle^{b}\langle \tau_2+\xi_2^2 \rangle^{b}}d\tau_1d\xi_1 d\tau_2 d\xi_2 \right| \lesssim \|h\|_{L^2} \|h_1\|_{L^2}\|h_2\|_{L^2}.
            \end{equation}

            \vspace{3mm}
            \noindent\textbf{1)} $s \geq k+3/2$: 
            Let $N\gg 1$ and define
            $$h = \indicatrix_{[N,N+2]}(\xi) \indicatrix_{[-N^2,-N^2+2]}(\tau)$$$$ \quad h_1 = \indicatrix_{[N,N+1]}(\xi_1) \indicatrix_{[-N^2,-N^2+1]}(\tau_1), \quad h_2 = \indicatrix_{[0,1]}(\xi_2) \indicatrix_{[0,1]}(\tau_2). $$
            By \eqref{inequality duality uu}, 
            $$N^{s-k+2b'-b}\lesssim 1 \implies s \leq k + b -2b' < k+\frac32.$$

            \vspace{3mm}

            In the remaining cases, note that we only need to consider $a<1/2$, since $(k,s) \in \Rnls$.

            \vspace{3mm}
            \noindent\textbf{2)} $s \geq 2k+1$: 
            For $N\gg 1$ and $j \in \{1,2\}$, we define
            $$h_j =\indicatrix_{ \left\{(\xi_j,\tau_j) \in \R^2; \hspace{2mm} N \leq \xi_j \leq N+ 1, \hspace{2mm}  |\tau_j +\xi_j^2| \leq 1\right\}}(\xi_j,\tau_j). $$
            Then
            $$  \tau+\frac{\xi^2}{2} = \tau_1 + \tau_2+\frac{\xi^2}{2} =\frac{\xi^2}{2}-\xi_1^2-\xi_2^2+ O(1) =-2\left(\xi_1-\frac{\xi}{2}\right)^2 + O(1) = O(1), $$
            since $|\xi_1-\xi/2| \lesssim 1$. This motivates us to define
            $$h =\indicatrix_{ \left\{(\xi,\tau) \in \R^2; \hspace{2mm} 2N \leq \xi \leq 2N+ 2, \hspace{2mm}  \left|\tau +\frac{\xi^2}{2}\right| \lesssim 1\right\}}(\tau,\xi). $$
            With this choice, inequality \eqref{inequality duality uu} implies
            $$N^{s-2k+2b'} \lesssim 1 \implies s \leq 2k-2b' < 2k+1.$$

            \vspace{3mm}
            \noindent\textbf{3)} $k\leq -3/4$: 
            For $N \gg 1$, let
            \[ A_1 =  \{ (\xi_1,\tau_1) \in \R^2; \hspace{1.5 mm} N \leq \xi_1 \leq N + 1, \, |\tau_1 + \xi_1^2| \leq 1 \} ,\]
            \[A_2 = \{ (\xi_2,\tau_2) \in \R^2; \hspace{1.5 mm}-N \leq \xi_2 \leq -N + 1, \, |\tau_2 + \xi_2^2| \leq 1 \} \]
            and define
            \[h_j = \indicatrix_{A_j}(\xi_j,\tau_j) \text{ for } j \in \{1,2\} \quad \text{and} \quad h = \indicatrix_{A_1+ A_2}(\xi,\tau).\]
            Consequently, $|\xi|\lesssim1$ and, since
            \[ \tau = \tau_1 + \tau_2 = -\xi_1^2 -\xi_2^2 + O(1), \]
            we have $|\tau-2N^2| \lesssim N$. Therefore
            \[\|h_1\|_{L^2}\sim \|h_2\|_{L^2}\sim 1,\quad \|h\|_{L^2}  \lesssim N^{1/2}.\] 
            and, 
            by \eqref{inequality duality uu},
            $$N^{-2k+2b'} \lesssim N^{1/2} \implies 2k \geq 2b' - \frac{1}{2} > - \frac{3}{2}. \qedhere$$
            
        \end{proof}

\section{Well-posedness in the far-off diagonal regime}\label{sec:faroff}

    In this section, we establish local well-posedness in the region
\begin{equation}\label{equation regiao persistencia}
    \Rper \coloneqq \left\{(k,s) \in \Rnls; \hspace{2mm} k>-\frac{3}{4}, \quad s>-k-\frac{3}{2} \right\},
\end{equation}
    for\footnote{Recall that, for $a=1$, the region $\A_a$ coincides with $\A_a^0$ and thus proof of Theorem \ref{theorem intro nls general LWP} is finished in this case.} $a \in \R\setminus\{0,1\}$. This is achieved via a normal form reduction (Subsection \ref{section nls normal form}) together with a delicate fixed-point and persistence argument (Subsection \ref{sec:lwp_A1}). The proofs of the required multilinear estimates are given in Subsection \ref{sec:multilin1}.
    
    \subsection{Normal form reduction}\label{section nls normal form}

        To define the integrated-by-parts strong solution for \eqref{2nls}, we apply integration by parts to equations \eqref{equation nls classical u} and \eqref{equation nls classical v}. Recall that we assume $\theta = \gamma = 1$ without loss of generality. The profiles are given by:
        \begin{equation}\label{equation nls profile}
            \begin{aligned}
                &\tilde{u}(t) \coloneqq e^{it\xi^2}\F_xu(t), &&\tilde{u}^\ast(t) \coloneqq e^{-it\xi^2}\F_x \overline{u}(t), \\     
                &\tilde{v}(t) \coloneqq  e^{it(a\xi^2+\lambda)}\F_xv(t), &&\tilde{v}^\ast(t) \coloneqq  e^{-it(a\xi^2+\lambda)}\F_x\overline{v}(t)
            \end{aligned}
        \end{equation}
        Hence, from \eqref{equation nls classical u} and \eqref{equation nls classical v}, it follows that
        \begin{equation}\label{equation nls profile u}
            \tilde{u}(t,\xi) = \tilde{u}(0,\xi) -i \int_0^t\int_{\xi= \xi_1+\xi_2}  e^{it'\Phi^u }\tilde{u}_1^*\tilde{v}_2 \, d\xi_1dt',    
        \end{equation}
        \begin{equation}\label{equation nls profile v}
            \tilde{v}(t,\xi) = \tilde{v}(0,\xi) -i  \int_0^t\int_{\xi= \xi_1+\xi_2}  e^{it'\Phi^v }\tilde{u}_1\tilde{u}_2 \, d\xi_1dt',
        \end{equation}
        where we adopt the shorthand $\tilde{u}_j=\tilde{u}(t',\xi_j)$ and $\tilde{v}_j=\tilde{v}(t',\xi_j)$ (similarly for $\tilde{u}^*$ and $\tilde{v}^*$). The total phases $\Phi^u$ and $\Phi^v$ are defined in \eqref{equation nls phi^u} and \eqref{equation nls phi^v}. 
        
        We perform integration by parts in time on the coupled terms over regions where problematic obstructions arise and the phase is large. The \textbf{problematic regions} where these obstructions arise are detailed in Table \ref{table nls problematic regions}. Specifically, the problematic region for $u$ is the set $U$, whereas for $v$, it is
        \begin{equation}\label{equation definition V}
            V = 
            \begin{cases}
                V_1 \cup V_2, &  \text{ if } a \in (-\infty, 1/2) \setminus \{0\}, \\
                V_1, &  \text{ if } a \in [1/2, \infty) \setminus \{1\}. 
            \end{cases}
        \end{equation}
        The sets $U$ and $V$ depend on a parameter $\delta>0$ to be chosen suitably during the local well-posedness proof.
        
        \begin{table}[ht]
            \centering
            \renewcommand{\arraystretch}{1.4}
            \begin{tabular}{|c|c|c|c|}
            \hline
            Values of $a$ & Obstruction & Problematic region  \\
            \hline
            $\R \setminus \{0,1\}$&$s>k -\frac{3}{2}$ & $U = \{\xi\simeq \xi_2, \text{ } |\xi| >1/\delta  \}$  \\
            \hline
             $\R\setminus\{0,1\}$ & $s<k +\frac{3}{2}$ & $V_1 = \{(\xi\simeq \xi_1, \text{ or } \xi\simeq \xi_2 ), \text{ } |\xi| >1/\delta  \}$   \\
            \hline
            $(-\infty, \frac{1}{2})\setminus\{0\}$&$s<2k+1$ & $V_2 = \{(\xi_1\simeq \xi_2 \text{ or }a\xi\simeq \xi_1 \text{ or }a\xi\simeq \xi_2),\text{ } |\xi|>1/\delta\}$ \hspace{-2mm} \\
            \hline
            \end{tabular}
            \caption{Problematic regions.}
            \label{table nls problematic regions}
        \end{table}
Observe that, over each region, the corresponding phase function is $\sim |\xi|^2$, which implies a large time-oscillation in the Duhamel integral term.

Let us now perform the normal form reduction. Assuming $u, v \in \mathcal{S} (\R\times\R )$, we first decompose the coupled term for $u$ in \eqref{equation nls profile u} as:
        \begin{equation}\label{equation nls N_0^u}
            -i\int_0^t\int e^{it'\Phi^u }\tilde{u}_1^*\tilde{v}_2 \, d\xi_1dt' =  -i\int_0^t\int_{U}  e^{it'\Phi^u }\tilde{u}_1^*\tilde{v}_2 \, d\xi_1dt' + \int_0^t\underbrace{\int_{U^c}  (-i)e^{it'\Phi^u }\tilde{u}_1^*\tilde{v}_2 \, d\xi_1}_{=:N^u_0[v,v]} \, dt'.
        \end{equation}   
        Integrating the first term by parts in time yields:
        $$ -i\int_0^t\int_{U}  e^{it'\Phi^u }\tilde{u}_1^*\tilde{v}_2 \, d\xi_1dt' = -\left.\int_{U}  \frac{ e^{it'\Phi^u }}{\Phi^u}\tilde{u}_1^*\tilde{v}_2 \, d\xi_1\right|_{t'=0}^{t'=t}+ \underbrace{\int_0^t\int_{U}  \frac{ e^{it'\Phi^u }}{\Phi^u}\partial_{t'}(\tilde{u}_1^*\tilde{v}_2) \, d\xi_1dt'}_{=:J}. $$
        The boundary term is denoted by 
        \begin{equation}\label{equation nls B^u}
            B^u[u,v](t) \coloneqq -\left.\int_{U}  \frac{ e^{it'\Phi^u }}{\Phi^u}\tilde{u}_1^*\tilde{v}_2 \, d\xi_1\right|_{t'=t}.
        \end{equation}
        Differentiating \eqref{equation nls profile u} and \eqref{equation nls profile v} with respect to time and substituting the results into $J$ leads to: 
        $$J = -i\int_0^t\int_{U, \xi_1 = \xi_{11}+\xi_{12}}  \frac{ e^{it'\Psi_1^u } }{\Phi^u}\tilde{u}_{11}\tilde{v}_{12}^* \tilde{v}_2 \, d\xi_1d\xi_{11}dt' -i\int_0^t\int_{U, \xi_2=  \xi_{21}+\xi_{22}}  \frac{ e^{it'\Psi_2^u } }{\Phi^u}\tilde{u}_{1}^*\tilde{u}_{21} \tilde{u}_{22} \, d\xi_1d\xi_{21}dt' $$
        \begin{equation}\label{equation nls N_1^u and N_2^u}
            =\int_0^t(N_1^u[u, v,v] + N_2^u[u, u,u]) \, dt',
        \end{equation}
        where
        \begin{equation}\label{equation nls psi_1^u and psi_2^u}
            \Psi_1^u \coloneqq \xi^2 - \xi_{11}^2 + a\xi_{12}^2-a \xi_2^2 \hspace{2mm} \text{ and } \hspace{2mm} \Psi_2^u \coloneqq  \xi^2 + \xi_1^2-  \xi_{21}^2 - \xi_{22}^2.
        \end{equation}
    
        Applying an analogous procedure to $v$ in \eqref{equation nls profile v}, and letting $V$ as in \eqref{equation definition V}, we obtain:    
        $$-i\int_0^t\int_{\xi= \xi_1+\xi_2}  e^{it'\Phi^v }\tilde{u}_1\tilde{u}_2 \, d\xi_1dt' =   -i\int_0^t\int_{V^c}  e^{it'\Phi^v }\tilde{u}_1\tilde{u}_2 \, d\xi_1dt' - \left.\int_{V} \frac{e^{it'\Phi^v }}{ \Phi^v}\tilde{u}_1\tilde{u}_2 \, d\xi_1 \right|_{t'=0}^{t'=t}$$
       $$- i\int_0^t\int_{V,\xi_1 = \xi_{11}+ \xi_{12}} \frac{ e^{it'\Psi_1^v }}{ \Phi^v}\tilde{u}_{11}^*\tilde{v}_{12}\tilde{u}_{2} \, d\xi_{11}d\xi_1dt' -i\int_0^t\int_{V,\xi_2 = \xi_{21}+ \xi_{22}} \frac{ e^{it'\Psi_2^v }}{ \Phi^v}\tilde{u}_{1}\tilde{u}_{21}^*\tilde{v}_{22} \, d\xi_{21}d\xi_1dt' $$
       \begin{equation}\label{equation nls N_j^v}
            =\int_0^tN_0^v[u,u] \, dt'+ \left.B^v[u,u](t')\right|_{t'=0}^{t'=t}+\int_0^t( N_1^v[u, v,u] + N_2^v[u, u,v]) \, dt',
        \end{equation}
        where
        \begin{equation}\label{equation nls psi^v}
            \Psi_1^v = a\xi^2 + \xi_{11}^2 - a\xi_{12}^2- \xi_2^2 \hspace{2mm} \text{ and } \hspace{2mm}  \Psi_2^v = a\xi^2- \xi_1^2 + \xi_{21}^2 - a\xi_{22}^2.
        \end{equation}
        Finally, we conclude that, for smooth solutions of \eqref{2nls},
        \begin{equation}\label{equation nls IBP profile u}
            \tilde{u}(t,\xi) = \tilde{u}(0,\xi) +\left. B^u(t')\right|_{t'=0}^{t'=t}+\sum_{j=0}^{2} \int_0^tN_j^u(t')dt',    
        \end{equation}   
        \begin{equation}\label{equation nls IBP profile v}
            \tilde{v}(t,\xi) = \tilde{v}(0,\xi) +  \left. B^v(t')\right|_{t'=0}^{t'=t}+\sum_{j=0}^{2} \int_0^tN_j^v(t')dt'.
        \end{equation}
    
        \begin{definition}[Integrated-by-parts strong solution]\label{definition nls IBPS} 
            Given initial data $(u_0,v_0) \in H^k(\R) \times H^s(\R)$, we say that $(u,v) \in C([0,T];H^k(\R) \times H^s(\R))$ is an \textbf{integrated-by-parts strong solution} (IBPS) to the system \eqref{2nls} if there exists $\delta>0$ such that the profiles $(\tilde{u}, \tilde{v})$ satisfy either \eqref{equation nls profile u}--\eqref{equation nls IBP profile v} or \eqref{equation nls IBP profile u}--\eqref{equation nls profile v} for all $t \in [0,T]$.
        \end{definition}
    
        \subsection{Multilinear estimates}\label{sec:multilin1}

        We now prove the required multilinear estimates to establish the local well-posedness within the region $\Rper$ (defined in \eqref{equation regiao persistencia}). As such, fix $a\in\R\setminus\{0,1\}$ and recall the fixed parameters as $b = (1/2)+$ and $b' = (b-1)+$.  For $(k,s) \in \Rper$, from Proposition \ref{proposition nls direct LWP}, it remains to prove local well-posedness in the regularity strips \eqref{S+} and \eqref{eq:S-} defined by the conditions
  \begin{equation}\tag{$S_a^+$}
       \begin{cases}
             \displaystyle    k>-\frac{3}{4}, \text{ } \min \left\{2k+1, k+\frac{3}{2}\right\}\leq s < \min \left\{2k+\frac{3}{2}, k+2\right\} ,  &\text{if } a < 1/2, \\
            \displaystyle   \text{ }  s \leq 2k, \text{ }  k+\frac{3}{2}\leq  s< k+2 ,  &\text{if } a= 1/2, \\
            \displaystyle  \text{ } s \leq 2k+\frac{1}{2}, \text{ }  k+\frac{3}{2}\leq s< k+2    &\text{if } a > 1/2.\\
        \end{cases}
  \end{equation}
  and
\begin{equation}\tag{$S_a^-$}
        \begin{cases}
            \displaystyle   \text{ } \max \left\{-1, k-2\right\}< s\leq k-\frac{3}{2},  &\text{if } a < 1/2, \\
            \displaystyle  \text{ }  s \geq 0, \text{ }  k-2< s\leq  k-\frac{3}{2}  ,  &\text{if } a=1/2, \\
            \displaystyle  \text{ } s\geq -\frac{1}{2}, \text{ }  k-2< s\leq k-\frac{3}{2}    ,   &\text{if } a > 1/2,\\
        \end{cases}
\end{equation}
        respectively. These strips  correspond to the gray regions in Figures \ref{figure LWP a>=1/2} and \ref{figure LWP a=1,a<1/2}.

    \medskip

        We denote the nonlinear terms in physical space by 
        $$\Nl^u_j = \F_x^{-1}( e^{-it\xi^2}N_j^u), \quad \Nl^v_j  = \F_x^{-1}( e^{-it(a\xi^2+\lambda)}N_j^v) \quad \text{for } 0\leq j \leq 2.$$

        \begin{lemma}\label{lemma nls N_0^u}
            For $(k,s) \in \Rper$,
            \begin{equation}\label{estimate N_0^u}
                \| \Nl_0^u[u,v]\|_{X^{k,b'}} \lesssim \|u\|_{X^{k,b}}\|v\|_{Y^{s,b}}
            \end{equation}
            and
            \begin{equation}\label{estimate nls N_0^v}
                \| \Nl_0^v[u_1,u_2]\|_{Y^{s,b'}} \lesssim \|u_1\|_{X^{k,b}}\|u_2\|_{X^{k,b}}.
            \end{equation}
        \end{lemma}          
       \begin{proof}
            Given the definitions of $N_0^u$ in \eqref{equation nls N_0^u} and $U$ in Table \ref{table nls problematic regions}, the proof of \eqref{estimate N_0^u} reduces to Cases A, C and D in the proof of Lemma \ref{lemma estimate bar uv}.

            Moving to \eqref{estimate nls N_0^v},  recall the definitions of $N_0^v$ and $V$ provided in \eqref{equation nls N_j^v} and \eqref{equation definition V}, respectively. For $a\in [1/2,\infty)\setminus\{1\}$, the complement of the problematic region is
            $$V_1^c = \{|\xi|\lesssim1 \text{ or }|\xi_1| \sim |\xi_2|\},$$
            which corresponds to Case B in the proof of Lemma \ref{lemma estimate uu}. For $a \in (-\infty, 1/2) \setminus \{0\}$, this region is
            $$(V_1\cup V_2)^c = \{|\xi|\lesssim1 \text{ or }(|\xi_1| \sim |\xi_2|; \,  \xi_1 \not \simeq \xi_2; \, a\xi\not \simeq \xi_1; \, a\xi \not \simeq \xi_2 )\},$$
            which is included in Cases B and C of Lemma \ref{lemma estimate uu}. However, in Case C, we can now perform a change of variables to the total phase when applying Lemma \ref{lemma CHS phase comparable to alpha} as follows:
            \[  I \coloneqq\sup_{\xi} \int_{|\Phi^v-\alpha| <M} |\xi|^{2s-4k} d\xi \lesssim \sup_{\xi} \int_{|\Phi^v-\alpha| <M} |\xi|^{2s-4k-1} d\Phi^v \lesssim  \sup_{\xi}  |\xi|^{2-} M \lesssim \langle \alpha \rangle^{-1} M \]
            which improves the constraint $s<2k+1$ (required in Lemma \ref{lemma estimate uu}) to $s<2k+3/2$.
            The same bound holds with $\xi_1$ or $\xi_2$ fixed.
        \end{proof}

In the next three lemmas, it is convenient to define the regularity regions
        \[\Reg^+ = \Rnls^0 \cup S^+_a,  \]
        \[\Reg^- = \left\{(k,s) \in \Rnls^0 : k> -\frac{1}{2}, s>-k-1\right\} \cup S^-_a.  \]

     \begin{lemma}\label{lemma N_1^u}
            Suppose $(k,s) \in \Reg^-$ and $\epsilon < \min\{s+3, 2s+3, s-k+3, 2s-k+3\}$. Then, 
            \begin{equation}\label{inequality N_1^u}
                \| \Nl_1^u[u_{11}, v_{12}, v_2]\|_{X^{k+\epsilon,b'}} \lesssim \|u_{11}\|_{X^{k,b}}\|v_{12}\|_{Y^{s,b}}\|v_2\|_{Y^{s,b}}.    
            \end{equation}
        \end{lemma}
    
        \begin{proof}       
            The term $N_1^u$ is defined in \eqref{equation nls N_1^u and N_2^u}. In the region $U$ (cf. Table \ref{table nls problematic regions}), we have $\xi \simeq \xi_2$ and $|\Phi^u| \sim |\xi|^2$. Consequently,
            \begin{equation}\label{equation M for N_1^u}
                \mathcal{M} \coloneqq \frac{\langle \xi\rangle ^{k+\epsilon}}{|\Phi^u|\langle \xi_{11}\rangle ^k\langle \xi_{12}\rangle ^s\langle \xi_{2}\rangle ^s} \sim \frac{|\xi |^{k-s+\epsilon-2}}{\langle \xi_{11}\rangle ^k\langle \xi_{12}\rangle ^s} .
            \end{equation}
            Recall that $\Psi^u_1 = \xi^2 - \xi_{11}^2 + a\xi_{12}^2-a \xi_2^2 $ and  $\xi = \xi_{11} + \xi_{12} + \xi_2$.
        
            \vspace{2mm}
            \noindent \underline{\textbf{Case A:} $|\xi_{11}| \gg |\xi|$.} Here, $|\xi_{11}| \gg |\xi_1| $ implies $\xi_{12} \simeq - \xi_{11}$. Thus $$\mathcal{M} \sim |\xi|^{k-s+\epsilon-2}|\xi_{11}|^{-k-s}\lesssim \Xi^{1-},$$ and \eqref{inequality N_1^u} follows from Lemma \ref{leminha nls} with $J=\{\emptyset,11\}$.
        
            \vspace{2mm}
            \noindent \underline{\textbf{Case B:} $|\xi_{11}| \sim |\xi|$.} Once again, $\xi_{12} \simeq -\xi_{11}$ and $\M \sim|\xi|^{-2s+\epsilon-2}\lesssim \Xi^{1-}$. We apply Lemma \ref{leminha nls}  with $J=\{\emptyset, 2\}$.

            \vspace{2mm}
            \noindent \underline{\textbf{Case C:} $|\xi_{11}| \ll |\xi|$.} This condition implies that $|\xi_{12}| \ll |\xi|$, and since
            $$
\M \sim \frac{|\xi |^{k-s+\epsilon-2}}{\langle \xi_{11}\rangle ^k\langle \xi_{12}\rangle ^s} \lesssim \Xi^{1-},
            $$
            we can apply Lemma \ref{leminha nls} with $J= \{\emptyset,11\}$. 
        \end{proof}

        \begin{lemma}\label{lemma N_2^u}
            Suppose $(k,s) \in \Reg^-$ and $\epsilon < \min\{k+3, 2k+3, 3\}$. Then, 
            \begin{equation}\label{inequality N_2^u}
                \| \Nl_2^u[u_{1}, u_{21}, u_{22}]\|_{X^{k+\epsilon,b'}} \lesssim \|u_{1}\|_{X^{k,b}}\|u_{21}\|_{X^{k,b}}\|u_{22}\|_{X^{k,b}}.    
            \end{equation}
        \end{lemma}

        \begin{proof}       
            The definition of $N_2^u$ is given in \eqref{equation nls N_1^u and N_2^u}. In $U$ (see Table \ref{table nls problematic regions}), we have $\xi \simeq \xi_2$ and $|\Phi^u| \sim |\xi|^2$. Thus,
            \[\mathcal{M} \coloneqq \frac{\langle \xi\rangle ^{k+\epsilon}}{|\Phi^u|\langle \xi_{1}\rangle ^k\langle \xi_{21}\rangle ^k\langle \xi_{22}\rangle ^k} \sim \frac{|\xi |^{k+\epsilon-2}}{\langle \xi_{1}\rangle ^k\langle \xi_{21}\rangle ^k\langle \xi_{22}\rangle ^k}. \]
            Recall that $\Psi_2^u \coloneqq \xi^2 + \xi_1^2 - \xi_{21}^2 - \xi_{22}^2$, where $\xi = \xi_1 + \xi_{21} + \xi_{22}$. By symmetry, we may assume $|\xi_{21}| \gtrsim |\xi_{22}|$, which in turn implies $|\xi_{21}| \gtrsim |\xi|$.

            \vspace{2mm}
            \noindent \underline{\textbf{Case A:} $\xi_{21} \simeq -\xi_{22}$.} Then $|\xi_{21}| \gg |\xi| $ and
            \[\mathcal{M}  \sim \frac{|\xi |^{k+\epsilon-2}}{\langle \xi_{1}\rangle ^k| \xi_{21}|^{2k}}\lesssim \Xi^{1-},  \] 
            yielding \eqref{inequality N_2^u} via Lemma \ref{leminha nls}  with $J=\{1,21\} $.
        
            \vspace{2mm}
            \noindent \underline{\textbf{Case B:} $\xi_{21} \not\simeq -\xi_{22}$.} Then $|\xi_{2}| = |\xi_{21}+\xi_{22}| \gtrsim |\xi_{21}|$, which implies $|\xi|\sim |\xi_{21}|$ and 
            \[\mathcal{M}  \sim \frac{|\xi |^{\epsilon-2}}{\langle \xi_{1}\rangle ^k \langle \xi_{22}\rangle ^k}\lesssim \Xi^{1-}. \] 
            Since $\xi\simeq \xi_2$, we have $|\xi-\xi_{22}| \gtrsim |\xi|$ or $|\xi_{21}-\xi_{22}| \gtrsim |\xi|$. Assuming $|\xi-\xi_{22}| \gtrsim |\xi|$ (resp. $|\xi_{21}-\xi_{22}| \gtrsim |\xi|$), we apply Lemma \ref{leminha nls} with $J=\{\emptyset, 22\}$ (resp. $J=\{21,22\}$).
        \end{proof}

        \begin{lemma}\label{lemma N_1^v and N_2^v} 
           Let $(k,s)\in \A_a^+$ and $\epsilon < \min \{ k+2, 2k+2,k-s+3,2k-s+3,3\}$. If $s \leq -k-1$, assume further that $\epsilon<k-s+3/2$. Then,
           \begin{equation}\label{inequality estimate N_1^v}
               \| \Nl_1^v[u_{11},v_{12},u_2]\|_{Y^{s+ \epsilon,b'}} \lesssim \|u_{11}\|_{X^{k,b}}\|v_{12}\|_{Y^{s,b}}\|u_{2}\|_{X^{k,b}}.
           \end{equation}
           \[\| \Nl_2^v[u_{1},u_{21},v_{22}]\|_{Y^{s+ \epsilon,b'}} \lesssim \|u_{1}\|_{X^{k,b}}\|u_{21}\|_{X^{k,b}}\|v_{22}\|_{Y^{s,b}}.\]
        \end{lemma}

        \begin{proof}
            Recall the definitions of $N_1^v$ and $N_2^v$ in \eqref{equation nls N_j^v} and the problematic region $V$ in \eqref{equation definition V}. By symmetry, it suffices to prove the estimate for $\Nl_1^v$. Over $V$, $|\Phi^v| \sim |\xi|^2$ and $|\xi| \gg 1$, which yields
            \begin{equation}\label{equation M for N_1^v}
               \M \coloneqq \frac{\langle \xi\rangle ^{s+\epsilon}}{|\Phi^v|\langle \xi_{11}\rangle ^k\langle \xi_{12}\rangle ^s\langle \xi_{2}\rangle ^k} \sim \frac{|\xi |^{s+\epsilon-2}}{\langle \xi_{11}\rangle ^k\langle \xi_{12}\rangle ^s\langle \xi_{2}\rangle ^k}. 
            \end{equation}
            By \eqref{equation nls psi^v}, the total phase is $\Psi_1^v = a\xi^2 + \xi_{11}^2 - a\xi_{12}^2- \xi_2^2 $. 

\textit{Step 1. Estimate over the region $V_1$.}

            \vspace{2mm}
            \noindent{If $\xi \simeq \xi_1$:}
        
            \vspace{2mm}
            \noindent \underline{\textbf{Case A:} $\xi_{11} \simeq -\xi_{12}$.} Thus, 
            \[\M \sim \frac{|\xi|^{s+\epsilon-2}}{| \xi_{11}|^{k+s}\langle \xi_2 \rangle ^{k}}\lesssim \Xi^{1-}.\]
            If $s>-k-1$, the estimate then follows from  Lemma \ref{leminha nls} with $J=\{\emptyset,11\}$. For $s\leq -k-1$, we have $|\Psi^v_1|\sim |\xi_{11}|^2$ and invoke Lemma \ref{lemma CHS phase comparable to alpha}:
            \[\sup_{\xi_2} \int_{|\Psi_1^v-\alpha| < M} \frac{|\xi|^{2s+2\epsilon-4}}{|\xi_{11}|^{2k+2s} \langle \xi_2\rangle ^{2k}} d\xi_{11} d\xi \lesssim \sup_{\xi_2} \int_{|\Psi_1^v-\alpha| < M} \frac{|\xi|^{2s+2\epsilon-3 + 0^+}}{|\xi_{11}|^{2k+2s+1}\langle \xi_2\rangle ^{2k}} d\Psi_1^v \frac{d\xi}{|\xi|^{1^+}}\]
            
            \begin{equation}\label{inequality nls application of CHS with M< alpha}
                \lesssim \sup_{\xi_2} \int_{|\Psi_1^v-\alpha| < M} \frac{|\xi_{11}|^{-2k-2s-1}}{\langle\xi_2\rangle^{2k-2s-2\epsilon+3^-}} d\Psi_1^v  \lesssim \langle \alpha \rangle^{1^{-}} M.
            \end{equation}

            An analogous argument applies when $\xi$, $\xi_{11}$, or $\xi_{12}$ is fixed, and the estimate holds.

            \vspace{2mm}
            \noindent \underline{\textbf{Case B:} $\xi_{11} \not \simeq -\xi_{12}$.} Here, $|\xi_1|=|\xi_{11}+\xi_{12}| \gtrsim |\xi_{11}|$. 
            If $|\xi_{11}| \gtrsim |\xi|$, then $|\xi_{11}| \sim |\xi|$ and $\xi_{12} \not \simeq\xi$. We apply Lemma \ref{leminha nls} with $J= \{\emptyset,12\}$, as 
            \[\M \sim \frac{|\xi|^{s-k+\epsilon-2}}{\langle \xi_{12}\rangle^{s}\langle \xi_2 \rangle ^{k}}.\lesssim \Xi^{1-}\]
            Otherwise, 
           we find that $\xi_{12} \simeq \xi$ and we set $J= \{\emptyset,11\}$ in Lemma \ref{leminha nls}, since 
            \[\M \sim \frac{|\xi|^{\epsilon-2}}{\langle \xi_{11}\rangle^{k}\langle \xi_2 \rangle ^{k}}\lesssim \Xi^{1-}.\]

            \vspace{2mm}
            \noindent{If $\xi \simeq \xi_2$:}
             \[\M \sim \frac{|\xi|^{s-k+\epsilon-2}}{\langle \xi_{11}\rangle^{k}\langle \xi_{12} \rangle ^s}.\]

            \vspace{2mm}
            \noindent \underline{\textbf{Case A:} $|\xi_{11}| \gtrsim |\xi|$.} Here $\xi_{12} \simeq -\xi_{11}$ and $\M \sim |\xi|^{s-k+\epsilon-2}|\xi_{11}|^{-k-s}$. 
            If  $|\xi_{11}| \lesssim |\xi|$, then $|\xi_{11}|\sim |\xi|$ and we apply Lemma \ref{leminha nls} with $J = \{\emptyset,2 \}$. 
            On the other hand, if $|\xi_{11}| \gg |\xi|$, we distinguish two subcases. If $s>-k-1$, we choose $J=\{\emptyset,12\}$ in Lemma \ref{leminha nls}. If $s\leq -k-1$, then $|\Psi^v_1|\sim |\xi_{11}|^2$, and we proceed as in \eqref{inequality nls application of CHS with M< alpha}. 

            \vspace{2mm}
            \noindent \underline{\textbf{Case B:} $|\xi| \gg |\xi_{11}|$.} In this scenario, $|\xi| \gg |\xi_{12}|$ and we take $J= \{\emptyset,11\}$ in Lemma \ref{leminha nls}.

            \vspace{2mm}
            \textit{Step 2. Estimate over the region $V_2$.} In this region (which is nonempty for $a<1/2$), $|\xi| \sim |\xi_1| \sim |\xi_2|$ and 
            \[\M \sim \frac{|\xi|^{s-k+\epsilon-2}}{\langle \xi_{11}\rangle^{k}\langle \xi_{12} \rangle ^s}.\]

            \vspace{2mm}
            \noindent \underline{\textbf{Case A:} $\xi_{12} \simeq -\xi_{11}$.} Then $|\xi_{11}| \gg |\xi_{1}|$ and $\M \sim |\xi|^{s-k+\epsilon-2}|\xi_{11}|^{-k-s}\lesssim \Xi^{1-}$. If $s> -k-1$, we employ Lemma \ref{leminha nls}  with $J = \{\emptyset,11\}$. Otherwise, as $|\Psi^v_1|\sim |\xi_{11}|^2$, we argue as in \eqref{inequality nls application of CHS with M< alpha}.

            \vspace{2mm}
            \noindent \underline{\textbf{Case B:} $\xi_{12} \not \simeq -\xi_{11}$.} In this regime, $|\xi_{1}| = |\xi_{11}+ \xi_{12}| \gtrsim |\xi_{11}|, |\xi_{12}|$.

            If $|\xi_{11}| \gtrsim |\xi_{12}|$, then $|\xi_{11}| \sim |\xi_{1}|\sim |\xi|$ and $\M \sim |\xi|^{s-2k+\epsilon-2}\langle \xi_{12} \rangle ^{-s}$. We apply Lemma \ref{lemma Schur's test with weight} with $J = \{\emptyset,2\}$ and $\M_1 = \M_2 = \M$. For $\xi_{11}, \xi_{12}$ fixed, observe that
            $$
\Psi_1^v=c(\xi_{11},\xi_{12})-q^2,\quad q:=\sqrt{1-a}\xi - \frac{\xi_{1}}{\sqrt{1-a}}.
            $$
            Hence
\begin{align}
             \sup_{\xi_{11}, \xi_{12}} \int_{|\Psi_1^v-\alpha| <M} |\xi_{11}|^{s-2k+\epsilon-2+0+} \langle \xi_{12} \rangle ^{-s} \, d \xi &\lesssim \sup_{\xi_{11}, \xi_{12}} \int_{|\Psi_1^v-\alpha| <M}  \langle \xi_{12} \rangle ^{-2k+\epsilon-2} \, d \xi\\&\lesssim \sup_{\xi_{11}, \xi_{12}} \int_{|c(\xi_{11},\xi_{12})-q^2-\alpha| <M}   \, d q \lesssim M^{1/2}.
\end{align}
     The estimate for  $\xi$ and $\xi_2$ fixed is handled analogously.

           Otherwise, if $|\xi_{11}| \lesssim |\xi_{12}|$, it suffices to exchange the roles of $\xi_{11}$ and $\xi_{12}$.
        \end{proof}

        We now address the boundary terms defined in \eqref{equation nls B^u} and \eqref{equation nls N_j^v}. Let their physical space representations be denoted by 
        \[
        \B^u (t)=\F_x^{-1}( e^{-it\xi^2}B^u(t)), \quad \B^v(t) =\F_x^{-1}( e^{-it(a\xi^2+\lambda)}B^v(t)),
        \]
        \[
        \B^u_0 (t)=\F_x^{-1}( e^{-it\xi^2}B^u(0)), \quad \B_0^v(t) = \F_x^{-1}( e^{-it(a\xi^2+\lambda)}B^v(0)).
        \]
        
        In the next three lemmas, we prove only the estimates for the boundary terms in the equation for $u$, as the ones for $v$ follow \textit{mutatis mutandis}. The first lemma ensures that for $(k,s) \in \Rnls^0$, the boundary terms are bounded in Fourier restriction spaces.
        
        \begin{lemma}\label{lemma B^u} 
            For $(k,s) \in \Rnls^0$,
            \begin{equation}\label{equation nls estimate B^u}
                \| \B^u[u,v]\|_{X^{k,b}} \lesssim \delta^{0+} \|u\|_{X^{k,b}}\|v\|_{Y^{s,b}},
            \end{equation}
             \[
            \| \B^v[u_1,u_2]\|_{Y^{s,b}} \lesssim \delta^{0+} \|u_1\|_{X^{k,b}}\|u_2\|_{X^{k,b}}.
            \]
        \end{lemma}
        \begin{proof}
            The definition of $B^u$ is given in \eqref{equation nls B^u}. Let $\sigma = \tau+\xi^2$, $\sigma_1 = \tau_1-\xi_1^2$, and $\sigma_2 = \tau_2+a\xi_2^2 + \lambda$.
            By duality, estimate \eqref{equation nls estimate B^u} reduces to proving
            \begin{equation}\label{equation nls boundary estimate using duality}
                \left|\int_{U,\tau = \tau_1+\tau_2} \frac{\langle \xi\rangle^{k} \langle \sigma\rangle^{b} h(\tau,\xi)h_1(\tau_1,\xi_1)h_2(\tau_2,\xi_2)}{|\Phi^u| \langle \xi_1\rangle^{k} \langle \xi_2\rangle^{s} \langle \sigma_1\rangle^{b}\langle \sigma_2\rangle^{b}}  d\xi_1 d\xi_2 d\tau_1 d\tau_2 \right| \lesssim \delta^{0+}\|h\|_{L^2} \|h_1\|_{L^2} \|h_2\|_{L^2}, 
            \end{equation}
            where the region $U$ is defined in Table \ref{table nls problematic regions}.
        
            \vspace{2mm}
            \noindent \underline{\textbf{Case A: }$|\sigma| \lesssim |\sigma_1|$ or $|\sigma| \lesssim |\sigma_2|$.} Assume $|\sigma| \lesssim |\sigma_1|$ without loss of generality. By Cauchy-Schwarz, \eqref{equation nls boundary estimate using duality} reduces to 
            \[ 
            I \coloneqq \sup_{\xi,\tau}\int_U \frac{\langle \xi\rangle^{2k} \langle \sigma\rangle^{2b} }{|\Phi^u|^2 \langle \xi_1\rangle^{2k} \langle \xi_2\rangle^{2s} \langle \sigma_1\rangle^{2b}\langle \sigma_2\rangle^{2b}} d\xi_2 d\tau_2\lesssim \delta^{0+}.
            \]
            Since $|\sigma| \lesssim |\sigma_1|$, we have
            \[
            I \lesssim \sup_{\xi,\tau}\int_U \frac{\langle \xi\rangle^{2k}   }{|\Phi^u|^2 \langle \xi_1\rangle^{2k} \langle \xi_2\rangle^{2s}} \left( \int \frac{d\tau_2}{\langle \sigma_2 \rangle^{2b} } \right)  d\xi_2 \lesssim  \sup_{\xi}\int_U \frac{\langle \xi\rangle^{2k}   }{|\Phi^u|^2 \langle \xi_1\rangle^{2k} \langle \xi_2\rangle^{2s}} d\xi_2. 
            \]
            In $U$, $\xi \simeq \xi_2$ and $|\Phi^u|\sim |\xi|^2$. Thus,
            \[
            I \lesssim  \sup_{\xi}\int \frac{|\xi|^{2k-2s-4}}{ \langle \xi_1\rangle^{2k}}d\xi_1  \lesssim  \delta^{0+} \sup_{\xi}\int \frac{|\xi|^{2k-2s-4+0+}}{ \langle \xi_1\rangle^{2k}}d\xi_1  \lesssim \delta^{0+} \sup_{\xi}\int \frac{1}{ | \xi_1|^{2s+4-}}d\xi_1\lesssim \delta^{0+}.
            \]
        
            \vspace{2mm}
            \noindent \underline{\textbf{Case B: } $|\sigma| \gg|\sigma_1|, |\sigma_2|.$} Since $\sigma = \sigma_1+ \sigma_2+ \Phi^u$, it follows that $\sigma \simeq \Phi^u$. Thus, $\frac{\langle\sigma\rangle^b}{|\Phi_1^u|^{1-}} \sim \langle\sigma\rangle^{b'}$, and \eqref{equation nls boundary estimate using duality} becomes 
            \[ 
            \left|\int_{U,\tau = \tau_1+\tau_2} \frac{\langle \xi\rangle^{k} \langle \sigma\rangle^{b'} }{(|\Phi^u|\delta^u)^{0+} \langle \xi_1\rangle^{k} \langle \xi_2\rangle^{s} \langle \sigma_1\rangle^{b}\langle \sigma_2\rangle^{b}} h h_1 h_2 d\xi_1 d\xi_2 d\tau_1 d\tau_2 \right| \lesssim \|h\|_{L^2} \|h_1\|_{L^2} \|h_2\|_{L^2}.
            \]

            Note that on $U$, we have $|\Phi^u|\delta^u \sim |\xi|^2\delta^u >|\xi| \gtrsim 1.$ Hence, it suffices to prove
            \[ 
            \left|\int_{U,\tau = \tau_1+\tau_2} \frac{\langle \xi\rangle^{k} \langle \sigma\rangle^{b'} }{ \langle \xi_1\rangle^{k} \langle \xi_2\rangle^{s} \langle \sigma_1\rangle^{b}\langle \sigma_2\rangle^{b}} h h_1 h_2 d\xi_1 d\xi_2 d\tau_1 d\tau_2 \right| \lesssim \|h\|_{L^2} \|h_1\|_{L^2} \|h_2\|_{L^2}.
            \]
            This is precisely the duality version of \eqref{estimate bar uv} (restricted to the region $U$) and the result follows from Lemma \ref{lemma estimate bar uv}.
        \end{proof}

The next lemma states that, over the larger regularity region $\A_a^1$, the boundary terms $\mathcal{B}_0^u$, $\mathcal{B}_0^v$ are also controllable over Fourier restriction spaces.
        
        \begin{lemma}\label{lemma B_0^u} 
            Let $T>0$, $(k,s) \in \Rper$ and $\epsilon < \min\{s-k+2, s+3/2\}$. Then
            \[
            \|\B_0^u[u,v]\|_{X^{k+\epsilon,b}} \lesssim \delta^{0+} \|u(0)\|_{H^k}\|v(0)\|_{H^s},
            \]
            \[
            \| \B_0^v[u_1,u_2]\|_{Y^{s,b}} \lesssim \delta^{0+} \|u_1(0)\|_{H^k}\|u_2(0)\|_{H^k}. 
            \]
        \end{lemma}
        
        \begin{proof}
            Note that 
            \[ 
            \B_0^u(t) = \F_x^{-1}( e^{-it\xi^2}B^u(0)) = e^{it\partial_x^2}\F_x^{-1} B^u(0),
            \]
            which implies
            \[\|\B_0^u[u,v]\|_{X_T^{k+\epsilon,b}} \leq 
            \|\eta(t) \B_0^u(t) \|_{X^{k+\epsilon,b}} \lesssim \| \F_x^{-1} B^u(0) \|_{H^{k+\epsilon}}.
            \]
            where $\eta \in C_c^\infty(\R)$ with
            $\eta \equiv 1$ in $[-1,1]$. By duality and Cauchy-Schwarz, it suffices to show
\begin{equation}\label{eq:CS_bordo}
            \sup_{\xi}\int_U \frac{\langle \xi\rangle^{2k+2\epsilon}   }{|\Phi^u|^2 \langle \xi_1\rangle^{2k} \langle \xi_2\rangle^{2s}} d\xi_2 \lesssim (\delta^u)^{0+}.
\end{equation}
            The result follows by an argument similar to Case A of Lemma \ref{lemma B^u}.
        \end{proof}

For the boundary terms $\mathcal{B}^u, \mathcal{B}^v$ and for regularities in $\A_a^1$, we are only able to show the boundedness over $H^k(\R)\times H^s(\R)$.
        
        \begin{lemma}\label{lemma nls B^u in H^k}
            Let $(k,s) \in \Rper$ and $\epsilon < \min\{s-k+2, s+3/2\}$. Then,
\begin{equation}\label{eq:bordo_Hs}
            \| \B^u[u,v]\|_{L^\infty_tH^{k+\epsilon}}+\| \B_0^u[u,v]\|_{L^\infty_tH^{k+\epsilon}} \lesssim \delta^{0+} \|u\|_{H^k}\|v\|_{H^s}.
\end{equation}
             \[
            \| \B^v[u_1,u_2]\|_{L^\infty_tH^{s}}+\| \B_0^v[u_1,u_2]\|_{L^\infty_tH^{s}} \lesssim \delta^{0+} \|u_1\|_{H^k}\|u_2\|_{H^k}. 
            \]
        \end{lemma}
        \begin{proof}
It suffices to observe that, by Cauchy-Schwarz, \eqref{eq:bordo_Hs} reduces to \eqref{eq:CS_bordo}, whose proof follows as above.
        \end{proof}
    
        The last multilinear estimate aims to circumvent the absence of a smoothing effect in \eqref{estimate N_0^u}. Indeed, Lemma \ref{lemma N_0^u com termo de bordo} will be employed to establish that $u-\B^u$ possesses sufficient gain in regularity to yield local well-posedness.
    
        \begin{lemma}\label{lemma N_0^u com termo de bordo}
            Let $(k,s) \in \Rper$ and $\epsilon < \min\{s-k+3,s+3, 2s+3, 2s-k+3\}$. Then,
            \[ 
            \| \Nl_0^u[ \B^u[u_{11},v_{12}],v_2] \|_{X^{k+\epsilon,b'}} \lesssim \|u_{11}\|_{X^{k,b}}\|v_{12}\|_{Y^{s,b}}\|v_{2}\|_{Y^{s,b}}. 
            \]
        \end{lemma}

\begin{proof}
            Observe that 
            \begin{align*}
               e^{it\xi^2}\F_x \Nl_0^u[\B^u[u_{11},v_{12}],v_2](\xi,t) &= N_0^u[\B^u[u_{11},v_{12}],v_2] = -i\int_{\xi_1 \in U^c}  e^{it\Phi^u} (\B^u)^{\sim*}(\xi_1)\tilde{v}_2 d\xi_1 \\
               &= \int_{\xi_1 \in U^c} \int_{\xi_{11}\in U}\frac{e^{it\Psi_3^u}}{\Phi^{u_1}}\tilde{u}_{11} \tilde{v}^*_{12}\tilde{v}_{2} d\xi_{11} d\xi_1,
            \end{align*}
            where
            \[
            \Phi^{u_1} =   \xi^2_1+ \xi^2_{11}- a\xi_{12}^2-\lambda \quad \text{and} \quad \Psi_3^u \coloneqq \Phi^u- \Phi^{u_1} = \xi^2 - \xi_{11}^2+ a\xi_{12}^2-a\xi^2_{2}.
            \]
        
            We apply Lemma \ref{leminha nls}, making explicit the choice of $J$ in each case.
            The condition $\xi_{11} \in U$ implies $ \xi_1 \simeq \xi_{12} $ and $ |\xi_1|\gg 1 $. Consequently, $|\Phi^{u_1}|\sim |\xi_1|^2$ since $a \neq 1$. Furthermore, $\xi_1 \in U^c$ implies either $|\xi|\lesssim 1$ or $ \xi \not \simeq \xi_2.$ Hence,
            \[\M =\frac{\langle\xi \rangle^{k+\epsilon}}{| \Phi^{u_1}|\langle\xi_{11} \rangle^k  \langle\xi_{12} \rangle^s\langle\xi_{2} \rangle^s} \sim\frac{\langle\xi \rangle^{k+\epsilon}}{\langle\xi_{11} \rangle^k  \langle\xi_{2} \rangle^s|\xi_{1}|^{s+2}}. \]
        
            \vspace{2mm}
            \noindent \underline{\textbf{Case A: }$|\xi| \lesssim 1 $.} This implies $ \xi_1 \simeq -\xi_2$ and $\M \sim \langle\xi_{11} \rangle^{-k}|\xi_{1}|^{-2s-2}\lesssim \Xi^{1-}.$ Since $|\xi_1| \gg |\xi_{11}|$, the result follows from Lemma \ref{leminha nls} with $J=\{ \emptyset,12\}$.
        
            \vspace{2mm}
            \noindent \underline{\textbf{Case B: } $\xi \not \simeq \xi_2$}, which implies $ |\xi_1| \gtrsim \max\{|\xi|,|\xi_2|\}$.
        
            \vspace{2mm}
            \noindent \underline{\textbf{Subcase B1: } $\xi \not \simeq a\xi_2.$} We apply Lemma \ref{leminha nls} with $J = \{\emptyset,2\}$, as the following estimates for $\M$ hold:
            
            \vspace{2mm}
            \noindent $\bullet$ If $|\xi| \gtrsim|\xi_2|$, then $|\xi_1|\sim |\xi|$ and 
             \[\M  \sim\frac{\langle\xi \rangle^{k-s+\epsilon-2}}{\langle\xi_{11} \rangle^k  \langle\xi_{2} \rangle^s}\lesssim \Xi^{1-}. \]
             
            \noindent $\bullet$ If $|\xi| \ll|\xi_2|$, we have $\xi_1\simeq -\xi_2$ and 
            \[\M  \sim\frac{\langle\xi \rangle^{k+\epsilon}}{\langle\xi_{11} \rangle^k  |\xi_{1}|^{2s+2}}\lesssim \Xi^{1-}. \]
        
            \vspace{2mm}
            \noindent \underline{\textbf{Subcase B2:} $\xi \simeq a\xi_2$.} Here $\xi_1 \simeq (a-1)\xi_2$ and $\M \sim \langle\xi \rangle^{k-2s+\epsilon-2} \langle\xi_{11} \rangle^{-k}\lesssim \Xi^{1-}$. For fixed $\xi$ and $\xi_{11}$, we have $|\partial_{\xi_{12}}\Psi_3^u| \sim |\xi_{12}+\xi_2|\sim |\xi_2|.$ The estimate follows by Lemma \ref{leminha nls} with $J = \{\emptyset,11\}$. 
        \end{proof}

    \subsection{Proof of local well-posedness in \texorpdfstring{$\Rper$}{A\_a}}\label{sec:lwp_A1}

       We now prove
        
        \begin{theorem}[Local well-posedness in $\A_a^1$]\label{theorem nls improved LWP}
            Let $a \in \R \setminus \{0,1\}$, $(k,s) \in \Rper$, and $(u_0,v_0) \in H^k(\R)\times H^s(\R)$. There exist $\delta, T>0$, depending only on $\|u_0\|_{H^k}+\|v_0\|_{H^s}$ and the parameter $a$, and
            $$(u,v) \in C([0,T],H^k(\R)) \times C([0,T],H^s(\R)),$$
            such that $(u,v)$ is an integrated-by-parts strong solution to \eqref{2nls} on $[0,T]$. Moreover, the flow map depends analytically on the initial data and is independent of the choice of $\delta$. 
        \end{theorem}

\begin{figure}[htbp]
    \centering 

    \begin{tikzpicture}[>=stealth, arr/.style={->, line width=0.5pt}, scale=0.90, transform shape]

        \node (top_left) at (0, 2.0) {
            $\begin{aligned}
                u_0 &\in H^k \\
                v_0 &\in H^s
            \end{aligned}$
        };
    
        \node (bottom_left) at (0, -1.0) {
            $\begin{aligned}
                u &\in X_T^{k',b} \\
                v &\in Y_T^{s,b}
            \end{aligned}$
        };
    
        \node (top_mid) at (3.8, 2.0) {
            $\B_0^u \in X_T^{k,b}$
        };
    
        \node (bottom_mid) at (3.8, 0.6) {
            $\underset{j=1,2}{\Nl_j^u \in X_T^{k,b'}}$
        };
        
        \node (mid_extra) at (3.8, -1.0) {
            $\Nl_0^u[\B^u,v]\in X_T^{k,b'}$
        };
    
        \node (new_bottom_node) at (3.8, -2.6) {
            $\B^u \in C_tH^k$
        };
    
        \node (right_eq) at (10.1, -0.6) {
            \scalebox{1}{
                $\begin{aligned}
                    &u - \B^u - \int_0^t e^{i(t-t')\partial_x^2} \Nl_0^u[u-\B^u,v]\,dt' \\
                    & \hspace{-3mm}=e^{it\partial_x^2}u_0 -{\B}_0^u + \sum_{j=1}^2 \int_0^t e^{i(t-t')\partial_x^2} \Nl_j^u\,dt'  \\ &+\int_0^t e^{i(t-t')\partial_x^2} \Nl_0^u[\B^u,v]\,dt' \in X_T^{k,b}
                \end{aligned}$
            }
        };

        \node[anchor=north] (right_step1) at ([yshift=-0.8cm]right_eq.south) {
            $u - \B^u \in X^{k,b}_T \hookrightarrow C_tH^k$
        };

        \node[anchor=north] (right_step2) at ([yshift=-0.8cm]right_step1.south) {
            $u \in C_tH^k$
        };
    
        \draw[arr] (top_left) -- (top_mid);
        
        \draw[arr] ([yshift=1.5mm]bottom_left.east) -- (bottom_mid.west);
        
        \draw[arr] (bottom_left.east) -- (mid_extra.west);
        
        \draw[arr] ([yshift=-1.5mm]bottom_left.east) -- (new_bottom_node.west);
        
        \coordinate (alvo_1) at ([yshift=1.5mm]right_eq.west |- 0, 0.6);
        \coordinate (alvo_2) at (right_eq.west |- 0, 0.6);
        \coordinate (alvo_3) at ([yshift=-1.5mm]right_eq.west |- 0, 0.6);
    
        \draw[arr] (top_mid.east) -- (alvo_1);
        \draw[arr] (bottom_mid.east) -- (alvo_2);
        \draw[arr] (mid_extra.east) -- (alvo_3);

        \draw[arr] (right_eq.south) -- (right_step1.north);
        \draw[arr] (right_step1.south) -- (right_step2.north);

        \draw[arr] (new_bottom_node.south east) -- (right_step2.west);
    
    \end{tikzpicture}
    \caption{Step 2: Gain of regularity.}
    \label{figure gain of regularity}
\end{figure}
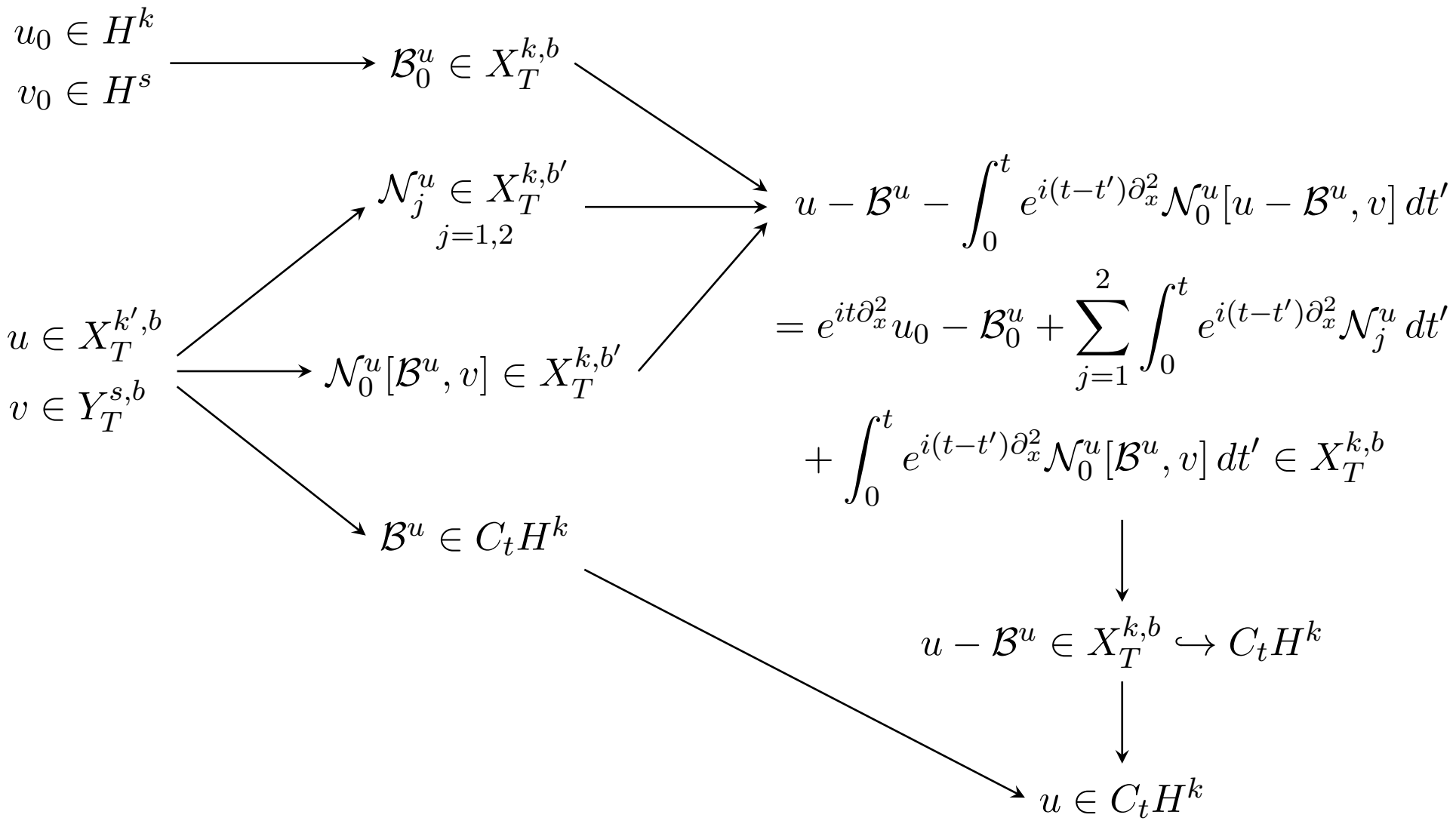

        To establish existence for $(k,s) \in \Reg^-$ (the argument for $(k,s)\in \Reg^+$ is analogous), we proceed in two steps. First, we construct $(u,v)$ in an auxiliary space with lower regularity $(k',s)$ (cf. \eqref{equation k'}). Second, using the smoothing effects of the multilinear estimates, we show that these functions recover sufficient spatial regularity to match the initial data. The diagrams in Figures \ref{figure solution construction} and \ref{figure gain of regularity} illustrate the reasoning.

        \begin{figure}[htbp]
            \centering 
            \begin{tikzpicture}[>=stealth, node distance=2.5cm, auto, scale=0.9, transform shape]
    
    \node (left) at (0,0) {
        $\begin{aligned}
            u_0 &\in H^k \\
            v_0 &\in H^s
        \end{aligned}$
    };
    
    \node (mid_bottom) at (4,0) {
        $\begin{aligned}
            u_0 &\in H^{k'} \\
            v_0 &\in H^s
        \end{aligned}$
    };
    
    \node (top_mid) at (4,3.2) {
        $\B_0^u \in X_T^{k',b}$
    };
    
    \node (right_bottom) at (8.5,0) {
        $\begin{aligned}
            u &\in X_T^{k',b} \\
            v &\in Y_T^{s,b}
        \end{aligned}$
    };
    
    \node (right_top) at (8.5,3.2) {
        $\begin{aligned}
            \B^u &\in X_T^{k',b} \\
            \Nl_j^u &\in X_T^{k',b'} \\
            u^2 &\in Y_T^{s,b'}
        \end{aligned}$
    };

    
    \draw[->] (left) -- (mid_bottom);
    \draw[->] (mid_bottom) -- (right_bottom);
    
    \draw[->] (mid_bottom) -- (top_mid);
    
    \draw[->] (top_mid) -- (right_bottom);
    
    \draw[->] (right_top) -- (right_bottom);
    
    \draw[->] (right_bottom.east) .. controls (11,0.5) and (11,2.5) .. node[right, align=left] {Multilinear \\ estimates} (right_top.east);

\end{tikzpicture}

            \caption{Step 1: Construction of the solution at lower regularity via a fixed-point argument.}
            \label{figure solution construction}
        \end{figure}
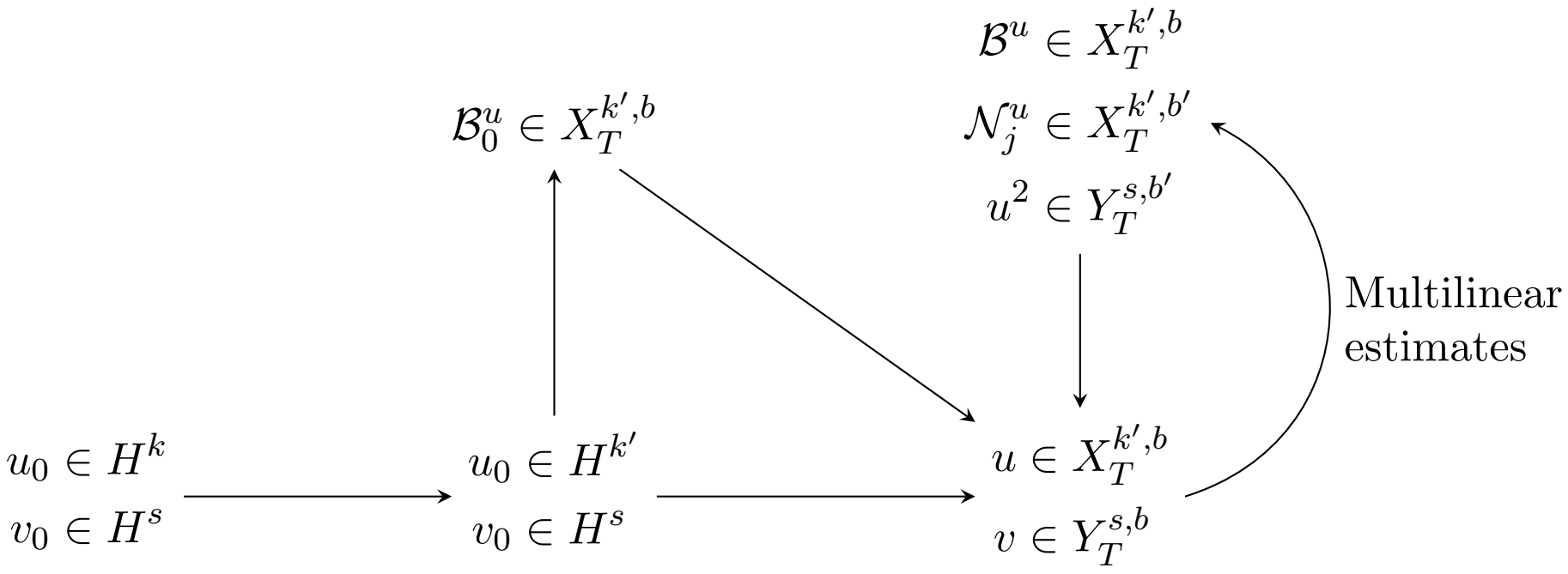

    \newpage
        \begin{proof}

            \vspace{2mm}
            \noindent \textbf{Case 1: }$(k,s)\in \Reg^- $. 

            \vspace{2mm}
            \noindent \textit{Step 1: Fixed point at low regularity.} Define
            \begin{equation}\label{equation k'}
                k'= \sup \{k_0 \in (-\infty,k] ; (k_0,s) \in \A^0_{a}\}-.
            \end{equation}
            Thus, $(k',s)\in \A^0_{a}$. Define
            $$B_R = \{(u,v)\in X^{k',b} \times Y^{s,b} ; \| u\|_{X_T^{k',b}} + \| v\|_{Y_T^{s,b}} \leq R\}. $$
            Define the map $\Theta(u,v) \coloneqq (w,z)$, where
            \begin{equation}\label{equation w}
                w(t) = e^{it\partial_x^2}u_0+ \B^u- \B^u_0 + \sum_{j=0}^2 \int_0^t  e^{i(t-t')\partial_x^2} \Nl_j^u(t') dt',
            \end{equation}

            \begin{equation}\label{equation z}
                z(t) = e^{it(a\partial_x^2-\lambda)}v_0-i  \int_0^t e^{i(t-t')(a\partial_x^2-\lambda)} (u^2) \,dt',
            \end{equation}
            for $t\in[0,T]$. 
            By Lemma \ref{lemma estimate uu}, 
            $$\| z\|_ {Y_T^{s,b}} \lesssim \|v_0\|_{H^s}+ T^{0+}\|u\|_{X_T^{k',b}}^2 \lesssim  \|v_0\|_{H^s}+ T^{0+}R^2. $$

            Regarding $w$, Lemmas \ref{lemma nls N_0^u}, \ref{lemma N_1^u}, and \ref{lemma N_2^u} imply that, for some $C_\delta>1$, 
            \begin{equation}\label{equation nls N_j^u in X^k,b}
                \left \|\sum_{j=0}^2\int_0^t  e^{i(t-t')\partial_x^2} \Nl_{j}^u(t') dt' \right \|_{X_T^{k',b}} \le C_\delta  T^{0+}R^2(1+R).
            \end{equation}
            By Lemmas \ref{lemma B^u} and \ref{lemma B_0^u}, there exists $C>1$ such that
            \begin{equation}\label{inequality nls contraction}
                \|w \|_{X_T^{k',b}} \leq \|u_0\|_{H^k} + C(\delta^{0+}\|u_0\|_{H^k}\|v_0\|_{H^s} + \delta^{0+}R^2) +C_\delta T^{0+}R^2(1+R).
            \end{equation}
We take $R>2C(\|u_0\|_{H^k}+ \|v_0\|_{H^s})$ and choose $\delta^{0+} < (8CR)^{-1}.$ Finally, for sufficiently small $T$, $\Theta$ maps $B_R$ into itself. A similar argument shows $\Theta$ is a strict contraction, yielding a unique fixed point
            $$(u,v)\in  X_T^{k',b} \times Y_T^{s,b}.$$
            
            \noindent\textit{Step 2: Gain of regularity.} We now show that $(u,v) \in C([0,T], H^k_x) \times C([0,T], H^s_x)$. First, since $b>1/2$, $v \in Y_T^{s,b}$ implies $v \in C([0,T], H^s_x)$. Given $u \in X_T^{k',b}$ and $v \in Y_T^{s,b}$, the spatial smoothing established in Lemmas \ref{lemma N_1^u} and \ref{lemma N_2^u}, together with Lemma \ref{lemma B_0^u}, ensures that
            \[\sum_{j=1}^2\int_0^t  e^{i(t-t')\partial_x^2} \Nl_{j}^u(t') dt' \in X_T^{k,b}\]
            \begin{equation}\label{equation u - terms in X}
                 \implies u(t)- \left(\B^u+  \int_0^t  e^{i(t-t')\partial_x^2} \Nl_0^u(t') dt'\right)\in X_T^{k,b}.
            \end{equation}

            Define the operator $L_v: X_T^{k,b} \rightarrow X_T^{k,b}$ by
            \begin{equation}\label{equation L_v}
                L_v(f) = f - \int_0^t  e^{i(t-t')\partial_x^2} \Nl_0^u[f,v](t') dt'.
            \end{equation}
            By Lemma \ref{lemma nls N_0^u}, for $T$ sufficiently small and some $C>0$, we have
            \begin{equation}\label{equation L_v in X^k,b}
                \|L_v(f)- f \|_{X_T^{k,b}} \leq CT^{0+}\|f\|_{X_T^{k,b}}\|v\|_{Y_T^{s,b}} < \frac{1}{2}\|f\|_{X_T^{k,b}},
            \end{equation}
            confirming that $L_v$ is well-defined and invertible
             over $X_T^{k,b}$.
            
            Let $r \coloneqq u(t)-\eta(t)\B^u$. Then Lemma \ref{lemma N_0^u com termo de bordo} and \eqref{equation u - terms in X} imply
            $$L_v(r)= r-   \int_0^t  e^{i(t-t')\partial_x^2} \Nl_0^u[r,v](t') dt'\in X_T^{k,b}.$$
            
            By the invertibility of $L_v$ we conclude that $r \in X_T^{k,b}$. Hence, $u \in C([0,T], H_x^k)$ by Lemma \ref{lemma nls B^u in H^k}. The analytic dependence of the flow map on the initial data follows from the multilinear estimates via an argument analogous to the fixed-point construction.

            \vspace{2mm}
            \noindent \textbf{Case 2: }$(k,s)\in \Reg^+.$
            
            \vspace{2mm}
            \noindent
            \textit{Step 1: Fixed point at low regularity.} Let
            $$s'= \sup \{s_0 \in (-\infty,s] ; (k,s_0) \in \A_a^0\}-.$$
            Then $(k,s')\in \A^0_{a}$. For $R>0$, define the ball
            $$B_R = \{(u,v)\in X_T^{k,b} \times Y_T^{s',b} ;  \| u\|_{X_T^{k,b}} + \| v\|_{Y_T^{s',b}} \leq R\}. $$
            Consider the map $\Theta(u,v) \coloneqq (w,z)$ defined by
            $$w(t) = e^{it\partial_x^2}u_0 -i  \int_0^t  e^{i(t-t')\partial_x^2} (\bar{u}v) \,dt',$$
            \begin{equation}\label{equation nls z formula}
                z(t) = e^{it(a\partial_x^2-\lambda)}v_0+ \B^v- \B^v_0+ \sum_{j=0}^2 \int_0^t  e^{i(t-t')(a\partial_x^2-\lambda)}  \Nl_j^v(t') dt',
            \end{equation}
            for $t\in[0,T]$. By Lemma \ref{lemma estimate bar uv}, we obtain
            $$\| w\|_ {X_T^{k,b}} \lesssim \|u_0\|_{H^k}+ T^{0+}\|u\|_{X_T^{k,b}}\|v\|_{Y_T^{s',b}} \lesssim  \|u_0\|_{H^k}+ T^{0+}R^2. $$
            For $z$, Lemmas \ref{lemma nls N_0^u} and \ref{lemma N_1^v and N_2^v} provide a constant $C_{\delta}>0$ such that
            \begin{equation}
                \left \|\sum_{j=0}^2\int_0^t  e^{i(t-t')(a\partial_x^2-\lambda)} \Nl_{j}^v(t') dt' \right \|_{Y_T^{s',b}} \leq C_{\delta} T^{0+}R(1+R^2).
            \end{equation}
            Consequently, by Lemmas \ref{lemma B^u} and \ref{lemma B_0^u}, there exists $C>0$ satisfying
            $$ \|z \|_{X_T^{s',b}} \leq C (\|v_0\|_{H^{s'}} + \delta^{0+}\|u_0\|_{H^{k}}^2+ \delta^{0+}R^2) +C_{\delta} T^{0+}R^2(1+R)   . $$
            Proceeding as in \eqref{inequality nls contraction}, $\Theta$ is a strict contraction and thus possesses a unique fixed point
            $$(u,v)\in X_T^{k,b} \times Y_T^{s',b}.$$
            
            \noindent\textit{Step 2: Regularity gain.} We show that $(u,v) \in C([0,T], H_x^k) \times C([0,T], H_x^s).$ Since $u \in X_T^{k,b}$ with $b>1/2$, it follows that $u \in C([0,T], H_x^k)$. Moreover, Lemma \ref{lemma nls N_0^u} and the spatial smoothing from Lemma \ref{lemma N_1^v and N_2^v} imply 
            \[\sum_{j=0}^2 \int_0^t  e^{i(t-t')(a\partial_x^2-\lambda)}  \Nl_j^v(t') dt'   \in Y_T^{s,b}.\]
            By Lemma \ref{lemma nls B^u in H^k}, $\B^v, \B_0^v  \in C([0,T], H^s_x)$, ensuring $v \in C([0,T], H^s_x)$. As before, the analytic dependence on the initial data follows from the aforementioned multilinear estimates.

            Furthermore, for smooth solutions, the IBPS coincides with the classical strong solution as integration by parts is valid in this setting. Consequently, the solution established in Proposition \ref{proposition nls direct LWP} agrees with the IBPS by density. In particular, the continuous extension of the flow to $\Rper$ is independent of the specific choice of $\delta$.
            \qedhere
        \end{proof}

As a byproduct of the above proof, we can obtain the following result exactly as in \cite[Proposition 5.2]{CLS} (see also \cite{Rafael}).
 \begin{proposition}[Persistence of regularity]\label{proposition persistence} 
            Suppose $a \in \R \setminus\{0,1\}$, and let $(k,s), (k',s') \in \A_a^1$ satisfy $k'\geq k$ and $s'\geq s$. For initial data $(u_0,v_0) \in H^{k'}(\R) \times H^{s'}(\R)$, let $(u,v)$ and $(u',v')$ denote the maximal solutions provided by Theorem \ref{theorem nls improved LWP} at the regularity levels $(k,s)$ and $(k',s')$, respectively. Then, their maximal times of existence coincide and $(u,v) = (u',v')$.
        \end{proposition}

\begin{proof}[Proof of Theorem \ref{theorem intro nls GWP}] It suffices to combine the global well-posedness result of Barbosa \cite{barbosa} with Proposition \ref{proposition persistence}.
\end{proof}

\section{Well-posedness in the low-regularity regime}\label{sec:lowreg}

In this section, we prove Theorem \ref{theorem intro nls general LWP} in the low-regularity regime \ref{S_low} using the gauge approach in \cite{CCR, CCR2}. To that end, we need to recall some basic combinatorial tools introduced therein that allow us to precisely describe  the gauge methodology.

\subsection{Tree representation}

This section follows closely the exposition in \cite[Section 2]{CCR}.

\begin{definition}[Binary tree]
	\label{DEF:tree}
	\rm 
	A \emph{binary tree} $\TT$ (whose elements we name \textit{nodes}) is a partially ordered set (under the partial order $\le$) such that:
	
	\begin{enumerate}
		\item[(i)](Minimum element) $\TT$ contains a unique minimal element, called the \textit{root node}, denoted by $\emptyset$ (i.e., $\emptyset \le a$ for all $a \in \TT$). 
		
		\smallskip 
		\item[(ii)](Parent and child) For any $a\in \TT\setminus \{ \emptyset \}$, 
		there exists a unique $b \in \TT\setminus \{a\}$ with $b \le a$ such that if there exists $c \in \TT$ with $b \le c \le a$, then $c\in\{a,b\}$. In this case, we designate $b$ as the \textit{parent} of $a$ and $a$ as a \textit{child} of $b$. 
		
		\smallskip 
		\item[(iii)](Leaf) An element $a\in \TT$ with no children is classified as \textit{terminal} (or a \textit{leaf}). A \textit{non-terminal node} (or \textit{parent}) $a\in\TT$ possesses exactly two children, distinguished as the \textit{left child} and \textit{right child}.\footnote{Distinguishing between left and right children aligns with the unambiguous standard planar representation of binary trees.}  
		
		\smallskip 
		\item[(iv)](Labels) Every node in $\TT$ is identified by a word: the root node corresponds to the word~$\emptyset$; and for any parent $a\in \TT^0$, its left and right children receive the labels $a1$ and $a2$, constructed by appending $1$ or $2$ to the right of $a$, respectively. Thus, the root node's children take the labels 1 and 2. 
		
	\end{enumerate}
	
	\noindent
    We define the sets of parent and terminal nodes by $\TT^0$ and $\TT^\infty$, respectively. Consequently, $\TT$ is the disjoint union of $\TT^0$ and $\TT^\infty$. We use $\TT$ to denote the tree's representation as a finite connected graph and the collection of words labeling its nodes. This set naturally forms a partially ordered structure: for any words $a,b$, the relation $a\le b$ holds whenever $b = ac$ for some word $c$.
	
\end{definition}

For $j\in\N$, let $\Tr_j$ represent the family of all binary trees containing $j$ parents, referred to as the $j$\emph{-th generation of trees}. By Definition~\ref{DEF:tree}, any $\TT\in\Tr_j$ satisfies
\begin{align*}
	| \TT^0 |  = j \quad \text{and} \quad |\TT^\infty| = j+1.
\end{align*}

Specifically, the initial three generations are visualized below via their graphical representations:
\begin{align}
	\Tr_1 & = \big\{ \<1> \big\}, \\
	\Tr_2 & = \left\{ \<21>, \<22> \right\}, \label{tree_rep}\\
	\Tr_3 &  = \left\{ \<31>, \<32>, \<33>, \<34>, \<35> \right\}.
\end{align}

Alternatively, we can also use the following partially ordered sets indexing their nodes to represent the trees (as in Definition \ref{DEF:tree}(iv)):
\begin{align*}
	\<1> 
	&
	= \{\emptyset\}
	, 
	\\
	\<21>
	&
	=
	\{ \emptyset, 1 ,2, 11,12  \}
	, 
	\\
	\<22>
	&
	=
	\{\emptyset, 1,2, 21,22\}
	, 
	\\
	\<31>
	&
	= 
	\{
	\emptyset, 1,2, 11,12, 111, 112
	\}
	, \ldots
\end{align*}

\noindent
The total count of distinct structures in $\Tr_j$ coincides with the $j$-th Catalan number:
\begin{align}\label{eq:catalan}
	| \Tr_j | = \frac{1}{j+1} \binom{2j}{j}  = \frac{(2j)!}{(j+1)! j !}.
\end{align}

For readibility, we will reserve the symbols $\bul$, $\star$, $\circ$, $\dia$ and $\ast$ to denote nodes in a tree and their respective associated word. 
Next, we introduce some additional notation to identify different nodes in a tree.

\begin{definition}\rm
	\label{DEF:tree2}
	Let $\TT$ be a binary tree in the sense of Definition~\ref{DEF:tree} and 
	$\bul, \star$ be two nodes in $\TT$. 
	
	\begin{enumerate}

		\smallskip
		\item[(i)]
		If $\bul \in \TT\setminus \{ \emptyset\}$, we write $\pb(\bul)$ to denote the \emph{parent node} of $\bul$. If $\pb(\bul)\neq \emptyset$, we write $\gb(\bul)=\pb(\pb(\bul))$.
		
		\smallskip
		\item[(ii)] 
		If $\bul, \star\in \TT \setminus\{ \emptyset \}$ are distinct and share the same parent, they are called \textit{siblings}. We write $\sbf(\bul)$ for the sibling of $\bul$. 
		
		\smallskip
		\item[(iii)] 
		Given $\bul\in \TT^0$, we say $\bul$ is a \textit{final parent} if its children $\bul1, \bul2 \in \TT^\infty$. The set of final parents is denoted by $\TT^{0,\ff}$.

	\end{enumerate}

\end{definition}

	






\begin{definition}[{$u$-trees and $v$-trees}]
	A $u$-tree (resp. $v$-tree) is a tree $\TT$ together with a coloring map $c:\TT\to \{u,v,\ubar, \vbar\}$ with the following properties:
	\begin{enumerate}
		\item $c(\emptyset)=u$ (resp. $c(\emptyset)=v$).
		\item Given $\bul\in \TT^0$, 
		\begin{enumerate}
			\item if $c(\bul)=u$, then $c(\bul1)=\ubar$ and $c(\bul2)=v$.
			\item if $c(\bul)=\ubar$, then $c(\bul1)=u$ and $c(\bul2)=\vbar$.
			\item if $c(\bul)=v$, then $c(\bul1)=c(\bul2)=u$.
			\item if $c(\bul)=\vbar$, then $c(\bul1)=c(\bul2)=\ubar$.	
		\end{enumerate}
	
	\end{enumerate}
	We deonte the set of $u$-trees (resp. $v$-trees) with $j+1$ leaves by $\Tr_j^u$ (resp. $\Tr_j^v$). Moreover, we define $\TT^{0}_u$, $\TT^{0,\ff}_u$ and $\TT^\infty_u$ as the set of parents, final parents and leaves with color $u$. An analogous defintion holds for the colors  $\ubar$, $v$ and $\vbar$.
\end{definition}


\begin{definition}\rm 
	
	Let $j\in\N$ and $\TT \in \Tr_j^u\cup \Tr_j^v$. 
	
	\begin{enumerate}
		\item[(i)] (Index function) 
		We define the index function $\vec\xi : \TT\to \CC^\TT$ such that $\vec\xi = (\xi_\bul)_{\bul\in\TT}$, where
		\begin{align}
			\label{parent}
			\xi_\bul = \xi_{\bul1} + \xi_{\bul2}, \quad \bul\in \TT^0,
		\end{align}
		and $\bul1$ and $\bul2$ denote the children of $\bul$. Moreover, we define the set $\G(\TT)$ as the set of convolution relations on the tree $\TT$:
		\begin{align}
			\label{Gamma}
			\G(\TT) : = \big\{ \vec\xi \in \R^\TT: \ \xi_\bul = \xi_{\bul1} + \xi_{\bul2}, \ \bul \in \TT^0 \big\}. 
		\end{align}

		\smallskip
		
		\item[(ii)] (Phase function) 
		Given a parent node $\star\in\TT^0$, we define the partial phase function for the tree $\cherry{\star}{}{}=\{\star, \star1, \star2\}$ as
		\begin{align}
			\label{psi-circ}
			\Psi(\star) = \Psi(\cherry{\star}{}{}) : = \begin{cases}
				\xi_\star^2+\xi_{\star1}^2-a\xi_{\star2}^2-\lambda & \mbox{if }c(\star)=u\\
				-\xi_\star^2-\xi_{\star1}^2+a\xi_{\star2}^2+\lambda & \mbox{if }c(\star)=\ubar\\
				a\xi_\star^2+\lambda-\xi_{\star1}^2-\xi_{\star2}^2 & \mbox{if }c(\star)=v\\
				-a\xi_\star^2-\lambda+\xi_{\star1}^2+\xi_{\star2}^2 & \mbox{if }c(\star)=\vbar
			\end{cases}. 
		\end{align}
	
		The total phase function of the tree $\TT$ is defined as
		\begin{equation}\label{eq:additivity}
			\Psi(\TT) = \sum_{\star \in \TT^0} \Psi(\star). 
		\end{equation}
		\item[(iii)] 
		(Multiplier) For $\star\in \TT^0$, the associated multiplier $K_\star$ is simply
		\begin{equation}
			\label{Kmul}
			K_{\star} := -\frac{1}{\Psi(\star)}.
		\end{equation}
		\item[(iv)] (Multilinear integral term) Consider the lexicographic ordering of terminal nodes,
		$$
		\bul_1\le \bul_2 \le \dots \le \bul_{j+1}.
		$$
		Given a multiplier $m:\R^{\TT}\to \CC$ and functions $f_\ell:\R\times \R\to \CC$, $\ell=1, \dots, j+1$, we define
		$$
		\Ical(\TT, m; f_1, \dots, f_{j+1})(t)=i\int_{\Gamma(\TT)} e^{it\Psi(\TT)}m(\vec{\xi}) \prod_{\bul_j\in \TT^\infty_u\cup \TT^\infty_v} {f_\ell}(t, \xi_{\bul_j})\cdot  \prod_{\bul_j\in \TT^\infty_{\ubar}\cup \TT^\infty_{\vbar}} {f^\ast_\ell}(t, \xi_{\bul_j}) d\vec{\xi}.
		$$
		where we recall that $f^\ast(\xi)=\overline{f}(-\xi)$.
		\item[(v)] (Nonlinear integral term) In addition to item (iv), given functions $f,g:\R\times \R \to \CC$, set
		$$
		f_\ell = \begin{cases}
			f, & \mbox{if }c(\bul_\ell)\in\{u,\ubar\}\\
			g, & \mbox{if }c(\bul_\ell)\in\{v,\vbar\}
		\end{cases}.
		$$
		We define the nonlinear integral term as
\begin{align*}
				\Ical(\TT, m; [f,g])&:=	\Ical(\TT, m; f_1, \dots, f_{j+1})\\&=i\int_{\Gamma(\TT)} e^{it\Psi(\TT)}m(\vec{\xi}) \prod_{\bul\in \TT^\infty_u} {f}_\bul(t) \cdot \prod_{\bul\in \TT^\infty_{\ubar}} {f}^\ast_\bul(t) \cdot \prod_{\bul\in \TT^\infty_v} {g}_\bul(t)\cdot \prod_{\bul\in \TT^\infty_{\vbar}} {g}^\ast_\bul(t)d\vec{\xi}.
\end{align*}
		where  $ f_\bul(t) := f(t,\xi_\bul)$ for a label $\bul$. 
		
		\item[(vi)] (Convolution plane decomposition) Given two sets $U, V\subset \R^2$, for each $\bul\in\TT^0$, we set
      
\begin{equation}\label{defi:R}
		\ind_{R_\bul}=\begin{cases}
			1 & ( \xi_{\bul1}, \xi_{\bul2})\in U \mbox{ and }c(\bul)\in\{u,\ubar\}\\
			1 & ( \xi_{\bul1}, \xi_{\bul2})\in V \mbox{ and }c(\bul)\in\{v,\vbar\}\\ 0 & \mbox{otherwise}
		\end{cases}
\end{equation}
We will write $U_\bul$ to denote the condition $(\xi_{\bul1},\xi_{\bul_2})\in U$ whenever $c(\bul)\in\{u,\ubar\}$ (an analogous definition holds for $V$).

	\end{enumerate}
\end{definition}
\begin{remark}
	We stress that the definitions of $K$, $\Psi$ and $R$ depend on whether we are considering an underlying $u$ or $v$-tree.
\end{remark}

Using the notations above, system \eqref{2nls} can be written as
\begin{equation}
\begin{cases}
	\dt \tilde{u}= \Ical(\cherry{u}{}{}, K_\emptyset\Psi(\emptyset); [\tilde{u}, \tilde{v}])\label{eq:tildeuv}\\
	\dt \tilde{v}= \Ical(\cherry{v}{}{}, K_\emptyset\Psi(\emptyset); [\tu,\tv])
\end{cases}
\end{equation}

\subsection{The gauge transform}

Motivated by the works \cite{CCR, CCR2}, given subsets $U, V\subset \R^2$, we define the gauge transform
$$
\tu = \tw + \Ical(\cherry{u}{}{}, -iK_\emptyset\ind_U; [\tw,\tz]),  \quad \tv = \tz + \Ical(\cherry{u}{}{}, -iK_\emptyset\ind_V; [\tw,\tz])
$$
and set
$$
w(t)=\F_\xi^{-1}(e^{-it\xi^2}\tw),\quad z(t)=\F_\xi^{-1}(e^{-it(a\xi^2+\lambda)}\tz). \quad (w_0,z_0)=(w(0),z(0)).
$$

\begin{theorem}\label{thm:expressao multiplicadores}
	At a formal level, suppose that $(u,v):[0,T]\times \R\to \CC$ is a solution to \eqref{2nls}. Then $(w,z):[0,T]\times \R \to \CC$ solves
	$$
\begin{cases}
		\dt\tw(t) =  \sum_{j\ge 1} \sum_{\TT\in \Tr^u_j} \sum_{\ell=1}^3 \Ical(\TT, \mul_\ell(\TT);[\tw,\tz])(t)\\
		\dt\tz(t) =  \sum_{j\ge 1} \sum_{\TT\in \Tr^v_j} \sum_{\ell=1}^3 \Ical(\TT, \mul_\ell(\TT);[\tw,\tz])(t)
\end{cases}
	$$
	where
 the multipliers are given by
\begin{align}
	\mul_1(\TT) &=(-1)^{j+1} \ind_{R_\star^c} K_\star\Psi(\star) \bigg( \prod_{\bul \in \TT^0 \setminus\{\star\}}  K_\bul  \ind_{R_\bul} \bigg),
	&& \text{if} \  \TT^{0,\ff} = \{\star\}, \nonumber\\
	\mul_2(\TT) &=(-1)^{j}  K_{\pb(\star)}\Psi(\pb(\star)) \bigg( \prod_{\bul \in \TT^0 \setminus\{\pb(\star)\}}  K_\bul  \ind_{R_\bul} \bigg),
	&&\text{if} \  \TT^{0,\ff} = \{\star\},  \ \star\neq \emptyset, \label{wint0c}\\
	\mul_3(\TT) &=(-1)^{j+1}  K_\star\Psi(\star) \bigg( \prod_{\bul \in \TT^0 \setminus\{\star\}}  K_\bul  \ind_{R_\bul} \bigg),
	&& \text{if} \  \TT^{0,\ff} = \{\star1, \star2\}, \nonumber\\
	\mul_\l(\TT) &= 0, \quad \l=1,2,3, && \text{otherwise}. \nonumber
\end{align}
	
\end{theorem}

\begin{proof}[{Sketch of the proof}]
The proof follows exactly as in \cite[Section 3]{CCR}. The only difference is in the fact that here we are dealing with a system instead of a single equation and therefore, when performing integrations-by-parts in time, when the time derivative falls onto $\tilde{u}$ (resp. $\tilde{v}$), one must replace it using the first (resp. second) equation in \eqref{eq:tildeuv}. The precise bookkeeping is achieved using the color function $c(\bul)$ (which indicates whether the node $\bul$ corresponds to $u, v, \overline{u}$ or $ \vbar$). We leave the details to the interested reader.
\end{proof}

\begin{remark}
	If we now write
	$$
	\Ncal_\ell(\TT, w,z)(t)=\begin{cases} \F_\xi^{-1}\left(e^{-it\xi^2}\Ical(\TT, \mul_\ell(\TT);[\tw,\tz])\right)(t), & \TT u\mbox{-tree}\\
		\F_\xi^{-1}\left(e^{-it(a\xi^2+\lambda)}\Ical(\TT, \mul_\ell(\TT);[\tw,\tz])\right)(t), & \TT v\mbox{-tree}
	\end{cases},
	$$
	the gauged \eqref{2nls} system is formally given by
\begin{equation}\label{eq:gaugedsystem}\tag{$\Gc$-NLS$^2$}
		\begin{cases}
		iw_t + w_{xx} = \sum_{j\ge 1}\sum_{\TT\in \Tr^u_j} \sum_{\ell=1}^3 \Ncal_\ell(\TT,w,z)\\
		
		iz_t + az_{xx} -\lambda z= \sum_{j\ge 1}\sum_{\TT\in \Tr^v_j} \sum_{\ell=1}^3 \Ncal_\ell(\TT,w,z)
	\end{cases}
\end{equation}
\end{remark}

\subsection{Multilinear estimates for the gauged equation}

Informed by the proofs of Lemmas \ref{lemma estimate bar uv}-\ref{lemma estimate uu}, over the low-regularity region \eqref{S_low}, the regularity obstructions are caused by the interactions described in Table \ref{table nls problematic regions a<1/2}. As such, we define $V=V^1\cup V^2$.
    \begin{table}[ht]
        \centering
        \renewcommand{\arraystretch}{1.15}
        \begin{tabular}{|c|c|c|}
        \hline
         Obstruction & Problematic region  \\
        \hline
        $s>-k -3/2$ & $U = \{(\xi_{1},\xi_2)\in \Gamma(\<1>): \hspace{2mm} \xi_{ 2} \simeq -\xi_{ 1}, \hspace{2mm} |\xi_{ 1}|> 1/\delta\}$  \\
        \hline
        $k>-3/4$ & $V^1_{ } = \{(\xi_{1},\xi_2)\in \Gamma(\<1>): \hspace{2mm} \xi_{ 2} \simeq -\xi_{ 1}, \hspace{2mm} |\xi_{ 1}|> 1/\delta\}$   \\
        \hline
        $s<2k+1$ & $V^2 = \{(\xi_{1},\xi_2)\in \Gamma(\<1>): (\xi_{ 1}\simeq \xi_{ 2} \text{ or }a\xi_{}\simeq \xi_{ 1} \text{ or }a\xi_{ }\simeq \xi_{ 2}),\ |\xi_{ 1}|> 1/\delta  \}$  \\
        \hline
        \end{tabular}
        \caption{Problematic regions.}
        \label{table nls problematic regions a<1/2}
    \end{table}

\begin{proposition}[Multilinear estimates]\label{prop:bourgL2}
	Let $k,s\in (-1,0)$, $0<\delta\ll 1$ and $T>0$. Given $j \in\N$, $\TT \in \Tr_j^u\cup \Tr_j^v$, and $\l=1,2,3$, there exists $b>\frac12$, $b'>b-1$ and $C>0$ (independent of $j$ and $\TT$) such that:

	\medskip
	(i) if $\TT\in\Tr_j^u$, then 
        \begin{equation}
            \left\|\Nl_\l(\TT; f_1,\dots, f_{j+1})  \right\|_{X^{k,b'}_T}  \le T^{0+}C^{j/2}\delta^{j/2-3/2}\prod_{\substack{m=1\\c(\bullet_m)=u,\ubar}}^{j+1}\|f_m\|_{X^{k,b}_T}\prod_{\substack{m=1\\c(\bullet_m)=v,\vbar}}^{j+1}\|f_m\|_{Y^{s,b}_T}.
        \end{equation}

    (ii) if $\TT\in\Tr_j^v$, then

    \begin{equation}
        \left\|\Nl_\l(\TT; f_1,\dots, f_{j+1})  \right\|_{Y^{s,b'}_T}  \le T^{0+}  C^{j/2}\delta^{j/2-3/2}\prod_{\substack{m=1\\c(\bullet_m)=u,\ubar}}^{j+1}\|f_m\|_{X^{k,b}_T}\prod_{\substack{m=1\\c(\bullet_m)=v,\vbar}}^{j+1}\|f_m\|_{Y^{s,b}_T}.
    \end{equation}
\end{proposition}

Before we move to the proof, observe that on $R_\bullet$ (see \eqref{defi:R}), it always holds that  
    $$
    |\Psi(\bullet)| \sim |\xi_{\bullet1}|^2 \sim |\xi_{\bullet2}|^2.
    $$
and  that
    \begin{equation}\label{equation key fact}
        |\xi_{\sbf(\ast)}|\sim|\xi_{\ast}| \gtrsim |\xi_{\pb(\ast)}| \quad\text{ for all } (\xi_\ast,\xi_{\sbf(\ast)}) \in R_{\pb(\ast)}.
    \end{equation}
    This implies $|\xi_{\ast}| \gtrsim|\xi|$. More precisely, $|\xi_{\ast}| \sim |\xi_{\pb(\ast)}|$ whenever $(\xi_\ast,\xi_{\sbf(\ast)}) \in V^2_{\pb(\ast)}$. In contrast, $|\xi_{\ast}| \gg |\xi_{\pb(\ast)}|$ if $(\xi_\ast,\xi_{\sbf(\ast)}) \in U_{\pb(\ast)} \cup V^1_{\pb(\ast)}$ (in particular, $|\xi_{\ast}| \gg|\xi|$).

    Throughout the following proof,  universal constants  may change from line to line but remains independent of $j$ and $\TT$. Furthermore, as we will compute derivatives of the resonance function over the convolution hyperplane, it is worth to define
    \[\dd (\star,\ast) \Psi(\TT) \coloneqq \partial_{\xi_{\star}} \Psi(\TT) \text{ for fixed } \xi_{\bullet} \text{ for all } \bullet \in \{\emptyset\} \cup{\TT^\infty \setminus\{\star,\ast \},} \]
where $\xi_\ast$ is viewed as the dependent variable via the convolution relation. Finally, for $\bullet \in \TT$, we define the associated regularity as
    \begin{align}\label{equation exponent r}
        r_\bullet=
        \begin{cases}
            k, &\text{ if } c(\bullet) \in\{u,\ubar\}, \\
            s, &\text{ if } c(\bullet) \in\{v,\vbar\}.
        \end{cases}
    \end{align}

\begin{proof}[Proof of Proposition \ref{prop:bourgL2}]
        Without\footnote{We highly recommend sketching the graph representations of the trees (cf.~\eqref{tree_rep}) while going through the proof.} loss of generality, assume $\lambda=0$. According to Theorem \ref{thm:expressao multiplicadores}, the multipliers are given, up to a sign\footnote{The signs are not relevant to the proof.}, by 
        
        \begin{align}
        	\mul_1(\TT) &= \indicatrix_{R_\star^c}  \bigg( \prod_{\bullet \in \TT^0 \setminus\{\star\}}  K_\bullet  \indicatrix_{R_\bullet} \bigg),
        	&& \text{if} \  \TT^{0,\ff} = \{\star\}, \nonumber\\
        	\mul_2(\TT) &=   \prod_{\bullet \in \TT^0 \setminus\{\pb(\star)\}}  K_\bullet  \indicatrix_{R_\bullet} ,
        	&&\text{if} \  \TT^{0,\ff} = \{\star\},  \ \star\neq \emptyset, \\
        	\mul_3(\TT) &=\prod_{\bullet \in \TT^0 \setminus\{\star\}}  K_\bullet  \indicatrix_{R_\bullet} ,
        	&& \text{if} \  \TT^{0,\ff} = \{\star1, \star2\}, \nonumber\\
        	\mul_\l(\TT) &= 0, \quad \l=1,2,3, && \text{otherwise}. \nonumber
        \end{align}
The proof will then be split into the estimates of Types $\I$, $\II$ and $\III$ terms.

\medskip

        \noindent\textbf{Type I.} The case $j=1$ was treated in the proofs of Lemmas \ref{lemma estimate bar uv} and \ref{lemma estimate uu}. Assume $j\geq2$. Here, there is a unique final parent, denoted by $\star$. Let $\ast \coloneqq \pb(\star)$. Observe that, up to permutations, for the leaves at the bottom of the tree, we have three possibilities:

        \begin{enumerate}
            \item $\ast11,\ast12, \ast2$ and $c(\ast11,\ast12, \ast2)= (\ubar,v,u)$,\footnote{We adopt the  notation $c(\bullet_1, \cdots,\bullet_n) \coloneqq (c(\bullet_1), \cdots,c(\bullet_n ))$.}
            \item $\ast11,\ast12, \ast2$ and $c(\ast11,\ast12, \ast2)= (\ubar,v,\vbar)$,
            \item $\ast1,\ast21, \ast22$ and $c(\ast1,\ast21, \ast22)= (\ubar,u,u)$,
        \end{enumerate}
        where we omit the conjugate cases since the argument remains the same. Furthermore, expressing the third configuration as $\ast11,\ast12, \ast2$ with $c(*2) = \ubar$ allows for a unified analysis. Consequently, the total phase takes one of three forms:
        
        \begin{align}\label{equation tree phase}
            \Psi(\TT) = 
            \begin{cases}
                \cdots+\xi_{\ast11}^2-a\xi_{\ast12}^2- \xi_{\ast2}^2, &\text{if }c(\ast11,\ast12, \ast2)= (\ubar,v,u),\\
                \cdots+\xi_{\ast11}^2-a\xi_{\ast12}^2+ a\xi_{\ast2}^2,&\text{if }c(\ast11,\ast12, \ast2)= (\ubar,v,\vbar),\\
                \cdots-\xi_{\ast11}^2-\xi_{\ast12}^2+ \xi_{\ast2}^2,&\text{if }c(\ast11,\ast12, \ast2)= (u,u,\ubar).
            \end{cases}
        \end{align}

        We will apply Lemma \ref{lemma Schur's test with weight}. Here,
        \[\M = \bigg(\prod_{\bullet \in \TT^0 \setminus\{*1\}}   |K_\bullet| \bigg)\bigg(\prod_{\bullet \in \TT^\infty \setminus\{*11,*12, \ast2\}}   \frac{1}{\langle\xi_\bullet \rangle^{r_\bullet} } \bigg) \frac{\langle\xi \rangle ^r}{\langle\xi_{\ast11} \rangle ^{k} \langle\xi_{\ast12} \rangle ^{r_{\ast12}}\langle\xi_{\ast2} \rangle ^{r_{\ast2}}}.\]

        Since $(\xi_{\bullet1},\xi_{\bullet2}) \in R_\bullet$ for every $\bullet \in \TT^0 \setminus\{\ast1\}$, we deduce $|K_\bullet| \sim |\Psi(\bullet)| \sim|\xi_{\bullet1}|^{-2}$ (refer to Table \ref{table nls problematic regions a<1/2}). Let $\TT_{\ast}^\infty \coloneqq \TT^\infty \setminus\{\ast11,\ast12, \ast2\}$. Then
        \begin{equation}\label{equation M}
            \M \sim \bigg(\prod_{\bullet \in \TT^\infty_\ast }   \frac{1}{\langle\xi_\bullet \rangle^{r_\bullet+2} } \bigg) \frac{\langle\xi \rangle ^r}{\langle\xi_{\ast11} \rangle ^{k} \langle\xi_{\ast12} \rangle ^{r_{\ast12}}\langle\xi_{\ast2} \rangle ^{r_{\ast2}+2}}.
        \end{equation}
Finally, observe that
        \begin{equation}\label{inequality largest freq}
            |\xi_{\ast2}|\sim |\xi_{\ast1}| \gtrsim|\xi_{\bul}|,\quad \text{for all }\bul\in\TT.
        \end{equation}

\medskip
        
        We divide the analysis into two situations:

        \vspace{3 mm}
        \noindent\hypertarget{situation1}{\textbf{Situation 1.}} We do not have  $j=2$, $c(\TT^\infty)= \{\ubar,v,u\}$, and $(\xi_{1},\xi_{2})\in V^2$.

        \vspace{1 mm}

        As $(\xi_{\bullet1},\xi_{\bullet2}) \in R_{\bullet}$ for every $ \bullet \in\TT^0\setminus \{\ast1\}$, we have $|\xi_{\bullet2}|\sim |\xi_{\bullet1}|$. We claim that
        \begin{equation}\label{inequality xi small}
            |\xi| \ll |\xi_{\ast1}| \lesssim \max\{|\xi_{\ast11}|,|\xi_{\ast12}|\}.
        \end{equation}
        Indeed, this is immediate if $(\xi_{\ast1},\xi_{\ast2}) \in U_\ast$ or $(\xi_{\ast1},\xi_{\ast2}) \in V_{\ast}^1$ by the definitions in Table \ref{table nls problematic regions a<1/2}. If $(\xi_{\ast1},\xi_{\ast2}) \in V_{\ast}^2$, then $j>2$ under the assumption in \hyperlink{situation1}{Situation 1}. Consequently, $R_{\pb(\ast)} = U_{\pb(\ast)}$, which yields $|\xi_{\ast}| \gg |\xi_{\pb(\ast)}| \gtrsim |\xi|$ via \eqref{equation key fact}.

        \vspace{2mm}
        \noindent \underline{\textbf{Case A:}
        $|\xi_{\ast11}| \gg|\xi_{\ast12}|.$} 
        
        We check the conditions of Lemma \ref{lemma Schur's test with weight}, taking $\M_1=|\xi_{*2}|\Xi^{0-}$ and $\M_2=\M^2|\xi_{*2}|^{-1}\Xi^{0+}$:

        \[\sup_{\xi_{\ast 11}, \xi,\xi_{\bullet \in \TT_\ast^\infty}} \int_{|\Psi(\TT)-\alpha| <M} \mathcal{M}_1 \Xi^{0+} d\xi_{\ast2} = \sup_{\xi_{\ast 11}, \xi,\xi_{\bullet \in \TT_\ast^\infty}} \int_{|\Psi(\TT)-\alpha| <M} |\xi_{\ast2}| d\xi_{\ast2 } \]
        \begin{equation}\label{schur case A}
            \lesssim\sup_{\xi_{\ast 11}, \xi,\xi_{\bullet \in \TT_\ast^\infty}} \int_{|\Psi(\TT)-\alpha| <M}  d\Psi(\TT) \lesssim M,
        \end{equation}
        where we performed a change of variable, as $|\dd(\ast2, *12)\Psi(\TT)|\sim |\xi_{\ast 2}|$ due to $|\xi_{\ast 2}| \sim |\xi_{\ast 11}| \gg |\xi_{\ast 12}|$. On the other hand,
        \[I \coloneqq \sup_{\xi_{\ast 12}, \xi_{\ast 2}} \int_{|\Psi(\TT)-\alpha| <M} \mathcal{M}_2 \Xi^{0+} d\xi_{\ast11}d\xi_{\bullet \in \TT_\ast^\infty} \]
        \begin{equation}\label{schur 2 case A}
            \sim \sup_{\xi_{\ast 12}, \xi_{\ast 2}} \int_{|\Psi(\TT)-\alpha| <M} \bigg(\prod_{\bullet \in \TT^\infty_\ast }   \frac{1}{\langle\xi_\bullet \rangle^{2r_\bullet+4} } \bigg) \frac{\langle\xi \rangle ^{2r}}{\langle\xi_{\ast11} \rangle ^{2k} \langle\xi_{\ast12} \rangle ^{2r_{\ast12}}\langle\xi_{\ast2} \rangle ^{2r_{\ast2}+5-}} d\xi_{\ast11}d\xi_{\bullet \in \TT_\ast^\infty}
        \end{equation}

        \[\lesssim \sup_{\xi_{\ast 12}, \xi_{\ast 2}} \int_{|\Psi(\TT)-\alpha| <M} \bigg(\prod_{\bullet \in \TT^\infty_\ast }   \frac{1}{\langle\xi_\bullet \rangle^{2r_\bullet+4} } \bigg) \frac{\langle\xi \rangle ^{2r}}{\langle\xi_{\ast11} \rangle ^{2k} \langle\xi_{\ast12} \rangle ^{2r_{\ast12}}\langle\xi_{\ast2} \rangle ^{2r_{\ast2}+6-}} d\Psi(\TT)d\xi_{\bullet \in \TT_\ast^\infty},\]
        since $|\dd(\*11,\emptyset)\Psi(\TT)|\gtrsim |\xi_{\ast 2}|$. Then, for $-1<k,s\leq 0$ and $|\xi_{\ast2}|\gtrsim |\xi_\bullet|$ for all $\bullet \in \TT$, we conclude
        
        \[\frac{\langle\xi \rangle ^{2r}}{\langle\xi_{\ast11} \rangle ^{2k} \langle\xi_{\ast12} \rangle ^{2r_{\ast12}}\langle\xi_{\ast2} \rangle ^{2r_{\ast2}+6-}} \lesssim \frac{1}{\langle\xi_{\ast11} \rangle ^{2k} \langle\xi_{\ast12} \rangle ^{2r_{\ast12}}\langle\xi_{\ast2} \rangle ^{2r_{\ast2}+6-}}\]
        
        \[\lesssim \frac{1}{\langle\xi_{\ast11} \rangle ^{2k+2} \langle\xi_{\ast12} \rangle ^{2r_{\ast12}+2}\langle\xi_{\ast2} \rangle ^{2r_{\ast2}+2-}} \leq 1.\]
        Hence,
        \[I\lesssim \sup_{\xi_{\ast 12}, \xi_{\ast 2}} \int_{|\Psi(\TT)-\alpha| <M} \bigg(\prod_{\bullet \in \TT^\infty_\ast }   \frac{1}{\langle\xi_\bullet \rangle^{2r_\bullet+4} } \bigg)  d\Psi(\TT)d\xi_{\bullet \in \TT_\ast^\infty} \lesssim  M\prod_{\bullet \in \TT^\infty_\ast } \int_{|\xi_\bullet| \gtrsim1/\delta}  \frac{ \,d\xi_{\bullet }}{\langle\xi_\bullet \rangle^{2r_\bullet+4} }\] 
        
        \[\prod_{\bullet \in \TT^\infty_\ast } \int_{|\xi_\bullet|\gtrsim1/\delta}  \frac{ \,d\xi_{\bullet }}{\langle\xi_\bullet \rangle^{2+} }\leq MC^{j-2} \delta^{j-2}.\]

        \vspace{2mm}
        \noindent \underline{\textbf{Case B:}
        $|\xi_{\ast11}| \ll|\xi_{\ast12}|.$} 
        
        This argument mirrors Case A upon interchanging $\xi_{\ast11}$ and $\xi_{\ast12}$.
        
        \vspace{2mm}
        \noindent \underline{\textbf{Case C:}
        $|\xi_{\ast11}| \sim |\xi_{\ast12}|.$} 
        
        In light of \eqref{inequality xi small}, $|\xi_{\ast11}| \gg |\xi|$. Due to the distinct properties of the total phase $\Psi(\TT)$ within \eqref{equation tree phase}, the remainder of the proof splits into two subcases: $(\xi_{*1},\xi_{*2}) \not \in V_\ast^2$ and $(\xi_{*1},\xi_{*2})  \in V_\ast^2$.

        \vspace{2mm}
        \noindent \underline{\textbf{Subcase C1:} $(\xi_{*1},\xi_{*2}) \not \in V_\ast^2$.} 
        
        According to Table \ref{table nls problematic regions a<1/2}, $\xi_{\ast2} \simeq -\xi_{\ast1} $, which implies that $\xi_{\ast11}\not\simeq -\xi_{\star2}$ and  $\xi_{\ast12}\not\simeq -\xi_{\star2}$. We invoke Lemma \ref{lemma Schur's test with weight} analogously to Case A, after we check that the change of variables may still be performed. If $ c(\ast11,\ast12, \ast2)= (\ubar,v,u)$  or $c(\ast11,\ast12, \ast2)= (u,u,\ubar)$, then
        \[|\dd(\ast11,\ast2)\Psi(\TT)| \sim |\xi_{\ast11}+\xi_{\ast2}|\gtrsim |\xi_{\ast2}|.\]
        If  $ c(\ast11,\ast12, \ast2)= (\ubar,v,\vbar),$
        \[|\dd(\ast12,\ast2)\Psi(\TT)| \sim |\xi_{\ast12}+\xi_{\ast2}|\gtrsim |\xi_{\ast2}|.\]
        and thus (up to harmless permutations of variables), we may proceed as in \eqref{schur case A} and thus the reasoning of Case A applies.

        \vspace{2mm}
        \noindent\underline{ \textbf{Subcase C2:} $(\xi_{*1},\xi_{*2})  \in V_\ast^2$.} 
        
        Since we are within \hyperlink{situation1}{Situation 1}, we have $j\geq 3$ alongside with
        \begin{equation}\label{equation fase estrela}
            \Psi(\TT) = \cdots+ \xi_{\sbf(\ast)}^2 +\xi_{\ast11}^2-a\xi_{\ast12}^2- \xi_{\ast2}^2,
        \end{equation}
        If either 
        $|\xi_{\ast11}+\xi_{\ast2}|\gtrsim|\xi_{\ast2}|$ or $|-a\xi_{\ast12}+\xi_{\ast2}|\gtrsim|\xi_{\ast2}|$ hold, we may still proceed as in Case A. We then focus on the case $\xi_{\ast11} \simeq -\xi_{\ast2} \simeq -a\xi_{\ast12}$. Since $R_{\pb(*)} = U_{\pb(*)}$, we have
        \begin{equation}\label{equation freq estrela}
            \xi_{\sbf(\ast)} \simeq  -\xi_{\ast} = -\xi_{\ast11}-\xi_{\ast12}-\xi_{\ast2} \simeq -\xi_{\ast12}.
        \end{equation}
        Therefore, it follows from \eqref{equation M} that
        \[ \M \sim \bigg(\prod_{\bullet \in \TT^\infty_\ast \setminus{\{\sbf(\ast)\}}}   \frac{1}{\langle\xi_\bullet \rangle^{r_\bullet+2} } \bigg) \frac{\langle\xi \rangle ^r}{|\xi_{\ast2} | ^{3k+s+4}}.\]

        We are now poised to check the criteria of Lemma \ref{lemma Schur's test with weight}. Indeed, setting $\M_1=|\xi_{*2}|\Xi^{0-}$ and $\M_2=\M^2|\xi_{*2}|^{-1}\Xi^{0+}$, we have
        \[\sup_{\xi_{\ast 11}, \xi_{\ast 12},\xi_{\bullet \in \TT_\ast^\infty}} \int_{|\Psi(\TT)-\alpha| <M} \mathcal{M}_1 \Xi^{0+} d\xi_{\ast2} = \sup_{\xi_{\ast 11}, \xi_{\ast 12},\xi_{\bullet \in \TT_\ast^\infty}} \int_{|\Psi(\TT)-\alpha| <M} |\xi_{\ast2}| d\xi_{\ast2 } \] 
        \[\lesssim\sup_{\xi_{\ast 11}, \xi_{\ast 12},\xi_{\bullet \in \TT_\ast^\infty}} \int_{|\Psi(\TT)-\alpha| <M}  d\Psi(\TT) \lesssim M,\]
        since $|\dd (\emptyset, *2) \partial \Psi (\TT) |\gtrsim |\xi_{*2}|$. A similar substitution can be executed on the other side of the interpolation. In fact, \eqref{equation freq estrela} provides
        \[|\dd(\sbf(\ast),\ast11) \Psi(\TT)| \sim |\xi_{\sbf(\ast)}-\xi_{\ast11}| \sim |a-1||\xi_{\ast12}|,\]
        given that $\xi_{\ast11} \simeq -a\xi_{\ast12}$. Since $a \neq 1$, it follows that $|\dd(\sbf(\ast),\ast11) \Psi(\TT)| \gtrsim|\xi_{\ast2}|$, which leads to
        \[ \sup_{\xi, \xi_{\ast 2}} \int_{|\Psi(\TT)-\alpha| <M} \mathcal{M}_2 \Xi^{0+} d\xi_{\ast12}d\xi_{\bullet \in \TT_\ast^\infty} \]
        
        \[\sim \sup_{\xi, \xi_{\ast 2}} \int_{|\Psi(\TT)-\alpha| <M} \bigg(\prod_{\bullet \in \TT_\ast^\infty \setminus \{\sbf(\ast)\}}   \frac{1}{\langle\xi_\bullet \rangle^{2r_\bullet+4} } \bigg) \frac{\langle\xi \rangle ^{2r}}{|\xi_{\ast2} | ^{6k+2s+9-}} d\xi_{\ast12}d\xi_{\bullet \in \TT_\ast^\infty}\]

        \[\lesssim (C\delta)^{j-3} \sup_{\xi, \xi_{\ast 2}, \xi_{\bullet \in \Ta\setminus \{\sbf(\ast)\}}} \int_{|\Psi(\TT)-\alpha| <M} 
        \frac{\langle\xi \rangle ^{2r}}{|\xi_{\ast2} | ^{6k+2s+10-}} d\xi_{\ast12}d\Psi(\TT)\] 
        
        \[\lesssim (C\delta)^{j-3} \sup_{\xi, \xi_{\ast 2}, \xi_{\bullet \in \Ta\setminus \{\sbf(\ast)\}}} \int_{|\Psi(\TT)-\alpha| <M} 
        \frac{1}{|\xi_{\ast12} | ^{6k+2s+10-}} d\xi_{\ast12}d\Psi(\TT) \lesssim C^{j-2}\delta^{j-3} M,\]
        for $k,s>-1$.

        \vspace{2mm}
        
        This concludes the analysis for \hyperlink{situation1}{Situation 1}.

        \vspace{3 mm}

        \noindent \textbf{Situation 2.} $j=2$, $c(\TT^\infty)= \{\ubar,v,u\}$, and $(\xi_{1},\xi_{2}) \in V^2$:

        \vspace{1 mm}
        Under these conditions,
        \[\Psi(\TT) = a\xi^2+ \xi_{11}^2-a \xi_{12}^2 -  \xi_{2}^2.\]
        The assumption $(\xi_{1},\xi_{2}) \in V^2$ guarantees
        \begin{equation}\label{equation freq same order}
            |\xi|\sim |\xi_1| \sim |\xi_2|
        \end{equation}
        and, from \eqref{inequality largest freq}, we have $|\xi_1| \gtrsim|\xi_{11}|, |\xi_{12}|$. 
        
        \vspace{2mm}
        \noindent \underline{\textbf{Case A:}
        $|\xi_{11}| \gg |\xi_{12}|.$} 
        
        Within this regime, $\xi_1 \simeq \xi_{11}$. Observe that if $|\dd (11,2) \Psi(\TT)| \sim |\xi_{11}+ \xi_2| \ll |\xi_2| $, the relation $\xi = \xi_1+\xi_2 \simeq \xi_1 -\xi_{11}$ establishes $|\xi| \ll |\xi_1|$. This is impossible by \eqref{equation freq same order}. We thus obtain $|\dd (11,2) \Psi(\TT)| \gtrsim |\xi_2| \sim|\xi| $. The validation of the hypotheses for Lemma \ref{lemma Schur's test with weight} with $A=\{11,2\}$ proceeds analogously to Case A of \hyperlink{situation1}{Situation 1}.

        \vspace{2mm}
        \noindent \underline{\textbf{Case B:}
        $|\xi_{12}| \gg |\xi_{11}|.$} 
        
        In this case, $\xi_1 \simeq \xi_{12}$. Notice that, whenever $|\partial(\emptyset,12) \Psi(\TT)| \sim |a\xi- a\xi_{12}| \ll |\xi| $, the equivalence $ \xi \simeq\xi_{12} \simeq  \xi_1$ imposes $|\xi_2| \ll |\xi|$, contradicting \eqref{equation freq same order}. We must then have $|\partial(\emptyset,12) \Psi(\TT)| \gtrsim|\xi|$. Setting $A=\{11,2\}$ in Lemma \ref{lemma Schur's test with weight}, the proof follows as in Case A of \hyperlink{situation1}{Situation 1}. 

        \vspace{2mm}
        \noindent \underline{\textbf{Case C:}
        $|\xi_{12}| \sim |\xi_{11}|.$} 
        
        Clearly, $|\xi_{11}|\sim |\xi_1|$. Using \eqref{equation M} and \eqref{equation freq same order}, we have
        \[\M \sim \frac{|\xi|^s}{|\xi_{11}|^k|\xi_{12}|^s |\xi_2|^{k+2}} \sim |\xi|^{-2k-2}  \lesssim \Xi^{0-}.\]
        Let us now check the hypotheses of Lemma \ref{lemma Schur's test with weight} with $A=\{ \emptyset, 2\}$ and $\M_1 = \M_2 = \M $. On the one side of the interpolation, since
$\Psi(\TT)= (1-a)(\xi_{11}+c(\xi,\xi_{2}))^2 + c'(\xi, \xi_{2})$, for $c$ and $c'$ independent of $\xi_{11}$ and $\xi_{12}$, the change of variables $q= \sqrt{(1-a)}(\xi_{11}+c)$ yields
        \begin{equation}\label{equation application lema quadratic integral}
            \sup_{\xi_2,\xi} \int_{|\Psi(\TT)-\alpha| < M}  \M_1 \Xi^{0+}   \, d\xi_{11} \lesssim \sup_{\xi_2,\xi} \int_{|\Psi(\TT)-\alpha| < M}    \, d\xi_{11} \lesssim \sup_{\xi_2,\xi} \int_{|q^2+c'(\xi,\xi_2)-\alpha| < M}    \, dq  \lesssim M^{1/2}.
        \end{equation}
        The other side of the interpolation is treated analogously.
        
        \vspace{2mm}

        \vspace{3 mm}
        \noindent\textbf{Type II.} In this instance, $j\geq 2$. Notice that \eqref{equation tree phase} remains valid and
        \[\M = \bigg(\prod_{\bullet \in \TT^0 \setminus\{\star\}}   |K_\bullet| \bigg)\bigg(\prod_{\bullet \in \TT^\infty_\ast}   \frac{1}{\langle\xi_\bullet \rangle^{r_\bullet} } \bigg) \frac{\langle\xi \rangle ^r}{\langle\xi_{\ast11} \rangle ^{k} \langle\xi_{\ast12} \rangle ^{r_{\ast12}}\langle\xi_{\ast2} \rangle ^{r_{\ast2}}},\]
        where $\TT^\infty_\ast =  \TT^\infty \setminus\{\ast11,\ast12, \ast2\}$. Since $(\xi_{\bullet1},\xi_{\bullet2}) \in R_\bullet$ for $\bullet \in \TT^0 \setminus\{\ast\}$, we have $|K_\bullet| \sim |\Psi(\bullet)| \sim|\xi_{\bullet2}|^{-2}$ (cf. Table \ref{table nls problematic regions a<1/2}) and
        \begin{equation}\label{equation relation freq}
            |\xi_{*11}| \sim |\xi_{*12}|\gtrsim |\xi_{*1}|.
        \end{equation}
        Consequently,
        \begin{equation}\label{equation M II}
            \M \sim \bigg(\prod_{\bullet \in \TT^\infty_\ast }   \frac{1}{\langle\xi_\bullet \rangle^{r_\bullet+2} } \bigg) \frac{\langle\xi \rangle ^r}{|\xi_{\ast11} | ^{k+r_{\ast12}+2} \langle\xi_{\ast2} \rangle ^{r_{\ast2}}}.
        \end{equation}

        We split the analysis into two situations: $j>2$ and $j=2$.
        
        \vspace{3 mm}
        \noindent \textbf{Situation 1.} $j>2$:

        \vspace{2mm}
        \noindent\underline{ \textbf{Case A:}
        $|\xi_{\ast 2}| \gg |\xi_{\ast11}|.$}
        
        In this regime, \eqref{equation relation freq} entails $|\xi_{\ast2}| \simeq |\xi_{\ast}| \sim |\xi_{\sbf(\ast)}|$. Observe that $|\xi_{\ast2}| \gtrsim |\xi_\bullet|$ for every $\bullet \in \TT$, and
        \[\M \sim \bigg(\prod_{\bullet \in \TT^\infty_\ast \setminus\{ s(\ast)\} }   \frac{1}{\langle\xi_\bullet \rangle^{r_\bullet+2} } \bigg) \frac{\langle\xi \rangle ^r}{|\xi_{\ast11} | ^{k+r_{\ast12}+2} |\xi_{\ast2} | ^{r_{\ast2}+r_{\sbf(\ast)}+2}}.\]

        We verify the hypotheses of Lemma \ref{lemma Schur's test with weight} with $\M_1=|\xi_{*2}|\Xi^{0-}$ and $\M_2=\M^2|\xi_{*2}|^{-1}\Xi^{0+}$:

         \[\sup_{\xi_{\ast 11}, \xi,\xi_{\bullet \in \TT_\ast^\infty}} \int_{|\Psi(\TT)-\alpha| <M} \mathcal{M}_1 \Xi^{0+} d\xi_{\ast2} = \sup_{\xi_{\ast 11}, \xi,\xi_{\bullet \in \TT_\ast^\infty}} \int_{|\Psi(\TT)-\alpha| <M} |\xi_{\ast2}| d\xi_{\ast2 } \] 
        \[\lesssim\sup_{\xi_{\ast 11}, \xi,\xi_{\bullet \in \TT_\ast^\infty}} \int_{|\Psi(\TT)-\alpha| <M}  d\Psi(\TT) \lesssim M,\]
        where we performed a change of variables using $|\partial(*2, *12)\Psi(\TT)|\sim |\xi_{\ast 2}|$, justified by $|\xi_{\ast 2}| \gg |\xi_{\ast 11}| \sim |\xi_{\ast 12}|$. For the other side of the interpolation, let
        \[I \coloneqq \sup_{\xi_{\ast 12}, \xi_{\ast 2}} \int_{|\Psi(\TT)-\alpha| <M} \mathcal{M}_2 \Xi^{0+} d\xi d\xi_{\bullet \in \TT_\ast^\infty} \]
        
        \[\sim \sup_{\xi_{\ast 12}, \xi_{\ast 2}} \int_{|\Psi(\TT)-\alpha| <M} \bigg(\prod_{\bullet \in \TT^\infty_\ast \setminus \{s(\ast)\} }   \frac{1}{\langle\xi_\bullet \rangle^{2r_\bullet+4} } \bigg) \frac{\langle\xi \rangle ^{2r}}{|\xi_{\ast11} | ^{2k+2r_{\ast12}+4} |\xi_{\ast2} | ^{2r_{\ast2}+2r_{\sbf(\ast)}+5-}} d\xi d\xi_{\bullet \in \TT_\ast^\infty}.\]

        \[\lesssim \sup_{\xi_{\ast 12}, \xi_{\ast 2}} \int_{|\Psi(\TT)-\alpha| <M} \bigg(\prod_{\bullet \in \TT^\infty_\ast \setminus \{s(\ast)\} }   \frac{1}{\langle\xi_\bullet \rangle^{2r_\bullet+4} } \bigg) \frac{1}{\langle \xi \rangle ^{2r_{\ast2}+2r_{\sbf(\ast)}+5-}} d\xi d\xi_{\bullet \in \TT_\ast^\infty},\]
        where we used $-1<k,s\leq 0$ and $|\xi_{\ast 2}| \gtrsim|\xi|$. Since $|\dd(\ast11, \sbf(\ast)) \Psi (\TT)|\sim |\xi_{\sbf (\ast)}| \gtrsim |\xi|$, a further change of variable to the total phase yields
        \begin{align*}
I &\lesssim \sup_{\xi_{\ast 12}, \xi_{\ast 2}} \int_{|\Psi(\TT)-\alpha| <M} \bigg(\prod_{\bullet \in \TT^\infty_\ast \setminus \{s(\ast)\} }   \frac{1}{\langle\xi_\bullet \rangle^{2r_\bullet+4} } \bigg) \frac{1}{\langle \xi \rangle ^{2r_{\ast2}+2r_{\sbf(\ast)}+6-}} d\xi d\Psi(\TT) d\xi_{\bullet \in \TT^\infty_\ast\setminus\{s(\ast)\}} \\&\lesssim C^{j-2} \delta^{j-3}M,
        \end{align*}
        given that $k,s>-1$ and $|\xi_\bullet|\gtrsim 1/\delta$ for $\bullet \in \TT^\infty_\ast$.

        \vspace{2mm}
        \noindent \underline{\textbf{Case B:}
        $|\xi_{\ast 2}| \lesssim |\xi_{\ast11}|.$} 
        
        Here, $|\xi_{\ast11}| \gtrsim |\xi_\bullet|$ for all $\bullet \in \TT$.

        \vspace{2mm}
        \noindent \underline{\textbf{Subcase B1:} $|\dd(\ast2,\diamond) \Psi (\TT)| \gtrsim|\xi_{\ast11}|$ for some $\diamond \in \{\ast11,\ast12\}$.} 
        
        Without loss of generality, let $\diamond= \ast12$.

        \vspace{2mm}
        \noindent \underline{\textbf{Subcase B1A:}
        $|\xi| \ll |\xi_{\ast11}|.$}  
        
        We apply Lemma \ref{lemma Schur's test with weight} with $\M_1=|\xi_{*11}|\Xi^{0-}$ and $\M_2=\M^2|\xi_{*11}|^{-1}\Xi^{0+}$. By \eqref{equation M II},
        \[\sup_{\xi_{\ast 12}, \xi_{\ast 2},\xi_{\bullet \in \TT_\ast^\infty}} \int_{|\Psi(\TT)-\alpha| <M} \mathcal{M}_1 \Xi^{0+} d\xi_{\ast11} =  \sup_{\xi_{\ast 12}, \xi_{\ast 2},\xi_{\bullet \in \TT_\ast^\infty}} \int_{|\Psi(\TT)-\alpha| <M} |\xi_{\ast11}| d\xi_{\ast11} \]
        
        \[\lesssim\sup_{\xi_{\ast 11}, \xi,\xi_{\bullet \in \TT_\ast^\infty}} \int_{|\Psi(\TT)-\alpha| <M}  d\Psi(\TT) \lesssim M,\]
        since $|\dd (*11,\emptyset)\Psi(\TT)|\sim |\xi_{\ast 11}|$ under $|\xi_{\ast 11}| \gg |\xi|$. For the other side of the interpolation,
        
        \[I \coloneqq \sup_{\xi_{\ast 11}, \xi} \int_{|\Psi(\TT)-\alpha| <M} \mathcal{M}_2 \Xi^{0+} d\xi_{\ast2} d\xi_{\bullet \in \TT_\ast^\infty} \]
        
        \[\sim \sup_{\xi_{\ast 11}, \xi} \int_{|\Psi(\TT)-\alpha| <M} \bigg(\prod_{\bullet \in \TT^\infty_\ast  }   \frac{1}{\langle\xi_\bullet \rangle^{2r_\bullet+4} } \bigg) \frac{\langle\xi \rangle ^{2r}}{|\xi_{\ast11} | ^{2k+2r_{\ast12}+5-} \langle\xi_{\ast2} \rangle ^{2r_{\ast2}}} d\xi_{\ast2} d\xi_{\bullet \in \TT_\ast^\infty}.\]

        \[\lesssim \sup_{\xi_{\ast 11}, \xi} \int_{|\Psi(\TT)-\alpha| <M} \bigg(\prod_{\bullet \in \TT^\infty_\ast  }   \frac{1}{\langle\xi_\bullet \rangle^{2r_\bullet+4} } \bigg) \frac{1}{\langle \xi_{\ast2} \rangle ^{2k+2r_{\ast12}+2r_{\ast2}+5-}} d\xi_{\ast2} d\xi_{\bullet \in \TT_\ast^\infty}.\]
        The fact that $|\dd(\ast2, \ast12)\Psi (\TT)| \gtrsim |\xi_{\ast11}| \gtrsim |\xi_{\ast2}|$ allows us to change variables once more:
        \[ I \lesssim \sup_{\xi_{\ast 11}, \xi} \int_{|\Psi(\TT)-\alpha| <M} \bigg(\prod_{\bullet \in \TT^\infty_\ast  }   \frac{1}{\langle\xi_\bullet \rangle^{2r_\bullet+4} } \bigg) \frac{1}{\langle \xi_{\ast2} \rangle ^{2k+2r_{\ast12}+2r_{\ast2}+6-}} d\Psi(\TT) d\xi_{\bullet \in \TT_\ast^\infty} \lesssim (C\delta)^{j-2}M. \]
        
        \vspace{2mm}
        \noindent \underline{\textbf{Subcase B1B:} $|\xi| \gtrsim |\xi_{\ast11}|.$} 
        
        In this case, all frequencies are comparable and we have $j=3$, $\ast=1$, $R_{1} = U_{1}$, $R_{\emptyset} = V_{\emptyset}$,
        \[
        \Psi(\TT) = a\xi^2-\xi_{111}^2-\xi_{112}^2+ \xi_{12}^2-\xi_{2}^2,
        \]
        and 
        \[
        \M \sim |\xi|^{s-4k-4} \lesssim |\xi|^{0-}.
        \]
     We verify the hypotheses of Lemma \ref{lemma Schur's test with weight} with $\M_1=\M_2=\M$: first,
        \[
        \sup_{\xi,\xi_{112}, \xi_{12}} \int_{|\Psi(\TT)-\alpha| <M} \mathcal{M}_1 \Xi^{0+} \, d\xi_{2} \lesssim
        \sup_{\xi,\xi_{112}, \xi_{12}} \int_{|\Psi(\TT)-\alpha| <M} d\xi_{2} \lesssim M^{1/2},
        \]
        as in \eqref{equation application lema quadratic integral}. Furthermore, since we are in Subcase B1, 
        $|\dd(12,112)\Psi(\TT)| \gtrsim |\xi_{111}| \sim |\xi|$, allowing for a change of variables on the other side of the interpolation:
        \[
        \sup_{\xi_{2}, \xi_{111}} \int_{|\Psi(\TT)-\alpha| <M} \mathcal{M}_2 \Xi^{0+} \, d\xi_{12} \, d\xi
        \lesssim
        \sup_{\xi_{2}, \xi_{111}} \int_{|\Psi(\TT)-\alpha| <M} |\xi|^{0-} \, d\xi_{12} \, d\xi
        \]
        \[
        \lesssim
        \sup_{\xi_{2}, \xi_{111}} \int_{|\Psi(\TT)-\alpha| <M} \frac{1}{|\xi|^{1+}} \, d\Psi(\TT) \, d\xi
        \lesssim CM.
        \]

        \vspace{2mm}
        \noindent \underline{\textbf{Subcase B2:} $|\dd(\ast2,\diamond) \Psi (\TT)| \ll|\xi_{\ast11}|$ for every $\diamond \in \{\ast11,\ast12\}$.} 
        
        We claim that $c(\ast11,\ast12, \ast2)= (u,u,\ubar)$ via \eqref{equation tree phase} (which also holds for type II trees). Indeed, if this was not the case, then $\xi_{\ast11}\simeq-a\xi_{\ast12}$. However, the condition $(\xi_{*11},\xi_{*12}) \in U_{\ast1}$ implies $\xi_{\ast11} \simeq-\xi_{\ast12}$, which is incompatible with $a \neq 1$. 
        
        In particular, we have
        \begin{equation}\label{equation freq small derivative}
            \xi_{\ast11} \simeq -\xi_{\ast2} \simeq\xi_{\ast12} .   
        \end{equation}
        and therefore
        \[\xi_\ast = \xi_{\ast11}+\xi_{\ast12}+\xi_{\ast2} \simeq \xi_{\ast11}, \quad |\xi_{\sbf(\ast)}| \sim |\xi_\ast|\sim |\xi_{\ast11}|.\] 
        From this, \eqref{equation M II} simplifies to
        \[\M \sim \bigg(\prod_{\bullet \in \TT^\infty_\ast\setminus{\sbf(\ast)} }   \frac{1}{\langle\xi_\bullet \rangle^{r_\bullet+2} } \bigg) \frac{\langle\xi \rangle ^r}{|\xi_{\ast11} | ^{3k+r_{\sbf(\ast)}+4} }.\]

        \vspace{2mm}
        \noindent \underline{\textbf{Subcase B2A:} $|\xi| \ll|\xi_{\ast11}|$.}
        
        We check the assumptions of Lemma \ref{lemma Schur's test with weight}, taking $\M_1=\Xi^{0-}$ and $\M_2=\M^2\Xi^{0+}$: 

        \[\sup_{\xi_{\ast 11}, \xi_{\ast 12}} \int_{|\Psi(\TT)-\alpha| <M} \mathcal{M}^2\Xi^{0+}   d\xi d\xi_{\bullet \in\TT^\infty_\ast} \]

        \[\lesssim\sup_{\xi_{\ast 11}, \xi_{\ast 12}} \int_{|\Psi(\TT)-\alpha| <M}\bigg(\prod_{\bullet \in \TT^\infty_\ast \setminus{\sbf(\ast)} }   \frac{1}{\langle\xi_\bullet \rangle^{2r_\bullet+4} } \bigg) \frac{1}{|\xi_{\ast11} | ^{6k+2r_{\sbf(\ast)}+8-} }   d\xi d\xi_{\bullet \in \TT^\infty_\ast} \]
        
        \[\lesssim\sup_{\xi_{\ast 11}, \xi_{\ast 12}} \int_{|\Psi(\TT)-\alpha| <M}\bigg(\prod_{\bullet \in \TT^\infty_\ast \setminus{\sbf(\ast)} }   \frac{1}{\langle\xi_\bullet \rangle^{2r_\bullet+4} } \bigg) \frac{1}{|\xi_{\sbf(\ast)} | ^{6k+2r_{\sbf(\ast)}+9-} }   d\Psi(\TT) d\xi_{\bullet \in \TT^\infty_\ast} \lesssim C^{j-2}\delta^{j-3} M, \]
        where the change of variable is valid because $|\xi| \ll |\xi_{\ast2}|$. Regarding the other side of the interpolation, the bound follows by the same reasoning as in \eqref{equation application lema quadratic integral}.

        \vspace{2mm}
        \noindent \underline{\textbf{Subcase B2B:} $|\xi| \gtrsim |\xi_{\ast11}|$.}
        
        Note that $j=3$, $\M \sim |\xi|^{s-4k-4}$, and

        \[\Psi(\TT) = a\xi^2-\xi_{111}^2-\xi_{112}^2+ \xi_{12}^2-\xi_{2}^2.\]
The argument parallels Subcase B2A, unless $a\xi \simeq -\xi_{12} \simeq \xi_2$. Under this condition, \eqref{equation freq small derivative} imposes
        \[\xi_{111} \simeq \xi_{112} \simeq - \xi_{12} \simeq a\xi .\]
        It follows that
        \[\xi_1 = \xi_{111}+\xi_{112} +\xi_{12}  \simeq  a \xi.\]
        On the other hand, $\xi_1 = \xi-\xi_{2} \simeq (1-a)\xi$. This implies $a=1/2$, a contradiction. Thus, the proof proceeds just as in Subcase B2A.

        \vspace{3 mm}
        \noindent \textbf{Situation 2.} $j=2$:

        \vspace{1 mm}
        Here, $(\xi_{11},\xi_{12}) \in R_1$ guarantees $|\xi_{11}| \sim |\xi_{12}| \gtrsim|\xi_1|$. From \eqref{equation M II},
        \[\M \sim \frac{\langle\xi \rangle ^r}{|\xi_{11} | ^{k+r_{12}+2} \langle\xi_{2} \rangle ^{r_{2}}}.\]
        Additionally, the total phase reads
        
        \begin{align}\label{equation phase j=2}
            \Psi(\TT) = 
            \begin{cases}
                a\xi^2+\xi_{11}^2-a\xi_{12}^2- \xi_{2}^2, &\text{if }c(11,12, 2)= (\ubar,v,u),\\
                -\xi^2+\xi_{11}^2-a\xi_{12}^2+ a\xi_{2}^2,&\text{if }c(11,12, 2)= (\ubar,v,\vbar),\\
                \xi^2-\xi_{11}^2-\xi_{12}^2+ \xi_{2}^2,&\text{if }c(11,12, 2)= (u,u,\ubar).
            \end{cases}
        \end{align}

        \vspace{2mm}
        \noindent \underline{\textbf{Case A:}
        $|\xi| \sim |\xi_{11}|.$} 
        
        Under this assumption, $|\xi_{11}|\gtrsim|\xi_{2}|$ and 
        \[\M \sim \frac{1}{|\xi_{11} | ^{k+r_{12}-r+2} \langle\xi_{2} \rangle ^{r_{2}}}.\]

        Note that $k+r_{12}-r \in \{k,s\}$, as $r=s$ forces $r_{12} =s$. Hence, $\M \lesssim \Xi^{0-}$, since $k,s >-1$. We then choose $J = \{\emptyset,2\}$ and $\M_1= \M_2 = \M$ in Lemma \ref{lemma Schur's test with weight}, proceeding exactly as in \eqref{equation application lema quadratic integral}. 

        \vspace{2mm}
        \noindent \underline{\textbf{Case B:}
        $|\xi| \gg|\xi_{11}|.$}
        
        Since $|\xi_{11}| \gtrsim |\xi_1|$, we have $\xi \simeq \xi_2$. The condition $r\leq 0$ then implies
        \[\M \lesssim \frac{1}{|\xi_{11} | ^{k+r_{12}+2} \langle\xi_{2} \rangle ^{r_{2}}}\lesssim \Xi^{1-}\]
        and we may apply Lemma \ref{leminha nls} with $J=\{\emptyset,11\}$.

        \vspace{2mm}
        \noindent \underline{\textbf{Case C:}
        $|\xi| \ll |\xi_{11}|.$}
This implies once again that $\mathcal{M}\lesssim \Xi^{1-}$.

        \vspace{2mm}
        \noindent \underline{\textbf{Subcase C1:}
        $|\xi_2| \ll |\xi_{11}|.$}
        
        We appeal to Lemma \ref{leminha nls} once more, setting $J=\{\emptyset,11\}$.

        \vspace{2mm}
        \noindent \underline{ \textbf{Subcase C2:}
        $|\xi_2| \gtrsim|\xi_{11}|.$ }
        
        Given $|\xi_{11}| \gg |\xi|$, it holds that $\xi_2 \simeq -\xi_1$, forcing $|\xi_{11}| \sim |\xi_{1}|$.         
        Assume for the sake of contradiction that $|\xi_{11}+\xi_2| \ll |\xi_2|$ and $|\xi_{12}+\xi_2| \ll |\xi_2|$. This would impose $\xi_{11} \simeq \xi_{12} \simeq -\xi_2$ and  $\xi_{1} \simeq -2\xi_{2}$, contradicting $\xi_2 \simeq -\xi_1$. Without loss of generality, we may thus assume $|\xi_{11}+\xi_2| \gtrsim |\xi_2|$. We conclude with the application of Lemma \ref{leminha nls}  with $J =\{11,2\}$.   

        \vspace{3 mm}
        \noindent\textbf{Type III.} In this case, the set $\pb(\TT^{0,\ff})$ (i.e., the set of the parents of the final parents)  comprises a single element, which we denote by $\ast$. There exist two possible expressions for the end of the total phase (up to conjugation):

        \begin{align*}\label{equation tree phase}
            \Psi(\TT) = 
            \begin{cases}
                \cdots-\xi_{\ast11}^2+a\xi_{\ast12}^2- \xi_{*21}^2- \xi_{*22}^2,\\
                \cdots-\xi_{\ast11}^2+a\xi_{\ast12}^2- \xi_{*21}^2+a \xi_{*22}^2.
            \end{cases}
        \end{align*}

        In addition,         

        \[\M = \bigg(\prod_{\bullet \in \TT^0 \setminus\{\ast\}}   |K_\bullet| \bigg)\bigg(\prod_{\bullet \in \Ta}   \frac{1}{\langle\xi_\bullet \rangle^{r_\bullet} } \bigg) \frac{\langle\xi \rangle ^r}{\langle\xi_{\ast11} \rangle ^{k} \langle\xi_{\ast12} \rangle ^{s}\langle\xi_{\ast21} \rangle ^{k}\langle\xi_{\ast22} \rangle ^{r_{*22}}},\]
        where $\TT^\infty_\ast \coloneqq  \TT^\infty \setminus \{*11,*12, *21,*22\}$. The condition $(\xi_{\bullet1},\xi_{\bullet2}) \in R_\bullet$ for all $\bullet \in \TT^0 \setminus\{\ast\}$ ensures $|K_\bullet| \sim |\Psi(\bullet)| \sim|\xi_{\bullet1}|^{-2}$ (consult Table \ref{table nls problematic regions a<1/2}). Furthermore, the restrictions $(\xi_{*11},\xi_{*12}) \in U_{\ast1}$ and  $(\xi_{*21},\xi_{*22}) \in R_{\ast2}$ force $\xi_{*11} \simeq -\xi_{*12}$ and $|\xi_{*21}| \sim |\xi_{*22}|$. This gives 
        
        \[\M = \bigg(\prod_{\bullet \in \Ta}   \frac{1}{\langle\xi_\bullet \rangle^{r_\bullet+2} } \bigg) \frac{\langle\xi \rangle ^r}{|\xi_{\ast11} | ^{k+s+2}|\xi_{\ast21}|  ^{k+r_{*22}+2}} \lesssim \bigg(\prod_{\bullet \in \Ta}   \frac{1}{\langle\xi_\bullet \rangle^{r_\bullet+2} } \bigg) \Xi^{0-}.\]

        \vspace{2mm}
        \noindent \underline{\textbf{Case A:}
        $|\xi_{\ast21}| \gg |\xi_{*11}|.$}
        
        This configuration entails $|\xi_{\ast22}| \gg |\xi_{*12}|$. We now check the conditions of Lemma \ref{lemma Schur's test with weight}, setting $\M_1=\Xi^{0-}$ and $\M_2=\M^2\Xi^{0+}$:
        
         \[\sup_{\xi_{\ast 11}, \xi_{\ast 21}} \int_{|\Psi(\TT)-\alpha| <M} \mathcal{M}^2\Xi^{0+}   d\xi_{\ast22}d\xi d\xi_{\bullet \in \Ta} \]

        \[\lesssim\sup_{\xi_{\ast 11}, \xi_{\ast 21}} \int_{|\Psi(\TT)-\alpha| <M}\bigg(\prod_{\bullet \in \Ta}   \frac{1}{\langle\xi_\bullet \rangle^{2r_\bullet+4} } \bigg)\frac{1}{|\xi_{\ast21}|^{1+}}d\Psi(\TT)    d\xi d\xi_{\bullet \in \Ta} \]
        
        \[\lesssim\sup_{\xi_{\ast 11}, \xi_{\ast 21}} \int_{|\Psi(\TT)-\alpha| <M}\bigg(\prod_{\bullet \in \Ta }   \frac{1}{\langle\xi_\bullet \rangle^{2r_\bullet+4} } \bigg)\frac{1}{\langle\xi\rangle^{1+}}d\Psi(\TT)    d\xi d\xi_{\bullet \in \Ta} \lesssim C^{j-2}\delta^{j-3} M. \]
        For the other side of the interpolation, the bound follows as in \eqref{equation application lema quadratic integral}.

        \vspace{2mm}
        \noindent \underline{\textbf{Case B:}
        $|\xi_{\ast21}| \lesssim |\xi_{*11}|.$} 
        
        We proceed analogously to Case A, taking $J=\{*21,*22\}$ in Lemma \ref{lemma Schur's test with weight}. Specifically, for fixed $\xi_{*21}$ and $\xi_{*22}$, we change variable to the total phase. Indeed, $(\xi_{*11},\xi_{*12}) \in U_{*1}$ imposes $\xi_{*12} \simeq -\xi_{*11}$, yielding
        \[|\dd(*11,*12) \Psi(\TT)| \sim |\xi_{*11}+a\xi_{*12}|\sim |a-1||\xi_{*12}|.\]
        Concerning the other side of the interpolation, it suffices to proceed as in \eqref{equation application lema quadratic integral}. 
    \end{proof}

\subsection{Local well-posedness over $S_{\text{low}}$}
A direct consequence of the  multilinear estimates of Proposition \ref{prop:bourgL2} is the local well-posedness of \eqref{eq:gaugedsystem}, where we use the free parameter $\delta$ to ensure the absolute summability of the nonlinear series in \eqref{eq:gaugedsystem}. To that end, we hereby fix $R>1$ and take $0<\delta\ll 1$ such that
\begin{equation}\label{eq:size_delta}
\delta^{\frac12} + \delta^{s+k+2} + \delta^{s+\frac32} + \delta^{2k+2} + \delta^{2k-s+\frac32} \ll \frac{1}{R}.
\end{equation}
\begin{proposition}[Local well-posedness for the gauged system]\label{prop:lwp_gnls}
	Fix $(k,s)\in \A^2_a$. Given $w_0\in H^k(\R)$ and $z_0\in H^s(\R)$ with $\|w_0\|_{H^k}+\|z_0\|_{H^s}<R$, there exist $T=T_{\delta,R}>0$ and a unique
	$$
	(w,z)\in X^{k,\frac12 +}(0,T)\times Y^{s,\frac12 +}(0,T)
	$$
	solution of \eqref{eq:gaugedsystem} over $(0,T)$ with initial data $(w_0,z_0)$.
\end{proposition}

\begin{proof}
This is a standard fixed-point argument: see, for example, \cite{CCR, CCR2, linaresponce, tao_book}.
\end{proof}

\begin{remark}
It is easy to check that the multilinear estimates hold for $(k,s)=(k'+m, s'+m)$, for $(k',s')\in \A^2_a$ and $m>0$. In particular, we have local well-posedness for the gauged equation in $H^{k}(\R)\times H^s(\R)$ over this extended region of parameters.
\end{remark}

Now that we have shown the well-posedness for the gauged equation, it is now time to move back to \eqref{2nls}. Recall the formal definition of the gauge transform via its
 inverse:
\begin{align}
\Gc^{-1}[f,g]&=\F_{\xi}^{-1}\left(\widehat{f}+\int_{\xi=\xi_1+\xi_2} \frac{\ind_U}{i\Psi^u}\F_x\overline{{f}}(\xi_1)\F_x{g}(\xi_2)d\xi_1,\ g+\int_{\xi=\xi_1+\xi_2} \frac{\ind_V}{i\Psi^v}\F_x{f}(\xi_1)\F_x{f}(\xi_2)d\xi_1 \right)\\&=: (f + \D^u[f,g],g + \D^v[f,f]).
\end{align}

\begin{lemma}[Properties of the gauge transform]\label{lem:gauge} Fix $k,s\in \A^2_a$, $m\ge 0$, $R\gg 1$ and $\delta>0$  satisfying \eqref{eq:size_delta}. Consider the set
$$
B_{R}=\left\{(f,g)\in H^{k+m}(\R)\times H^{s+m}(\R): \|f\|_{H^k}+\|g\|_{H^s}< R \right\}.
$$
Then there exists $\varepsilon>0$ such that $\Gc^{-1}: B_R\mapsto B_{(1+\varepsilon)R}$ continuously, with continuous inverse $\Gc: B_{(1-\epsilon)R}\mapsto B_R$.
\end{lemma}

\begin{proof}
The proof follows as in \cite[Lemma 4.3]{CCR2}, once we show the bilinear estimates
$$
\|\D^u[f,g]\|_{H^k}\lesssim \frac{\varepsilon}{R} \|f\|_{H^k}\|g\|_{H^s}, \quad \|\D^v[f_1,f_2]\|_{H^s}\lesssim \frac{\varepsilon}{R} \|f_1\|_{H^k}\|f_2\|_{H^k}.
$$
We begin with the first estimate. By duality, we need to show that
$$
\left|\int_{\xi=\xi_1+\xi_2} \frac{\jap{\xi}^k\ind_U}{|\Psi^u|\jap{\xi_1}^k\jap{\xi_2}^s}h_1(\xi_1)h_2(\xi_2)h_0(\xi)d\xi_1d\xi\right|\lesssim \frac{\varepsilon}{R}\prod_{j=0}^2 \|h_j\|_{L^2}.
$$
By Cauchy-Schwarz, this reduces to
$$
\sup_{\xi_1} \left(\int \frac{\jap{\xi}^{2k}\ind_U}{|\Psi^u|^2\jap{\xi_1}^{2k}\jap{\xi_2}^{2s}}d\xi\right)^\frac12 <\frac{\varepsilon}{R}.
$$
Observe that, over $U$, we have 
\begin{equation}\label{eq:gaugeproof}
|\xi_1|\ge 1/\delta,\quad |\xi_1|\sim |\xi_2|\gtrsim |\xi|,\quad |\Psi^u|\sim |\xi_1|^2.
\end{equation}
 Then
$$
\sup_{\xi_1} \int \frac{\jap{\xi}^{2k}\ind_U}{|\Psi^u|^2\jap{\xi_1}^{2k}\jap{\xi_2}^{2s}}d\xi \lesssim \sup_{\xi_1} \int_{|\xi_1|\ge 1/\delta}\frac{\jap{\xi}^{2k}}{\jap{\xi_1}^{2s+2k+4}}d\xi \lesssim \begin{cases}\delta^{2s+2k+4},& k<-\frac12 \\ \delta^{2s+3} & k>-\frac12\end{cases}\lesssim \frac{\epsilon^2}{R^2}
$$
and therefore the estimate holds for $(k,s)\in S_{\text{low}}$.

For the second estimate, an analogous procedure reduces the estimate to 
$$
\sup_{\xi_1} \left(\int \frac{\jap{\xi}^{2s}\ind_V}{|\Psi^v|^2\jap{\xi_1}^{2k}\jap{\xi_2}^{2k}}d\xi\right)^\frac12 <\frac{\varepsilon}{R}.
$$
Since,  over $V$, \eqref{eq:gaugeproof} holds,
$$
\sup_{\xi_1} \int \frac{\jap{\xi}^{2s}\ind_V}{|\Psi^v|^2\jap{\xi_1}^{2k}\jap{\xi_2}^{2k}}d\xi \lesssim \begin{cases}\delta^{4k+4},& s<-\frac12 \\ \delta^{4k-2s+3} & s>-\frac12\end{cases}
$$
and we conclude as in the first estimate.
\end{proof}

\begin{proposition}\label{prop:equiv}
Fix $(k,s)\in \A^2_a$, $m\ge 3$, $R\gg 1$ and $\delta\ll R^{-2}$. Let $(u_0,v_0)\in H^{k+m}(\R)\times H^{s+m}(\R)$ be such that
$$
\|u_0\|_{H^k}+\|v_0\|_{H^s}< R.
$$
Let $(u,v)$ be the solution to \eqref{2nls} constructed in Proposition \ref{proposition nls direct LWP}, over the maximal interval of existence $T>0$, and $(w,z)\in X^{k+m,b}_{T'}\times Y^{s+m,b}_{T'}$ the solution to \eqref{eq:gaugedsystem} with initial that $(w_0,z_0)=\Gc[u_0,v_0]$ given by Proposition \ref{prop:lwp_gnls}. Then $T\ge T'$ and 
\begin{equation}
(w(t), z(t)) = \Gc[u(t), v(t)]\quad \text{in }C([0,T']; H^k(\R)\times H^s(\R)).
\end{equation}
\end{proposition}

\begin{proof}[Sketch of the proof]
The proof follows \textit{exactly} the same steps as \cite[Proposition 4.4]{CCR2}, we simply give a brief overview.

\textit{Step 1. Truncated dynamics.} For a fixed $n\in\mathbb{N}$, truncate the nonlinearities at frequency $n$:
\begin{equation}\label{2nls_n}\tag{NLS$^2_n$}
	\begin{cases}
		iu_t + u_{xx} = \PP_n\overline{u}v\\
		iv_t + av_{xx} - \lambda v= \PP_nu^2
	\end{cases},
\end{equation}
where $\widehat{\PP_nf}=\ind_{[-n,n]}\widehat{f}$. The introduction of this frequency cut-off simply changes the definition of the multiplier $K$,
$$
K_{\star,n}=-\frac{\ind_{[-n,n]}}{\Phi(\star)}.
$$
In particular, one may perform the infinite normal form reduction and define the gauged variables $(w_n,z_n)=\Gc_n[u_n,v_n]$ rigorously, which solve 
\begin{equation}\label{eq:gaugedsystem_n}\tag{$\Gc$-NLS$^2_n$}
		\begin{cases}
		iw_t + w_{xx} = \sum_{j\ge 1}\sum_{\TT\in \Tr^u_j} \sum_{\ell=1}^3 \Ncal_{\ell,n}(\TT,w,z)\\
		
		iz_t + az_{xx} -\lambda z= \sum_{j\ge 1}\sum_{\TT\in \Tr^v_j} \sum_{\ell=1}^3 \Ncal_{\ell,n}(\TT,w,z)
	\end{cases}
\end{equation}

\textit{Step 2. Existence and uniqueness for the truncated gauged system.} The multilinear estimates of Proposition \ref{prop:bourgL2} still hold for \eqref{eq:gaugedsystem_n}, as the introduction of the truncation is completely harmless. As such, the analogue of Proposition \ref{prop:lwp_gnls}  holds, with the same local time of existence $T'$ as for \eqref{eq:gaugedsystem}. Moreover, due to the frequency cut-off, one can actually show the unconditional uniqueness for \eqref{eq:gaugedsystem_n}, that is, in $C([0,T']; H^k(\R)\times H^s(\R))$.

\textit{Step 3. Equivalence for the truncated system.} By Step 2,
$$
(w_n,z_n)=\Gc_n[u_n,v_n]
$$
corresponds exactly to the unique solution of \eqref{eq:gaugedsystem_n} with initial data $(w_{0,n},z_{0,n})=\Gc_n[u_0,v_0]$. By the blow-up alternative for $(u,v)\in H^{k+m}(\R)\times H^{s+m}(\R)$ and the local boundedness of the truncated gauge transform (which holds exactly as in Lemma \ref{lem:gauge}), this implies that $T\ge T'$.

\textit{Step 4. Passage to the limit in $n$.} Having shown the equivalence for the truncated problems, one now simply has to pass to the limit on each side independently and prove that
$$
(w,z)=\lim (w_n, z_n) = \lim \Gc_n[u_n,v_n] = \Gc[u,v]
$$
over $C([0,T];H^{k+m-1}(\R)\times H^{s+m-1}(\R))$. This is possible for a couple of reasons: first, at high regularity $(k+m,s+m)$, all multilinear estimates hold, allowing for uniform-in-time bounds on $(w_n,z_n)$ and $(u_n,v_n)$. Second, by proving convergence at the regularity level $(k+m-1,s+m-1)$, we are able to gain for free some decay on the difference between a nonlinear term and its truncated version:
$$
\left\|\text{nonlinear term} - \mathbbm{1}_{[-n,n]}\text{nonlinear term}\right\|_{X^{s+m-1, b}}\lesssim \frac{1}{n}\|\text{nonlinear term}\|_{X^{s+m, b}} \to 0.
$$
These arguments are enough to conclude that, at high regularity, $(w,z)=\Gc[u,v]$, thus finishing the proof.
\end{proof}

\begin{theorem}[Local well-posedness in $\A_a^2$]
\label{thm:lwpA2} For $(k,s)\in \A_a^2$, \eqref{2nls} is (analytically) well-posed over $H^k(\R)\times H^s(\R)$ in the following sense. Given $(u_0,v_0)\in H^k(\R)\times H^s(\R)$, there exists a time $T(\|u_0\|_{H^k}+\|v_0\|_{H^s})>0$ and a unique $(u,v)\in C([0,T]; H^k(\R)\times H^s(\R))$ such that, for any sequence $(u_{0,n},v_{0,n})\in \mathcal{S}(\R)\times \mathcal{S}(\R)$ with $(u_{0,n},v_{0,n})\to (u_0,v_0)$ in $H^k(\R)\times H^s(\R)$, the corresponding solutions $(u_n,v_n)$ of \eqref{2nls} (built in Proposition \ref{proposition nls direct LWP}) are defined over $[0,T]$ and $(u_n,v_n)\to (u,v)$ in $C([0,T]; H^k(\R)\times H^s(\R))$.
\end{theorem}
\begin{proof}
By Proposition \ref{prop:equiv}, at high regularity, the \eqref{2nls} flow is conjugate to the \eqref{eq:gaugedsystem} flow via the gauge transform:
$$
\eqref{2nls}\text{-flow} = \Gc^{-1}\circ \eqref{eq:gaugedsystem}\text{-flow}\circ \Gc.
$$
By Proposition \ref{prop:lwp_gnls} and Lemma \ref{lem:gauge}, the r.h.s. admits a unique continuous extension to $H^k(\R)\times H^s(\R)$ (depending analytically on the initial data), which gives the claimed well-posedness for \eqref{2nls}
\end{proof}

\section{Ill-posedness}\label{section nls ill-posedness}

    In this section, we establish the sharpness (up to the endpoints) of our results by proving Theorem \ref{theorem intro nls ill-posedness}. The underlying heuristic is that the integrated-by-parts equations for strong solutions (see \eqref{equation nls IBP profile u} and \eqref{equation nls IBP profile v}) contain boundary and integral terms in addition to the initial data. An obstruction arising within a boundary term or an integral term with a small phase typically indicates a genuine obstruction to the flow. Our counterexamples are designed to exploit these specific features. To prove the failure of $C^2$ (or $C^3$) regularity, we employ the standard arguments from \cite{BejenaruTao,bou_ill_kdv, Tzvetkov_ill}.
    
    Throughout the following proofs, we use the notation
    \[ \widehat {f} (\xi) \coloneqq \F_xf (\xi) \quad \text{and} \quad \widehat {f}^\ast(\xi) \coloneqq \overline{\F_xf(-\xi)}. \]
    
    \begin{lemma}\label{lemmma ill-posedness s>=-1/2 a>1/2}
        Let $a \in (1/2,\infty)\setminus\{1\}$. If the flow map of the system \eqref{2nls} is $C^2$ at the origin, then 
        \begin{enumerate}
            \item $s \geq -1/2$,
            \item $s \leq 2k+1/2$.
        \end{enumerate}
    \end{lemma}
    
    \begin{proof} 
    \textit{Step 1.} $s \geq -1/2$.
        
        From \eqref{equation factorization phi^u a >=1/2}, the resonance function is given by
        \begin{equation}\label{equation nls phase}
            \Phi^u = 2(\xi_1 + \mu_a\xi_2)(\xi_1 + (1-\mu_a)\xi_2) - \lambda.
        \end{equation}
        For $N \gg 1$, define the test functions
        \begin{equation}\label{equation test functions}
            \widehat{u}_0^\ast = \indicatrix_{\left[-\mu_aN, -\mu_aN+ \frac{1}{N}\right]}, \hspace{2mm} \widehat{v}_0 = \indicatrix_{\left[N,N+\frac{2}{N}\right]}.
        \end{equation}
        Considering initial data $(\epsilon u_0, \epsilon v_0)$, we define
        \begin{equation}\label{equation I}
            I[u_0,v_0] \coloneqq \frac{\partial^2 u}{\partial \epsilon^2} \bigg|_{\epsilon=0} = \int_0^t e^{i(t-t')\partial_x^2} (\overline{(e^{it' \partial_x^2}u_0)}e^{it'(a\partial_x^2-\lambda)}v_0) \,dt',
        \end{equation}
        which, in the frequency domain, satisfies
        \begin{equation}\label{equation I^}
            \widehat{I} = e^{-it\xi^2}\int_{\xi = \xi_1+ \xi_2} \int_0^t e^{it'\Phi^u} \widehat{u}^*_0(\xi_1)\widehat{v}_0(\xi_2) \,dt' \,d\xi_1.
        \end{equation}
        By \eqref{equation nls phase} and \eqref{equation test functions}, we have $|\Phi^u| \lesssim 1$. For $t > 0$ sufficiently small such that $|t\Phi^u| \ll 1$, we obtain the lower bound
        \begin{equation}\label{inequality norm of I}
            \|I\|_{H^k}^2 \gtrsim \int \langle \xi \rangle^{2k} \left(t\int\widehat{u}^\ast_0(\xi_1)\widehat{v}_0(\xi_2)d\xi_1\right)^2d\xi.
        \end{equation}
        Since $\widehat{u}^\ast_0$ and $\widehat{v}_0$ are non-negative and $\mu_a \neq 1$, it follows that
        \[\|I\|_{H^k}^2 \gtrsim \int^{(1-\mu_a)N+2/N}_{(1-\mu_a)N+1/N} \langle \xi \rangle^{2k}\left(\int_{-\mu_aN}^{-\mu_aN+1/N}\widehat{v}_0(\xi_2)d\xi_1\right)^2d\xi \]
        \[\gtrsim N^{2k}\int^{(1-\mu_a)N+2/N}_{(1-\mu_a)N+1/N} \left(\int_{-\mu_aN}^{-\mu_aN+1/N}d\xi_1\right)^2d\xi \gtrsim N^{2k-3}. \]
        Conversely, $C^2$-regularity of the flow at the origin requires $\|I\|_{H^k} \lesssim \|u_0\|_{H^k} \|v_0\|_{H^s} \lesssim N^{k+s-1}$. This yields $s \geq -1/2$.

\medskip
        
      \noindent  \textit{Step 2.} $s \leq 2k+1/2$.

        From \eqref{equation nls relation phi^v and phi^u} and \eqref{equation factorization phi^u a >=1/2}, we have
        \[\Phi^v = -2(\xi_1 - \mu_a\xi)(\xi_1 - (1-\mu_a)\xi) + \lambda,\]
        where $\mu_a \not \in \{1,1/2\}$. For $N \gg 1$, let $\widehat{v}_0= 0$ and
        \[\widehat{u}_0 = \indicatrix_{\left[\mu_aN, \mu_aN+ \frac{1}{N}\right]}+\indicatrix_{\left[(1-\mu_a)N -\frac{1}{N}, (1-\mu_a)N+ \frac{1}{N}\right]}.\]
        Note that 
        \[\xi_1 \in \left[\mu_aN,\mu_aN+\frac{1}{N}\right], \hspace{2mm} \xi \in \left[ N,N+\frac{1}{N}\right]\]
        implies that
        \[ \xi_2 = \xi-\xi_1 \in \left[(1-\mu_a)N-\frac{1}{N},(1-\mu_a)N+\frac{1}{N}\right].\]
        Defining
        \[I[u_0] =  \frac{\partial^2 v}{\partial \epsilon^2} \bigg|_{\epsilon=0} =  \int_0^t  e^{i(t-t')(a\partial_x^2-\lambda)} (e^{it' \partial_x^2}u_0)^2 \,dt',\]
        the $C^2$-regularity implies $\|I\|_{H^s} \lesssim \|u_0\|^2_{H^k}$. The argument then proceeds as in Case 1.
    \end{proof}
    
    \begin{lemma}
        Let $a = 1/2$. If the flow map of the system \eqref{2nls} is $C^2$ at the origin, then 
        \begin{enumerate}
            \item $s \geq 0$,
            \item $s \leq 2k$.
        \end{enumerate}
    \end{lemma}
    
    \begin{proof} \textit{Step 1.}
 $s \geq 0$.

        By \eqref{equation factorization phi^u a >=1/2}, 
        \[\Phi^u = 2\left(\xi_1 + \frac{\xi_2}{2}\right)^2-\lambda.\] This phase is bounded for $N \gg 1$ by choosing
        \[ \widehat{u}_0^*(\xi_1) = \indicatrix_{[-N,-N+1]}(\xi_1), \hspace{2mm} \widehat{v}_0 (\xi_2)= \indicatrix_{[2N-1,2N +1]} (\xi_2). \]
        The result follows by the same reasoning as Step 1 of Lemma \ref{lemmma ill-posedness s>=-1/2 a>1/2}, noting that
        \[ \xi_1 \in [-N,-N +1], \hspace{2mm} \xi \in [N,N+1] \implies \xi_2 = \xi-\xi_1 \in [2N-1,2N+1], \]
        which allows us to restrict the integration in \eqref{inequality norm of I} to these sets.

\medskip \noindent\textit{Step 2.} $s \leq 2k$.

        From \eqref{equation nls relation phi^v and phi^u} and \eqref{equation factorization phi^u a >=1/2}, we have
        \[\Phi^v = -2\left(\xi_1 - \frac{\xi}{2}\right)^2 + \lambda.\]
        For $N \gg 1$, set $\widehat{v}_0= 0$ and 
        $$\widehat{u}_0 = \indicatrix_{\left[N-1, N+1\right]}.$$     
        Since 
        \[\xi_1 \in \left[N,N+1\right], \hspace{2mm} \xi \in \left[ 2N,2N+1\right] \implies \xi_2 = \xi-\xi_1 \in \left[N-1,N+1\right],\]
        we use
        $$I[u_0]  =  \frac{\partial^2 v}{\partial \epsilon^2} \bigg|_{\epsilon=0} =  \int_0^t  e^{i(t-t')(a\partial_x^2-\lambda)} (e^{it' \partial_x^2}u_0)^2 \,dt'.$$
        The $C^2$-regularity implies $\|I\|_{H^s} \lesssim \|u_0\|^2_{H^k}$, and the conclusion follows analogously to Case 1 of Lemma \ref{lemmma ill-posedness s>=-1/2 a>1/2}.
    \end{proof}

    The next proposition will be used to prove that $s\leq k+1/2$ is a necessary condition for the flow of \eqref{2nls} to be analytic (see Part 2 of Lemma \ref{lemma s<= k+1/2}).
    \begin{proposition}\label{proposition polarization}
        Let $J: V \times V \rightarrow W$ be a symmetric bilinear form, where $V$ and $W$ are normed vector spaces. Suppose that
        \[\|J[f,f] \|_Y \lesssim \|f \|_X^2.\] 
        Then,
        \begin{equation}\label{bilinear estimate}
            \|J[f,g] \|_Y \lesssim \|f \|_X \|g \|_X.
        \end{equation} 
    \end{proposition}
    \begin{proof}
        Observe that
        \[J[f,g] = \frac{1}{4}\bigg( J[f+g,f+g]-J[f-g,f-g] \bigg).\]

        Let $\lambda \in \R \setminus\{0\}$. Consequently, 
        \[\|J[f,g]   \|_Y =  \bigg{\|}J\bigg[\lambda f,\frac{g}{\lambda} \bigg]   \bigg{\|}_Y \lesssim \bigg\|\lambda f+ \frac{g}{\lambda} \bigg\|_X^2 +\bigg\|\lambda f- \frac{g}{\lambda} \bigg\|_X^2  \lesssim \bigg(\lambda \|f\|_X+ \frac{\|g\|_X}{\lambda}\bigg)^2 \] 
        \[\implies \|J[f,g] \|_Y \lesssim \lambda^2 \|f\|^2_X+ 2\|f\|_X \|g\|_X + \frac{\|g\|^2_X}{\lambda^2}.  \]

        If $\|f \|_X =0$ or $\|g \|_X =0$, then \eqref{bilinear estimate} holds. Otherwise, take $\lambda = \sqrt{\|g\|_X/\|f\|_X}$ and we obtain \eqref{bilinear estimate}.
    \end{proof}
    
    \begin{lemma}\label{lemma s<= k+1/2}
        Let $a = 1$. Suppose the flow of the system \eqref{2nls} is $C^2$ at the origin. Then,
        \begin{enumerate}
            \item $s \geq |k|-1/2,$
            \item $s \leq k+1/2.$
        \end{enumerate}
    \end{lemma}
    
    \begin{proof} \textit{Step 1.} $s \geq |k|-1/2$.
        
        By \eqref{equation factorization phi^u a >=1/2}, $ \Phi^u = 2\xi \xi_1-\lambda$. To show  $s\geq k-1/2$, note that $|\Phi^u|\lesssim 1$  for 
        \[\widehat{u}_0^*(\xi_1) =\indicatrix_{\left[0,\frac{1}{N}\right]}(\xi_1), \hspace{2mm} \widehat{v}_0 (\xi_2)= \indicatrix_{\left[N-\frac{1}{N},N +\frac{1}{N}\right]} (\xi_2),  \]
        where $N \gg 1$. The rest of the argument follows as in Step 1 of Lemma \ref{lemmma ill-posedness s>=-1/2 a>1/2}, because 
        $$\xi_1 \in \left[0,\frac{1}{N}\right], \hspace{2mm} \xi \in \left[ N,N+\frac{1}{N}\right] \implies \xi_2 = \xi-\xi_1 \in \left[N-\frac{1}{N},N+\frac{1}{N}\right]$$
and the integration in \eqref{inequality norm of I} can be restricted to these intervals. To show $s\geq -k-1/2$, proceed similarly by taking
        \[\widehat{u}_0^*(\xi_1) =\indicatrix_{\left[N,N+\frac{1}{N}\right]}(\xi_1), \hspace{2mm} \widehat{v}_0 (\xi_2)= \indicatrix_{\left[-N-\frac{1}{N},-N+\frac{1}{N}\right]} (\xi_2)  \]
        and observing that 
        \[\xi_1 \in \left[N,N+\frac{1}{N}\right], \hspace{2mm} \xi \in \left[ 0,\frac{1}{N}\right] \implies \xi_2 = \xi-\xi_1 \in \left[-N-\frac{1}{N},-N+\frac{1}{N}\right].\]

\medskip \noindent\textit{Step 2.} $s \leq k+1/2$.

        We define
        $$I[u_0]  :=  \frac{\partial^2 v}{\partial \epsilon^2} \bigg|_{\epsilon=0} =  \int_0^t  e^{i(t-t')(a\partial_x^2-\lambda)} (e^{it' \partial_x^2}u_0)^2 \,dt'.$$
        Hence, $\|I[u_0]\|_{H^s} \lesssim \|u_0\|^2_{H^k}$. Let
        \[J[f,g] := \int_0^t  e^{i(t-t')(a\partial_x^2-\lambda)} (e^{it' \partial_x^2}f)(e^{it' \partial_x^2}g) \,dt',\]
        so that $\|J[f,f]\|_{H^s} \lesssim \|f\|^2_{H^k}$. Consequently, by Proposition \ref{proposition polarization}, we have
        \begin{equation}\label{estimate J}
            \|J[f,g] \|_{H^s} \lesssim \|f \|_{H^k} \|g \|_{H^k}.
        \end{equation}

        From \eqref{equation nls relation phi^v and phi^u} and \eqref{equation factorization phi^u a >=1/2}, we have $\Phi^v = 2\xi_1\xi_2 + \lambda$.
        For $N \gg 1$, let
        \[\hat{f} = \indicatrix_{\left[0, \frac{1}{N}\right]}, \quad \hat{g} = \indicatrix_{\left[N- \frac{1}{N}, N+ \frac{1}{N}\right]}.\]
        Hence, $|\Phi^v|\lesssim1$. Moreover,
        \[\xi_1 \in \left[0,\frac{1}{N}\right], \hspace{2mm} \xi \in \left[ N,N+\frac{1}{N}\right] \implies \xi_2 = \xi-\xi_1 \in \left[N-\frac{1}{N},N+\frac{1}{N}\right].\]
        The conclusion then follows from \eqref{estimate J}, by arguing as in Step 1 of Lemma \ref{lemmma ill-posedness s>=-1/2 a>1/2}.

    \end{proof}
    
    \begin{lemma}
        Let $a \in \R \setminus \{0,1\}$. If the flow of the system \eqref{2nls} is $C^2$ at the origin, then 
        \begin{enumerate}
            \item $s \geq k-2$,
            \item $s \leq k+2$.
        \end{enumerate}
    \end{lemma}
    
    \begin{proof} \textit{Step 1.} $s \geq k-2$.

        For $N \gg 1$, define the initial data in the frequency domain by
        \begin{equation}
            \widehat{u}_0^* = \indicatrix_{[1,3]}, \quad \widehat{v}_0 = \indicatrix_{[N,N+1]}.
        \end{equation}
        Taking $(\epsilon u_0, \epsilon v_0)$ as initial data and $I$ as in \eqref{equation I}, we have from \eqref{equation I^}
        $$\widehat{I} = e^{-it\xi^2}\int_{\xi =\xi_1+ \xi_2}  \frac{e^{it\Phi^u}-1}{i\Phi^u} \widehat{u}_0^*(\xi_1)\widehat{v}_0(\xi_2) \, d\xi_2.$$
        Our choice of data implies $|\Phi^u| = | \xi^2+ \xi_1^2 -a \xi_2^2-\lambda| \sim N^2$. For a small constant $c > 0$, set $t = cN^{-2}$. The mean value theorem then yields
        \[\left| \real( e^{it\Phi^u}-1) \right| \sim |\sin (t\Phi^u)| \gtrsim  |t\Phi^u | \sim 1 \implies \real \left( \frac{e^{it\Phi^u}-1}{i\Phi^u} \right) \gtrsim N^{-2}. \]
        Since $\widehat{u}_0^*$ and $\widehat{v}_0$ are non-negative, we obtain
        \[\|I\|_{H^k}^2 \gtrsim N^{-4} \int^{N+3}_{N+2} \langle \xi \rangle^{2k}\left(\int_{N}^{N+1}\widehat{v}_0(\xi_2)d\xi_2\right)^2d\xi \gtrsim N^{2k-4}. \]
        In addition, $C^2$-regularity at the origin implies $\|I\|_{H^k} \lesssim \|u_0\|_{H^k}\|v_0\|_{H^s} \lesssim N^s$. Thus, $s \geq k-2$.

\medskip \noindent \textit{Step 2.} $s \leq k+2$.

        Suppose, for the sake of contradiction, that there exists $\rho \in \R$ such that
        \begin{equation}\label{equation nls contradiction hyotheses}
            k+\frac{1}{2} < \rho < s-2+ \frac{1}{2}.
        \end{equation}
        
        For $N \gg 1$, set $\widehat{v}_0 = 0$ and
        $$\widehat{u}_0 = \frac{1}{\langle \xi \rangle^{\rho}}(\indicatrix_{[-(1-d)N,(1-d)N]}+ \indicatrix_{[dN,N]}), $$
        where $d \in(0,1)$ is a suitable constant. Note that $\|u_0\|_{H^k} \lesssim 1$.
        With initial data $(\epsilon u_0, 0)$, let
        \begin{equation}\label{equation I for v}
            I[u_0] =  \frac{\partial^2 v}{\partial \epsilon^2} \bigg|_{\epsilon=0} =  \int_0^t  e^{i(t-t')(a\partial_x^2-\lambda)} (e^{it' \partial_x^2}u_0)^2 \,dt',
        \end{equation}
        which, in frequency variables, satisfies
        \[ \widehat{I}=e^{-it(a\xi^2+\lambda)}\int_{\xi = \xi_1+ \xi_2} \int_0^t  e^{it'\Phi^v} \widehat{u}_0(\xi_1)\widehat{u}_0(\xi_2) dt' d\xi_1 \]
        \begin{equation}\label{equation I^ for v}
             \implies \widehat{I}= e^{-it(a\xi^2+\lambda)}\int_{\xi =\xi_1+ \xi_2}   \frac{e^{it\Phi^v}-1}{i\Phi^v} \widehat{u}_0(\xi_1)\widehat{u
        }_0(\xi_2) d\xi_1 .
        \end{equation}
        
        Fix $\xi \in [dN, N]$. For $\xi_1 \in [dN, N]$, it follows that $\xi_2 = \xi-\xi_1 \in [-(1-d)N,(1-d)N]$. For $d$ sufficiently close to $1$, we have $|\Phi^v| \sim N^2$. Indeed, by the triangle inequality,
        $$|\Phi^v| = |a\xi^2 - \xi_1^2 - \xi_2^2+\lambda| \geq |1-a||\xi|^2 - |\xi^2-\xi_1^2|- |\xi_2|^2 - |\lambda| $$
        $$\implies |\Phi^v| \geq (|1-a|d^2- (1-d^2)-(1-d)^2)N^2 - |\lambda|.$$
        
        For a small constant $c > 0$, set $t = cN^{-2}$. The mean value theorem yields
        $$  \real  \left(\frac{e^{it\Phi^v}-1}{i\Phi^v} \right) \gtrsim N^{-2}. $$
        
        Since $\widehat{u}_0(\xi_1)\widehat{u}_0(\xi_2)$ does not change sign in \eqref{equation I^ for v}, we obtain
        \[|\widehat{I} | \gtrsim  N^{-2}\int_{|\xi_2|<(1-d)N} \frac{1}{\langle \xi_1 \rangle^{\rho}\langle \xi_2 \rangle^{\rho}}\, d\xi_2 \gtrsim   N^{-2-\rho}\int_{|\xi_2|<(1-d)N} \frac{1}{\langle \xi_2 \rangle^{\rho}} d\xi_2 \gtrsim N^{-2-\rho}.\]
       
        Consequently,
        $$\|I\|_{H^s([d N, N])} \gtrsim N^{s-2-\rho} \left( \int_{dN}^N d\xi \right)^{1/2} \gtrsim N^{s-2-\rho+1/2}.$$
    
        Conversely, the $C^2$ regularity of the solution map implies $\|I\|_{H^s} \lesssim  \|u_0\|_{H^s}^2 \lesssim 1$, which requires
        $$0\geq s-2-\rho+\frac{1}{2} \implies \rho \geq s-2+\frac{1}{2}.$$
        This contradicts \eqref{equation nls contradiction hyotheses}, proving that $s \leq k+2$.
    \end{proof}    
    
    \begin{lemma}\label{lem:ill2}
        Let $a \in (-\infty,1/2) \setminus \{0\}$. If the flow map of the system \eqref{2nls} is $C^2$ at the origin, then
        \begin{enumerate}
            \item $s \leq 2k+3/2,$
            \item $k \geq-1$.
        \end{enumerate}
    \end{lemma}
    
    \begin{proof}\textit{Step 1.} $s \leq 2k+3/2$.
        
        For $N \gg 1$ and sufficiently small $\delta > 0$, define the initial data by $\widehat{v}_0 = 0$ and 
        \[ \widehat{u}_0 = \indicatrix_{[N,N + 2\delta N]}.\]
        We use $(\epsilon u_0, 0)$ as initial data and $I$ as in \eqref{equation I for v}. Choosing $\delta$ small enough ensures that
        \[\xi \in [2N+ \delta N,2N+ 2\delta N] \implies |\Phi^v| = | a\xi^2 - \xi_1^2 - \xi_2^2+\lambda| \sim N^2.\]
        Setting $t = cN^{-2}$ for a small $c > 0$, the mean value theorem implies 
        \[ \real \left( \frac{e^{it\Phi^v}-1}{i\Phi^v} \right) \gtrsim N^{-2}.\]
        As $\widehat{u}_0(\xi_1)\widehat{u}_0(\xi_2)$ is non-negative in \eqref{equation I^ for v}, we have
        \[|\widehat{I} | \gtrsim N^{-2} \left|\int_{\xi =\xi_1+ \xi_2}   \widehat{u_0}(\xi_1)\widehat{u}_0(\xi_2) d\xi_1 \right|.\]  
       
        Thus,
        $$\|I\|_{H^s} \gtrsim N^{s-2} \left(\int_{2N+ \delta N}^{2N+2\delta N} \left( \int_{N}^{N+\delta N} d\xi_1 \right)^{2} d\xi \right)^{1/2} \gtrsim N^{s-1/2}.$$
        Since $C^2$ regularity implies $\|I\|_{H^s} \lesssim \|u_0\|_{H^k}^2 \lesssim N^{2k+1}$, the result follows.

\medskip \noindent
\textit{Step 2.} $k \geq -1$:

        For $N \gg 1$, let $\widehat{v}_0 = 0$ and 
        \[ \widehat{u}_0 = \indicatrix_{[N,N +1]} + \indicatrix_{[-N-1,-N +1]}.\]
        Consider the initial condition $(\epsilon u_0, 0)$ and define $I$ as in \eqref{equation I for v}. In frequency variables, $\widehat{I}$ is given by \eqref{equation I^ for v}. Observe that
        \[ \xi \in [0,1] \implies |\Phi^v| = | a\xi^2 - \xi_1^2 - \xi_2^2+\lambda| \sim N^2.\]
        Furthermore, setting $t = cN^{-2}$ for a sufficiently small constant $c > 0$, the mean value theorem yields 
        \[ \real \left( \frac{e^{it\Phi^v}-1}{i\Phi^v} \right) \gtrsim N^{-2}.\]
        
        Since $\widehat{u}_0(\xi_1)\widehat{u}_0(\xi_2)$ is non-negative in \eqref{equation I^ for v}, it follows that for $\xi \in [0,1]$,
        \[|\widehat{I} | \gtrsim N^{-2} \left|\int_{\xi =\xi_1+ \xi_2}   \widehat{u_0}(\xi_1)\widehat{u}_0(\xi_2) d\xi_1 \right|.\]  
       
        Thus,
        $$\|I\|_{H^s([0,1])} \gtrsim N^{-2} \left(\int_{0}^{1} \left( \int_{N}^{N+1} d\xi_1 \right)^{2} d\xi\right)^{1/2} \gtrsim N^{-2},$$
        where we assumed $\xi_1 \in [N,N+1]$. The case $\xi_2\in [N,N+1]$ is identical by symmetry. By the $C^2$ regularity assumption, $\|I\|_{H^s} \lesssim \|u_0\|_{H^k}^2 \lesssim N^{2k}$, which yields the result.
    \end{proof}

    \begin{lemma}\label{ill-2}
        Let $a \in (-\infty,1/2) \setminus\{0\}$. If the flow map of the system \eqref{2nls} is $C^3$ at the origin, then $s \geq -1$.
    \end{lemma}
    
    \begin{proof}
       For $N \gg 1$, define
        \begin{equation}\label{equation initial data}
            \widehat{u}_0 = \indicatrix_{a[N,N+1]}, \quad\widehat{v}_0 = \indicatrix_{[N,N+1]}.
        \end{equation}

        Considering the initial data $(\epsilon u_0, \delta v_0)$ and the $C^3$ assumption at the origin, we can define, for any $t \in \R$,
        \[I[u_0,v_0] \coloneqq \left. \frac{\partial^3 u}{\partial \epsilon \partial \delta^2} \right|_{(\epsilon,\delta)=0}\] 
        \[= \int_0^t e^{i(t-t_1)\partial^2_x}\overline{ \left(\int_0^{t_1} e^{i(t_1-t_2)\partial^2_x}\left(\overline{(e^{it_2\partial_x^2}u_0)}(e^{it_2(a\partial_x^2-\lambda)}v_0)\right) dt_2 \right)}\hspace{0.5mm}(e^{it_1(a\partial_x^2-\lambda)}v_0)\,dt_1,\]
        satisfying
        \begin{equation}\label{inequality nls continous operator I}
            \| I\|_{H^s} \lesssim \|u_0\|_{H^k}\|v_0\|^2_{H^s}.
        \end{equation}

        In frequency variables, we have
        \[\widehat{I}=e^{-it\xi^2}\int_{\xi = \xi_{11}+\xi_{12}+ \xi_2}\widehat{u}_0(\xi_{11})\overline{\widehat{v}_0(-\xi_{12})} \widehat{v}_0(\xi_2) \int_0^t  e^{it_1\Phi^u} \int_0^{t_1}  e^{-it_2\Phi^{u_1}} \,dt_2\,dt_1\, d\xi_1 \, d\xi_{11},  \]
        where $\Phi^u$ is defined in \eqref{equation nls phi^u} and $ \Phi^{u_1} = \xi_1^2+ \xi_{11}^2 -a \xi_{12}^2-\lambda$.  Note that
        \[ \int_0^t  e^{it_1\Phi^u} \int_0^{t_1}  e^{-it_2\Phi^{u_1}} dt_2dt_1   =  \frac{i}{\Phi^{u_1}}\int_0^t  e^{it_1\Psi_1^u}  dt_1- \left(\frac{e^{it\Phi^u}-1}{\Phi^{u_1}\Phi^u} \right), \]
        with $\Psi_1^u$ as defined in \eqref{equation nls psi_1^u and psi_2^u}. Moreover, for $\xi \in a[N,N+1]$, the choice of \eqref{equation initial data} guarantees $\xi \simeq \xi_{11}$, $|\Psi_1^u|\lesssim1$, and $|\Phi^u| \sim |\Phi^{u_1}|\sim N^2$, since $a<1/2$ (see \eqref{eq:phasebelow}). Consequently, for sufficiently small $t$, we obtain 
        \[|\widehat{I}| \gtrsim \frac{1}{N^2}  \left | \int\widehat{u}_0(\xi_{11})\widehat{v}_0(-\xi_{12}) \widehat{v}_0(\xi_2)\,  d\xi_2 \,d\xi_{11} \right | \gtrsim N^{-2}. \]

        Thus, $\|I\|_{H^k} \gtrsim N^{k-2}$. Conversely, the bound \eqref{inequality nls continous operator I} implies $\|I\|_{H^k} \lesssim N^{k+2s}$, from which we conclude $s\geq -1$.
        
    \end{proof}
        
    \begin{proof}[Proof of Theorem \ref{theorem intro nls ill-posedness}] It is now a direct consequence of Lemmas \ref{lemmma ill-posedness s>=-1/2 a>1/2}-\ref{ill-2}
    \end{proof}

\bibliographystyle{plain}

\bibliography{biblio}

\begin{thebibliography}{10}

\bibitem{ArdilaDCDS26}
Alex~H. Ardila.
\newblock Dynamics of the energy-critical nonlinear {S}chr\"odinger system in
  {$\Bbb R^{4} $}.
\newblock {\em Discrete Contin. Dyn. Syst.}, 50:1--45, 2026.

\bibitem{ArdilaDinhForcella}
Alex~H. Ardila, Van~Duong Dinh, and Luigi Forcella.
\newblock Sharp conditions for scattering and blow-up for a system of {NLS}
  arising in optical materials with {$\chi^3$} nonlinear response.
\newblock {\em Comm. Partial Differential Equations}, 46(11):2134--2170, 2021.

\bibitem{bit}
Anatoli~V. Babin, Alexei~A. Ilyin, and Edriss~S. Titi.
\newblock On the regularization mechanism for the periodic {K}orteweg-de
  {V}ries equation.
\newblock {\em Comm. Pure Appl. Math.}, 64(5):591--648, 2011.

\bibitem{barbosa}
Isnaldo~Isaac Barbosa.
\newblock The {C}auchy problem for nonlinear quadratic interactions of the
  {S}chr\"odinger type in one dimensional space.
\newblock {\em J. Math. Phys.}, 59(7):071515, 24, 2018.

\bibitem{beals}
Michael Beals.
\newblock Self-spreading and strength of singularities for solutions to
  semilinear wave equations.
\newblock {\em Ann. of Math. (2)}, 118(1):187--214, 1983.

\bibitem{BejenaruDeSilva}
Ioan Bejenaru and Daniela De~Silva.
\newblock Low regularity solutions for a 2{D} quadratic nonlinear
  {S}chr\"odinger equation.
\newblock {\em Trans. Amer. Math. Soc.}, 360(11):5805--5830, 2008.

\bibitem{BejenaruTao}
Ioan Bejenaru and Terence Tao.
\newblock Sharp well-posedness and ill-posedness results for a quadratic
  non-linear {S}chr\"odinger equation.
\newblock {\em J. Funct. Anal.}, 233(1):228--259, 2006.

\bibitem{bourg1}
Jean Bourgain.
\newblock Fourier transform restriction phenomena for certain lattice subsets
  and applications to nonlinear evolution equations. {I}. {S}chr\"{o}dinger
  equations.
\newblock {\em Geom. Funct. Anal.}, 3(2):107--156, 1993.

\bibitem{bourg2}
Jean Bourgain.
\newblock Fourier transform restriction phenomena for certain lattice subsets
  and applications to nonlinear evolution equations. {II}. {T}he
  {K}d{V}-equation.
\newblock {\em Geom. Funct. Anal.}, 3(3):209--262, 1993.

\bibitem{bou_ill_kdv}
Jean Bourgain.
\newblock Periodic {K}orteweg de {V}ries equation with measures as initial
  data.
\newblock {\em Selecta Math. (N.S.)}, 3(2):115--159, 1997.

\bibitem{CCR}
Andreia Chapouto, Simão Correia, and João~Pedro Ramos.
\newblock Gauge transform for the {K}orteweg-de {V}ries equation and
  well-posedness below the ${H}^{-1}$-scale.
\newblock {\em Preprint, arXiv:2601.15060}, 2026.

\bibitem{CCR2}
Andreia Chapouto, Simão Correia, and João~Pedro Ramos.
\newblock Local well-posedness for the novikov-veselov equation at subcritical
  regularity.
\newblock {\em Preprint, arXiv:2611.18046}, 2026.

\bibitem{ColinColinOhta}
Mathieu Colin, Thierry Colin, and Masahito Ohta.
\newblock Stability of solitary waves for a system of nonlinear {S}chr\"odinger
  equations with three wave interaction.
\newblock {\em Ann. Inst. H. Poincar\'e{} C Anal. Non Lin\'eaire},
  26(6):2211--2226, 2009.

\bibitem{ColinDiMenzaSaut}
Mathieu Colin, Laurent Di~Menza, and Jean-Claude Saut.
\newblock Solitons in quadratic media.
\newblock {\em Nonlinearity}, 29(3):1000--1035, 2016.

\bibitem{ColinWatanabe_cubic}
Mathieu Colin and Tatsuya Watanabe.
\newblock Stable standing waves for a {S}chr\"odinger system with nonlinear
  {$\chi^3$} response.
\newblock {\em J. Math. Phys.}, 64(10):Paper No. 101506, 19, 2023.

\bibitem{CKSTT_sharp_kdv}
James Colliander, Markus Keel, Gigliola Staffilani, Hideo Takaoka, and Terence
  Tao.
\newblock Sharp global well-posedness for {K}d{V} and modified {K}d{V} on
  {$\Bbb R$} and {$\Bbb T$}.
\newblock {\em J. Amer. Math. Soc.}, 16(3):705--749, 2003.

\bibitem{CCOS}
Ad\'an~J. Corcho, Sim\~ao Correia, Filipe Oliveira, and Jorge~D. Silva.
\newblock On a nonlinear {S}chr\"odinger system arising in quadratic media.
\newblock {\em Commun. Math. Sci.}, 17(4):969--987, 2019.

\bibitem{CLS}
Sim\~ao Correia, Felipe Linares, and Jorge~D. Silva.
\newblock Sharp local well-posedness for the {S}chr\"odinger--{K}orteweg--de
  {V}ries system.
\newblock {\em Math. Res. Lett.}, 32(6):1791--1844, 2025.

\bibitem{COS22}
Sim\~ao Correia, Filipe Oliveira, and Jorge~D. Silva.
\newblock Mass-transfer instability of ground-states for {H}amiltonian
  {S}chr\"odinger systems.
\newblock {\em J. Anal. Math.}, 148(2):681--710, 2022.

\bibitem{COS}
Simão Correia, Filipe Oliveira, and Jorge~D. Silva.
\newblock Sharp local well-posedness and nonlinear smoothing for dispersive
  equations through frequency-restricted estimates.
\newblock {\em to appear in SIAM J. Math. Anal.}, 2024.

\bibitem{Rafael}
Rafael Deiga.
\newblock Sharp local well-posedness for the {H}irota-{S}atsuma system.
\newblock {\em Preprint, arXiv:2605.06503}, 2026.

\bibitem{DinhNA20}
Van~Duong Dinh.
\newblock Existence, stability of standing waves and the characterization of
  finite time blow-up solutions for a system {NLS} with quadratic interaction.
\newblock {\em Nonlinear Anal.}, 190:111589, 39, 2020.

\bibitem{Dinh_instability}
Van~Duong Dinh.
\newblock Strong instability of standing waves for a system {NLS} with
  quadratic interaction.
\newblock {\em Acta Math. Sci. Ser. B (Engl. Ed.)}, 40(2):515--528, 2020.

\bibitem{DinhForcella}
Van~Duong Dinh and Luigi Forcella.
\newblock Blow-up results for systems of nonlinear {S}chr\"odinger equations
  with quadratic interaction.
\newblock {\em Z. Angew. Math. Phys.}, 72(5):Paper No. 178, 26, 2021.

\bibitem{NguyenDinh}
Van~Duong Dinh and Ngoc Uyen~Cong Nguyen.
\newblock Finite-time bluw-up for the four-dimensional mass-critical quadratic
  nonlinear schrödinger system without mass resonance.
\newblock {\em Preprint, arXiv:2608.18453}, 2026.

\bibitem{FujiwaraGeorgiev}
Kazumasa Fujiwara and Vladimir Georgiev.
\newblock On global existence of {$L^2$} solutions for 1{D} periodic {NLS} with
  quadratic nonlinearity.
\newblock {\em J. Math. Phys.}, 62(9):Paper No. 091504, 9, 2021.

\bibitem{FHI}
Noriyoshi Fukaya, Masayuki Hayashi, and Takahisa Inui.
\newblock Traveling waves for a nonlinear {S}chr\"odinger system with quadratic
  interaction.
\newblock {\em Math. Ann.}, 388(2):1357--1378, 2024.

\bibitem{GanWang}
Zaihui Gan and Yue Wang.
\newblock Existence and instability of standing wave for the two-wave model
  with quadratic interaction.
\newblock {\em Calc. Var. Partial Differential Equations}, 62(8):Paper No. 224,
  35, 2023.

\bibitem{GMXZ}
Chuanwei Gao, Fanfei Meng, Chengbin Xu, and Jiqiang Zheng.
\newblock Scattering theory for quadratic nonlinear {S}chr\"odinger system in
  dimension six.
\newblock {\em J. Math. Anal. Appl.}, 541(1):Paper No. 128708, 42, 2025.

\bibitem{GMS}
Pierre Germain, Nader Masmoudi, and Jalal Shatah.
\newblock Global solutions for 3{D} quadratic {S}chr\"odinger equations.
\newblock {\em Int. Math. Res. Not. IMRN}, (3):414--432, 2009.

\bibitem{HamanoInuiNishimura}
Masaru Hamano, Takahisa Inui, and Kuranosuke Nishimura.
\newblock Scattering for the quadratic nonlinear {S}chr\"odinger system in
  {${\bf R}^5$} without mass-resonance condition.
\newblock {\em Funkcial. Ekvac.}, 64(3):261--291, 2021.

\bibitem{HamanoMasaki}
Masaru Hamano and Satoshi Masaki.
\newblock A sharp scattering threshold level for mass-subcritical nonlinear
  {S}chr\"odinger system.
\newblock {\em Discrete Contin. Dyn. Syst.}, 41(3):1415--1447, 2021.

\bibitem{HayashiOzawaTanaka}
Nakao Hayashi, Tohru Ozawa, and Kazunaga Tanaka.
\newblock On a system of nonlinear {S}chr\"odinger equations with quadratic
  interaction.
\newblock {\em Ann. Inst. H. Poincar\'e{} C Anal. Non Lin\'eaire},
  30(4):661--690, 2013.

\bibitem{HirayamaIkeda}
Hiroyuki Hirayama and Masahiro Ikeda.
\newblock On solitary wave solutions with two-frequency parameters to the
  three-component system of quadratic nonlinear {S}chrödinger equations.
\newblock {\em Preprint, arXiv:2608.12983}, 2026.

\bibitem{Hoshino18}
Gaku Hoshino.
\newblock Analyticity of solutions to a quadratic system of {S}chr\"odinger
  equations without mass resonance condition.
\newblock {\em J. Math. Anal. Appl.}, 467(1):331--348, 2018.

\bibitem{Hoshino_IHP}
Gaku Hoshino.
\newblock Space-time analytic smoothing effect for global solutions to a system
  of nonlinear {S}chr\"odinger equations with large data.
\newblock {\em Ann. Henri Poincar\'e}, 19(7):2101--2114, 2018.

\bibitem{Hoshino}
Gaku Hoshino.
\newblock Gevrey-modulation spaces and smoothing effect for the system of
  nonlinear {S}chr\"odinger equations.
\newblock {\em J. Pseudo-Differ. Oper. Appl.}, 11(2):613--629, 2020.

\bibitem{InuiKishimotoNishimura}
Takahisa Inui, Nobu Kishimoto, and Kuranosuke Nishimura.
\newblock Scattering for a mass critical {NLS} system below the ground state
  with and without mass-resonance condition.
\newblock {\em Discrete Contin. Dyn. Syst.}, 39(11):6299--6353, 2019.

\bibitem{InuiKishimotoNishimura2}
Takahisa Inui, Nobu Kishimoto, and Kuranosuke Nishimura.
\newblock Blow-up of the radially symmetric solutions for the quadratic
  nonlinear {S}chr\"odinger system without mass-resonance.
\newblock {\em Nonlinear Anal.}, 198:111895, 10, 2020.

\bibitem{IwabuchiOgawa}
Tsukasa Iwabuchi and Takayoshi Ogawa.
\newblock Ill-posedness for the nonlinear {S}chr\"odinger equation with
  quadratic non-linearity in low dimensions.
\newblock {\em Trans. Amer. Math. Soc.}, 367(4):2613--2630, 2015.

\bibitem{IwabuchiOgawaUriya}
Tsukasa Iwabuchi, Takayoshi Ogawa, and Kota Uriya.
\newblock Ill-posedness for a system of quadratic nonlinear {S}chr\"odinger
  equations in two dimensions.
\newblock {\em J. Funct. Anal.}, 271(1):136--163, 2016.

\bibitem{IwabuchiUriya}
Tsukasa Iwabuchi and Kota Uriya.
\newblock Ill-posedness for the quadratic nonlinear {S}chr\"odinger equation
  with nonlinearity {$|u|^2$}.
\newblock {\em Commun. Pure Appl. Anal.}, 14(4):1395--1405, 2015.

\bibitem{KishimotoCPAA08}
Nobu Kishimoto.
\newblock Local well-posedness for the {C}auchy problem of the quadratic
  {S}chr\"odinger equation with nonlinearity {$\overline u{}^2$}.
\newblock {\em Commun. Pure Appl. Anal.}, 7(5):1123--1143, 2008.

\bibitem{KishimotoJDE}
Nobu Kishimoto.
\newblock Low-regularity bilinear estimates for a quadratic nonlinear
  {S}chr\"odinger equation.
\newblock {\em J. Differential Equations}, 247(5):1397--1439, 2009.

\bibitem{kishimoto}
Nobu Kishimoto.
\newblock Unconditional uniqueness of solutions for nonlinear dispersive
  equations.
\newblock {\em Preprint, arxiv:1911.04349}, 2019.

\bibitem{KlainermanMachedon}
Sergiu Klainerman and Matei Machedon.
\newblock Space-time estimates for null forms and the local existence theorem.
\newblock {\em Comm. Pure Appl. Math.}, 46(9):1221--1268, 1993.

\bibitem{linaresponce}
Felipe Linares and Gustavo Ponce.
\newblock {\em Introduction to nonlinear dispersive equations}.
\newblock Universitext. Springer, New York, second edition, 2015.

\bibitem{Liu_quad_eq}
Ruoyuan Liu.
\newblock Local well-posedness of the periodic nonlinear {S}chr\"odinger
  equation with a quadratic nonlinearity {$\overline{u}^2$} in negative
  {S}obolev spaces.
\newblock {\em J. Dynam. Differential Equations}, 37(1):509--538, 2025.

\bibitem{LiuOh}
Ruoyuan Liu and Tadahiro Oh.
\newblock Sharp local well-posedness of the two-dimensional periodic nonlinear
  {S}chr\"odinger equation with a quadratic nonlinearity {$|u|^2$}.
\newblock {\em Math. Res. Lett.}, 31(1):255--277, 2024.

\bibitem{NogueraPastorDPDE20}
Norman Noguera and Ademir Pastor.
\newblock On the dynamics of a quadratic {S}chr\"odinger system in dimension
  {$n = 5$}.
\newblock {\em Dyn. Partial Differ. Equ.}, 17(1):1--17, 2020.

\bibitem{NogueraPastorDCDS21}
Norman Noguera and Ademir Pastor.
\newblock Scattering of radial solutions for quadratic-type {S}chr\"odinger
  systems in dimension five.
\newblock {\em Discrete Contin. Dyn. Syst.}, 41(8):3817--3836, 2021.

\bibitem{NogueraPastorCCM21}
Norman Noguera and Ademir Pastor.
\newblock A system of {S}chr\"odinger equations with general quadratic-type
  nonlinearities.
\newblock {\em Commun. Contemp. Math.}, 23(4):Paper No. 2050023, 66, 2021.

\bibitem{NogueraPastorCVPDE22}
Norman Noguera and Ademir Pastor.
\newblock Blow-up solutions for a system of {S}chr\"odinger equations with
  general quadratic-type nonlinearities in dimensions five and six.
\newblock {\em Calc. Var. Partial Differential Equations}, 61(3):Paper No. 111,
  35, 2022.

\bibitem{OS12}
Seungly Oh and Atanas Stefanov.
\newblock On quadratic {S}chr\"odinger equations in {${\bf R}^{1+1}$}: a normal
  form approach.
\newblock {\em J. Lond. Math. Soc. (2)}, 86(2):499--519, 2012.

\bibitem{OzawaSunagawa}
Tohru Ozawa and Hideaki Sunagawa.
\newblock Small data blow-up for a system of nonlinear {S}chr\"odinger
  equations.
\newblock {\em J. Math. Anal. Appl.}, 399(1):147--155, 2013.

\bibitem{Pastor_3_wave}
Ademir Pastor.
\newblock On three-wave interaction {S}chr\"odinger systems with quadratic
  nonlinearities: global well-posedness and standing waves.
\newblock {\em Commun. Pure Appl. Anal.}, 18(5):2217--2242, 2019.

\bibitem{Sato}
Takuya Sato.
\newblock Spatial analyticity of solutions to quadratic nonlinear
  {S}chr\"odinger equations with mass resonance.
\newblock {\em J. Math. Anal. Appl.}, 551(2):Paper No. 129684, 14, 2025.

\bibitem{Staffilani}
Gigliola Staffilani.
\newblock Quadratic forms for a {$2$}-{D} semilinear {S}chr\"odinger equation.
\newblock {\em Duke Math. J.}, 86(1):79--107, 1997.

\bibitem{tao_book}
Terence Tao.
\newblock {\em Nonlinear dispersive equations}, volume 106 of {\em CBMS
  Regional Conference Series in Mathematics}.
\newblock Conference Board of the Mathematical Sciences, Washington, DC; by the
  American Mathematical Society, Providence, RI, 2006.
\newblock Local and global analysis.

\bibitem{Tzvetkov_ill}
Nickolay Tzvetkov.
\newblock Remark on the local ill-posedness for {K}d{V} equation.
\newblock {\em C. R. Acad. Sci. Paris S\'er. I Math.}, 329(12):1043--1047,
  1999.

\bibitem{Zhang}
Huali Zhang.
\newblock Local well-posedness for a system of quadratic nonlinear
  {S}chr\"odinger equations in one or two dimensions.
\newblock {\em Math. Methods Appl. Sci.}, 39(14):4257--4267, 2016.

\end{thebibliography}

\end{document}